\documentclass[A4paper,12pt]{article}

\usepackage[top=4cm, bottom=4cm, left=2.5cm, right=2.5cm]{geometry}
\usepackage[dvipdfmx]{graphicx}
\usepackage[dvipdfmx]{color}
\usepackage{amsmath,amsthm}
\usepackage{amssymb}
\usepackage{amsfonts}
\usepackage{comment}
\usepackage{ascmac}
\usepackage{color}
\usepackage{mathtools}
\usepackage{latexsym,amssymb}
\usepackage{amsthm} 
\usepackage[mathscr]{eucal}
\usepackage{color}
\usepackage[abbrev]{amsrefs}
\usepackage[T1]{fontenc}

\usepackage{latexsym}
\usepackage{amssymb}
\usepackage{amsfonts}
\usepackage{enumerate}
\usepackage{mathrsfs}
\usepackage{comment}
\usepackage{mathtools}

\newtheorem{theo}{Theorem}%[section]
\newtheorem{prop}{Proposition}[section]
\newtheorem{cor}{Corollary}[section]
\newtheorem{lem}{Lemma}[section]
\newtheorem{defi}{Definition}[section]
\newtheorem{rem}{Remark}[section]

\usepackage{url}

\mathtoolsset{showonlyrefs=true}

\makeatletter

\@addtoreset{equation}{section}
\makeatother

\title{On self-similar solutions of time-fractional semilinear heat equations}
\date{}
\author{Mizuki Kojima
\thanks{E-mail: \texttt{mzkojima@kanagawa-u.ac.jp}}	\\
		Department of Information, Kanagawa University
		}

\begin{document}
	\maketitle

\begin{abstract}
	We consider self-similar solutions of semilinear heat equations involving the fractional derivative with respect to time. We prove the existence of radially symmetric self-similar solutions and investigate their shape. In particular, we find that the solution can have a singularity at the origin, provided the exponent of the nonlinear term is sufficiently small. Furthermore, we also obtain self-similar solutions under the Fujita critical situation, and a singularity can also exist if the space dimension is sufficiently large.
	
	\vspace{1em} 
	\noindent\textbf{Keywords:} Fractional differential equation; Semilinear heat equation; Self-similar solution; Caputo derivative
\end{abstract}

\section{Introduction}

%\subsection{Overviews}
We are concerned with the following time-fractional semilinear heat equation
\begin{equation}\label{eq. time fractional Fujita}
	{}^C\partial^{\alpha}_tu-\Delta u=u^p\quad \text{in}\quad (0,\infty)\times \mathbf{R}^N.
\end{equation}
Here, $N\ge 1$, $p>1$, $0<\alpha<1$, and ${}^C\partial^{\alpha}_t$ denotes the Caputo derivative of order $\alpha$:
\begin{equation}
	\left( {}^{C} \partial_{t}^{\alpha}f  \right) (t):= \frac{1}{\Gamma\left(1-\alpha\right)} \int\limits_{0}^{t} (t-s)^{-\alpha} f'(s)ds.
\end{equation}
Furthermore, $\Gamma$ represents the usual gamma function (see \eqref{eq. def of Gamma function} and the explanation below). The fractional derivative has been proposed to treat anomalous diffusion, which differs from the classical Brownian motion. For the mathematical treatment of time-fractional problems, see e.g. \cite{Podl99, GalWar20, Jin21, KubRyzYama20, Yamamoto22, MeerNaneVell09, MophNGu12, LuchYama19, SakaYama11,WangChenXiao12,ZhouJiao10, Bazh00,Mainardi1994} and references therein.

Formally, when $\alpha=1$, the equation \eqref{eq. time fractional Fujita} corresponds to the classical Fujita-type equation:
\begin{equation}\label{eq. classical Fujita equaiton}
	\partial_t u-\Delta u=u^p\quad \text{in}\quad (0,\infty)\times \mathbf{R}^N,
\end{equation}
which has been studied by many mathematicians since the pioneering work \cite{Fujita66}. We refer to \cite{QuitSoup19}, which includes an extensive list of references for \eqref{eq. classical Fujita equaiton}. It is known that the global-in-time solvability of \eqref{eq. classical Fujita equaiton} varies with the exponent $p>1$. Henceforth, denote the Fujita exponent by $p_F:=1+2/N$. By \cite{Fujita66,Hayakawa73,Sugitani75}, the following is known.

\vspace{2ex}
\textit{
	If $1<p\le p_F$, then the equation \eqref{eq. classical Fujita equaiton} has no global-in-time positive solutions, while $p>p_F$ guarantees global-in-time solvability with appropriate initial data. 
}
\vspace{2ex}

We now recall the scaling structure of \eqref{eq. classical Fujita equaiton}. For $\lambda>0$ and $(t,x)\in (0,\infty)\times \mathbf{R}^N$, the equation \eqref{eq. classical Fujita equaiton} is invariant under the following scaling transformation:
\begin{equation}\label{eq. scaling structure for alpha 1}
	u(t,x) \mapsto \lambda^{\frac{2}{p-1}} u\left( \lambda^2 t, \lambda x \right).
\end{equation}
One verifies that for $q_c:=N(p-1)/2$, the Lebesgue norm $\|\cdot\|_{L^{q_c} }$ is invariant under this scaling. That is, $ \| \lambda^{\frac{2}{p-1}} u(0, \lambda^{\alpha} \cdot ) \|_{L^{q_c}}= \| u(0,\cdot )\|_{L^{q_c}}$ follows for all $\lambda >0$. Note that $q_c\ge 1$ if and only if $p\ge p_F$. The scale critical space $L^{q_c}(\mathbf{R}^N)$ plays an essential role for the solvability of \eqref{eq. classical Fujita equaiton}. In particular, solvability locally-in-time  for all initial data and globally-in-time for small initial data are guaranteed at the same time in the scale critical space $L^{q_c}(\mathbf{R}^N)$ provided $q_c>1$, although the same argument does not follow when $q_c=1$ in general. See e.g. \cite{BreCaz96,Wei80, Miya21,Giga86,CelikZhou03,BarasPierre85,HisaIshige18}. 

Now, based on the scaling structure, a solution $u$ of \eqref{eq. classical Fujita equaiton} is said to be self-similar if 
\begin{equation}\label{eq. def of self simialr for alpha 1}
	u(t,x)=\lambda^{\frac{2}{p-1}} u\left( \lambda^2 t, \lambda x \right)
\end{equation}
for all $\lambda>0$ and $(t,x)\in (0,\infty)\times \mathbf{R}^N$. Substituting $\lambda = t^{-1/2}$ into \eqref{eq. def of self simialr for alpha 1}, we get $u(t,x)= t^{-\frac{1}{p-1}} \phi \left(t^{-1/2}x\right)$ where $\phi (x):=u(1,x)$ represents a \textit{profile}, that is, the shape of the self-similar solution. Substituting $u(t,x)= t^{-\frac{1}{p-1}} \phi \left(t^{-1/2}x\right)$ into \eqref{eq. classical Fujita equaiton} yields the following elliptic equation for the profile:
\begin{equation}\label{eq. profile alpha 1}
	-\Delta \phi = \frac{1}{2} x\cdot \nabla \phi + \frac{1}{p-1}\phi +\phi^p
\end{equation}
for $x\in \mathbf{R}^N$.  Research on self-similar solutions through \eqref{eq. profile alpha 1} is also widely carried out. See e.g. \cite{HarauxWeiss82,DohHiro98,PelTerWei86,Yanagida96,EscoKavi87,NaitoSuzuki00,Naito06,Naito08,SoupletWeissler03} and references therein. In particular, we focus on radially symmetric solutions of \eqref{eq. profile alpha 1} and provide a concise summary of previous results.

\vspace{2ex}
\textit{
	If $p>p_F$, there exists a positive radially symmetric solution of \eqref{eq. profile alpha 1} such that $\phi(0)>0,\ \phi'(0)=0$ and $ \ell:=\lim_{r\to \infty} r^{\frac{2}{p-1}} \phi(r)\ge 0$ exists.
}
\vspace{2ex}

See \cite{HarauxWeiss82,DohHiro98,Yanagida96} for this point. In particular, 
a method to obtain a solution of \eqref{eq. profile alpha 1} with the initial condition $\phi(0)=\text{given constant},\ \phi'(0)=0$ is so-called the \textit{shooting argument}. Moreover, remark that $\ell\ge 0$ corresponds to the initial data of $u$. Indeed,
\begin{equation}
	u(0,x)=\lim_{t\to 0}t^{-\frac{1}{p-1}} \phi\left(t^{-1/2}|x|\right)= \ell |x|^{-\frac{2}{p-1}}
\end{equation}
follows for $x\neq 0$.

Not only the semilinear heat equation \eqref{eq. classical Fujita equaiton}, constructions of self-similar solutions for other semilinear problems have also been extensively studied. See e.g. for the Navier-Stokes equation \cite{GM89,CanonePlanchon96,Cannone97}; for the Schr\"{o}dinger equation \cite{CazeWei98,KavianWeissler94,JohnsonPan93,KopLand95}; for the reaction diffusion systems \cite{BilerKarchWakui23,Biler95,KohatsuSenba25}.

We return to the time-fractional equation \eqref{eq. time fractional Fujita}. For studies of time-fractional semilinear equations, see e.g.  \cite{GMS22,GalWar20,LuchYama19,ZhanSun15,ZLS19,OkaZhan23,HisaKojima24,CarFerNoe24,FinoKirane12}. Particularly among these studies, we refer to \cite{ZhanSun15}, which shows that the Fujita exponent of \eqref{eq. time fractional Fujita} is common to the classical one \eqref{eq. classical Fujita equaiton}. Namely, $1<p<p_F$ implies the nonexistence of global-in-time solutions of \eqref{eq. time fractional Fujita}, whereas if $p\ge p_F$, then a global-in-time solution exists with appropriate initial data. The interesting point is that we can also solve \eqref{eq. time fractional Fujita} globally even under the Fujita critical situation $p=p_F$, while the classical one \eqref{eq. classical Fujita equaiton} cannot be solved globally when $p=p_F$. 

We remark that the time-fractional Fujita equation \eqref{eq. time fractional Fujita} also has a similar scaling structure to \eqref{eq. classical Fujita equaiton}. That is, \eqref{eq. time fractional Fujita} is invariant under the following scaling transformation:
\begin{equation}\label{eq. scaling for alpha}
	u(t,x)\mapsto \lambda^{\frac{2\alpha}{p-1}} u\left( \lambda^{2}t, \lambda^{\alpha}x \right).
\end{equation}
As in \eqref{eq. classical Fujita equaiton}, the Lebesgue space $L^{q_c}(\mathbf{R}^N)$ is scale invariant under \eqref{eq. scaling for alpha} and plays essential roles in the solvability of \eqref{eq. time fractional Fujita}. Namely, local and global-in-time solvability in $L^{q_c}(\mathbf{R}^N)$ is also guaranteed for the time-fractional problem. We mention that the local and global-in-time solvability also holds even when $q_c=1$, whereas for the classical one, solvability fails in general. That is, \eqref{eq. time fractional Fujita} with $p=p_F$ is locally and globally-in-time solvable in its scale invariant space  $L^1(\mathbf{R}^N)$. See \cite{ZLS19, ZhanSun15, GMS22, HisaKojima24} for details.

Comparing with \eqref{eq. time fractional Fujita} and \eqref{eq. classical Fujita equaiton}, we encounter a similar structure of scaling \eqref{eq. scaling structure for alpha 1} and \eqref{eq. scaling for alpha}. Moreover, the qualitative theory of solvability of the time-fractional equation \eqref{eq. time fractional Fujita} and the classical one \eqref{eq. classical Fujita equaiton} in the scale critical Lebesgue space $L^{q_c}(\mathbf{R}^N)$ are very analogous, except for the \textit{doubly critical} case, $q_c=1$ (simultaneous occurrence of the Fujita critical $p=p_F$ and the
scale critical $q=q_c$). In this respect, \cite{HisaKojima24} clarified the difference between the solvability of \eqref{eq. time fractional Fujita} and the non-existence of solutions of \eqref{eq. classical Fujita equaiton} quantitatively.

Now, similar to \eqref{eq. classical Fujita equaiton}, a solution $u$ of \eqref{eq. time fractional Fujita} is said to be self-similar if
\begin{equation}\label{eq. def of self similar alpha < 1}
	u(t,x)= \lambda^{\frac{2\alpha}{p-1}} u\left( \lambda^{2}t, \lambda^{\alpha}x \right)
\end{equation}
for all $\lambda >0$ and $(t,x) \in (0,\infty)\times \mathbf{R}^N$. For self-similar solutions of time-fractional problems, \cite{AlmFerArl16,XingHan05}
consider the \textit{superdiffusive} case. That is, these works treat equations with the Caputo derivative of order $\alpha\in (1,2)$ in appropriate function spaces. See also \cite{ZhangLi19} for superdiffusive equations. However, to the author's best knowledge, self-similar solutions of \eqref{eq. time fractional Fujita} for $\alpha\in (0,1)$ has not yet been investigated in detail. Therefore, in this paper, we aim to investigate existence and some fundamental properties of self-similar solutions of \eqref{eq. time fractional Fujita}. We emphasize that some features not seen in the classical equation \eqref{eq. classical Fujita equaiton} shall be observed, contrary to their analogy of scaling property and the theory of solvability in the scale critical Lebesgue space.

Following the case of $\alpha=1$, if we substitute $\lambda = t^{-1 /2}$ into \eqref{eq. def of self similar alpha < 1}, then we get $u(t,x)= t^{-\frac{\alpha }{p-1}} \phi \left(t^{-\alpha /2}x\right)$, where $\phi(x)= u(1,x)$. Substituting $u(t,x)= t^{-\frac{\alpha }{p-1}} \phi \left(t^{-\alpha /2}x\right)$ into \eqref{eq. time fractional Fujita}, we obtain the equation of profile which corresponds to \eqref{eq. profile alpha 1}:
\begin{equation}\label{eq. profile equation time fractional}
	-\Delta \phi = \underbrace{\frac{1}{\Gamma(1-\alpha)} \int\limits_{0}^{1}\left( 1-\tau \right)^{-\alpha} \tau^{-\frac{\alpha}{p-1}-1} \left[ \frac{\alpha}{2} \frac{x}{\tau^{\alpha/2}} \cdot \left( \nabla \phi \right)\left(\frac{x}{\tau^{\alpha/2}}\right)  +\frac{\alpha}{p-1}\phi \left(\frac{x}{\tau^{\alpha/2}}\right) \right] d\tau}_{=:\mathcal{I}_{\phi}(x)}+\phi^p.
\end{equation}
The nonlocal term $\mathcal{I}_{\phi}$ inherits the influence of Caputo derivative ${}^C \partial_t^{\alpha}$. Due to this difficulty, we cannot follow a parallel methodology to \cite{HarauxWeiss82}, the shooting argument to investigate the equation \eqref{eq. profile equation time fractional}. Actually, we shall construct solutions of \eqref{eq. profile equation time fractional} that never satisfy the initial condition of shooting ones. Namely, we shall obtain solutions such that $\phi'(0) \neq 0$. On the contrary, $\lim_{x\to 0} \phi(x)=\infty$ can occur in certain situations. Since the direct treatment of \eqref{eq. profile equation time fractional} seems to be difficult, we shall follow the method by \cite{CazeWei98,AlmFerArl16,XingHan05}, based on the fixed point argument in appropriate function spaces. After that, we derive regularity of solutions and conclude the existence and certain properties of solutions of \eqref{eq. profile equation time fractional}. We remark that not only in the case $p>p_F$, but also in the case $p=p_F$ we can obtain self-similar solutions of \eqref{eq. time fractional Fujita}, and we see that they go to the trivial one, formally when $\alpha\to 1$. This result reflects the non-existence of global-in-time solutions of \eqref{eq. classical Fujita equaiton} when $p=p_F$.

\subsection{Main results ($p>p_F$)}

In what follows, for functions $f, g$, if there exists $C>0$ independent of $x$ such that
\[
C^{-1}f(x) \le g(x) \le C f(x)
\]
for all $x$, we shall denote
\[
f(x) \simeq g(x).
\]

For $p>p_F$, suppose that $u(t,x)$ is a self-similar solution. Then, owing to the scale invariance \eqref{eq. def of self similar alpha < 1}, the initial function $u(0,x)$ must fulfill the following homogeneity:
\begin{equation}
	u(0,x)= \lambda^{\frac{2\alpha}{p-1}} u(0, \lambda^{\alpha} x).
\end{equation}
Therefore, we shall capture a self-similar solution through the following Cauchy problem:
\begin{equation}\label{eq. Cauchy problem for subcritical}
	\left\{
	\begin{aligned}
		{}^{C}\partial_t^{\alpha}u-\Delta u&=u^p\ &&\text{in}\ (0,\infty)\times \mathbf{R}^N,\\
		u(0, x)&= \ell \left|x \right|^{-\frac{2}{p-1}} \ &&\text{on}\ \mathbf{R}^N
	\end{aligned}
	\right.
\end{equation}
for sufficiently small $\ell>0$. We state main results for the case $p>p_F$.

\begin{theo}\label{Theo. p>pF}
	Suppose that $p>p_F$. Then, for sufficiently small $\ell>0$, there exists a radially symmetric function $u(t,x)$ with the self-similarity \eqref{eq. def of self similar alpha < 1} satisfying the equation \eqref{eq. time fractional Fujita} for $t>0$ and $x\neq 0$. Furthermore, let $R:=|x|^2/t^{\alpha}$. Then, it follows that for large enough $R>0$,
	\begin{equation}\label{eq. converge to initial data subcritical}
		u(t,x) = \left( \ell + o(1) \right)|x|^{-\frac{2}{p-1}}\quad \text{as}\ R\to \infty.
	\end{equation}
	On the other hand, if $R>0$ is sufficiently small, then $u(t,x)$ satisfies the following asymptotic behavior:
	\begin{enumerate}
		\item [{\rm (1)}] If $p>2$, then $u(t)\in L^{\infty}(\mathbf{R}^N)$ for all $t>0$ and
		\begin{equation}
			u(t,x)\simeq t^{-\frac{\alpha}{p-1}}.
		\end{equation}
		
		\item [{\rm (2)}] If $p=2$, then $u(t)\in L^{\infty}_{\rm loc}(\mathbf{R}^N\setminus\{0\})$ for all $t>0$ and 
		\begin{equation}
			u(t,x) \simeq t^{-\alpha} \left|\log\left( t^{-\alpha}|x|^2\right)\right|.
		\end{equation}
		
		\item [{\rm (3)}] If $2>p$, then $u(t)\in L^{\infty}_{\rm loc}(\mathbf{R}^N\setminus\{0\})$ for all $t>0$ and 
		\begin{equation}
			u(t,x)\simeq t^{-\alpha}|x|^{2-\frac{2}{p-1}}.
		\end{equation}
	\end{enumerate}
\end{theo}

\begin{rem}\label{rem. dimension u}
	{\rm 
		In Theorem~\ref{Theo. p>pF}, we impose $p>p_F=1+2/N$. Thus, if $N=1, 2$, only the case (1) can be realized. The singularity of $u(t,x)$ at $x=0$ can be appear provided $N\ge 3$. Roughly speaking, the solution can have singularity at the origin as $p$ is smaller, or $N$ is larger.
	}
\end{rem}

\begin{rem}\label{rem. convergence to the initial data}
	{\rm 
		The estimate \eqref{eq. converge to initial data subcritical} gives us the convergence to the initial data. Indeed, 
		\begin{equation}
			u(t,x)- \ell |x|^{-\frac{2}{p-1}} = o(1) |x|^{-\frac{2}{p-1}}
		\end{equation}
		follows for large $R>0$. In particular, for arbitrarily fixed $x\neq 0$, as $t\to 0+$ (i.e., $R\to \infty$), we get $u(t,x) \to \ell |x|^{-\frac{2}{p-1}}$.
		
		Actually, we can obtain a refined rate of convergence: we have
		\begin{equation}\label{eq. large R subcritical}
			u(t,x)= \left(\ell + O\left(R^{-\epsilon}\right)\right) |x|^{-\frac{2}{p-1}}
		\end{equation}
		for large $R>0$. Furthermore, the exact possible range of $\epsilon>$ can be obtained by \eqref{eq. exact value of epsilon}.
		See the proof of Proposition~\ref{prop. large R subcritical}. The estimate \eqref{eq. large R subcritical} has a meaning other than convergence to the initial data in this paper. In fact, an estimate with the \textit{margin} of $O\left(R^{-\epsilon}\right)$ (but the specific value of $\epsilon>0$ is not needed) shall be utilized to make sense of the nonlocal term $\mathcal{I}_{\phi}$ of \eqref{eq. profile equation time fractional}. See the proof of  Proposition~\ref{prop. estimate of I}.
	}
\end{rem}

\begin{rem}
	{\rm 
		Let us represent the solution $u(t,x)$ obtained in Theorem~\ref{Theo. p>pF} by its profile:
		\begin{equation}
			u(t,x)= t^{-\frac{\alpha}{p-1}} \phi\left(\frac{|x|}{t^{\frac{\alpha}{2}}}\right) = t^{-\frac{\alpha}{p-1}} \phi \left(R^{\frac{1}{2}}\right).
		\end{equation}
		Then, the argument in Theorem~\ref{Theo. p>pF} for small $R>0$ can be interpreted as the behavior of the profile $\phi$ at the origin, which shall be described more detailed in Theorem~2.
	}
\end{rem}

We shall obtain more detailed properties of the profile $\phi$. In particular, its behavior at the origin varies with $p>1$. Henceforth, we denote $r=|x|$.

\begin{theo}\label{Theo. p>pF profile}
	Let $p>p_F$. The profile $\phi$ of $u$ obtained by Theorem~\ref{Theo. p>pF} fulfills the equation \eqref{eq. profile equation time fractional} in the classical sense for $r \neq 0$. Furthermore it follows that for large $r>0$,
	\[
	\phi(r) = \ell r^{-\frac{2}{p-1}} + o\left(r^{-\frac{2}{p-1}}\right).
	\]
	On the other hand, the solution fulfills the following asymptotic behavior as $r\to 0$:
	\begin{equation}
		\phi''(r)\simeq r^{-\frac{2}{p-1}},
	\end{equation}
	and the behavior of $\phi$ and $\phi'$ varies as follows:
	\begin{enumerate}
		\item [{\rm (1)}] If $p>3$, then the profile is "shooting type". That is, $\phi(0)$ exists and $\phi'(0)=0$. Moreover, near $r=0$,
		\begin{equation}
			\left| \phi(r)-\phi(0)\right| \simeq r^{2-\frac{2}{p-1}},\quad \text{and}\quad \left|\phi'(r)\right| \simeq r^{1-\frac{2}{p-1}}.
		\end{equation}
		
		\item [{\rm (2)}] If $p=3$, then $\phi(0)$ and $\phi'(0)$ exist but $\phi'(0)\neq 0$. Moreover,
		\begin{equation}
			\left| \phi(r)-\phi(0) \right|\simeq r^{2-\frac{2}{p-1}},\quad \text{and}\quad\left| \phi'(r)-\phi'(0) \right|\simeq r.
		\end{equation}
		
		\item [{\rm (3)}] If $3>p>2$, then $\phi(0)$ exists but $\left| \phi'(r) \right| \to \infty$. Moreover,
		\begin{equation}
			\left| \phi(r)-\phi(0) \right|\simeq r^{2-\frac{2}{p-1}},\quad \text{and}\quad\left| \phi'(r) \right|\simeq r^{1-\frac{2}{p-1}}.
		\end{equation}
		
		\item [{\rm (4)}] If $p=2$, then the solution has a singularity at the origin such that $\phi(r)\simeq \left| \log r \right|$ and $\phi'(r)\simeq r^{1-\frac{2}{p-1}}$.
		
		\item [{\rm (5)}] If $2>p$, then the solution has a singularity at the origin such that $\phi(r)\simeq r^{2-\frac{2}{p-1}}$ and $\phi'(r)\simeq r^{1-\frac{2}{p-1}}$.
	\end{enumerate}
\end{theo}

\begin{rem}
	{\rm 
		As with Remark~\ref{rem. dimension u}, we mention the relationship between $p>1$ and the dimension $N\ge1$. If $N=1$, only the case (1) can be possible. Namely, the "shooting type" profile is obtained. If $N=2$, (2) and (3) are possible. That is, the profile itself is bounded at the origin. However, its derivative is not zero when $p=3$, on the contrary diverges at the origin for $3>p>2$. If $N\ge 3$, all cases can be taken into account; the profile itself diverges under the case $2\ge p$.
	}
\end{rem}

\begin{rem}
	{\rm 
		For $p=3$, the exact value of $\phi'(0)$ can be obtained in subsection~\ref{subsection. singularity subcritical}. 
	}
\end{rem}

\begin{rem}
	{\rm
		For the behavior of $\phi$ at the origin, $p=3$ and $p=2$ are regarded as the \textit{borderline}. In this context, we treat initial data $u(0,x)=\ell |x|^{-\frac{2}{p-1}}$ whose singularity at the origin become stronger as $p>1$ is smaller. On the other hand, the time-fractional heat equation does not have the smoothing effect, unlike the classical one. See Remark~\ref{rem. singularity of palpha nad salpha} for details. Then, $p=3$ and $p=2$ are regarded as the borderline whether $\phi'(0)$ vanishes, and $\phi(0)$ is finite or not, respectively.
	}
\end{rem}

\subsection{Main results ($p=p_F$)}

Under the assumption $p=p_F$, the self-similar solution of the form
\[
u(t,x)=t^{-\frac{\alpha N}{2}}\phi\left( t^{-\frac{\alpha}{2}}x \right)
\]
must fulfill the initial condition $u(t)\to \| \phi\|_{L^1} \delta_0$ as $t\to 0+$. Then, we shall consider the Cauchy problem
\begin{equation}\label{eq. Fujita critical}
	\left\{
	\begin{aligned}
		{}^C\partial^{\alpha}_tu-\Delta u&=u^p\ \ &&\mbox{in}\ (0,\infty)\times \mathbf{R}^N,\\
		u(0)&=\ell \delta_0\ \ &&\mbox{on}\ \mathbf{R}^N
	\end{aligned}
	\right.
\end{equation}
for sufficiently small $\ell>0$ and $p=p_F$ to obtain self-similar solutions.

\begin{theo}\label{Theo. p=pF}
	Suppose that $p=p_F$. Then for sufficiently small $\ell>0$, there exists a radially symmetric function $u(t,x)$ with the self-similarity \eqref{eq. def of self similar alpha < 1} satisfying the equation \eqref{eq. time fractional Fujita} for $t>0$ and $x\neq 0$. Furthermore, there exists $\gamma(\alpha)>0$ satisfying $\limsup_{\alpha\to 1}\gamma(\alpha)\in (0,\infty)$ such that for large $R:=|x|^2/t^{\alpha}>0$, 
	\begin{equation}\label{eq. large R critical}
		u(t,x) =\gamma(\alpha)(1-\alpha)^{\frac{N}{2}} o(1) |x|^{-\frac{2}{p-1}}\quad \text{as}\ R\to\infty.
	\end{equation}
	On the other hand, there exist $C>0$ and $\gamma_i(\alpha)>0$ for $i=1,2,3$ such that, if $R>0$ is sufficiently small, the solution fulfills the following asymptotic behavior:
	\begin{enumerate}
		\item If $N=1$, then $u(t)\in L^{\infty}(\mathbf{R}^N)$ for all $t>0$ and
		\begin{equation}
			C^{-1} \gamma_1(\alpha)^{-1}  (1-\alpha)^{\frac{1}{2}} t^{-\frac{\alpha }{2}}\le u(t,x)\le C \gamma_1(\alpha)  (1-\alpha)^{\frac{}{2}} t^{-\frac{\alpha }{2}}.
		\end{equation}
		
		\item If $N=2$, then $u(t)\in L^{\infty}_{\rm loc}(\mathbf{R}^N\setminus\{0\})$ for all $t>0$ and 
		\begin{equation}
			C^{-1} \gamma_2(\alpha)^{-1} (1-\alpha) t^{-\alpha} \left| \log \left(\frac{|x|^2}{t^{\alpha}}\right)  \right|\le u(t,x)\le C \gamma_2(\alpha)(1-\alpha)t^{-\alpha} \left| \log \left( \frac{|x|^2}{t^{\alpha}} \right)  \right|.
		\end{equation}
		
		\item If $N\ge 3$, then $u(t)\in L^{\infty}_{\rm loc}(\mathbf{R}^N\setminus\{0\})$ for all $t>0$ and 
		\begin{equation}
			C^{-1}\gamma_3(\alpha)^{-1}(1-\alpha)^{\frac{N}{2}} t^{-\alpha}|x|^{2-N}\le u(t,x) \le C\gamma_3(\alpha)(1-\alpha)^{\frac{N}{2}} t^{-\alpha}|x|^{2-N}.
		\end{equation}
		Furthermore, it follows that for $i=1,2,3$,
		\begin{equation}
			\limsup_{\alpha\to 1} \gamma_i(\alpha)\in (0,\infty).
		\end{equation}
		
	\end{enumerate}
\end{theo}

\begin{rem}\label{rem. convergence to the initial data critical}
	{\rm 
		More precisely, the estimate \eqref{eq. large R critical} is refined as follows:
		\begin{equation}\label{eq. convergence to delta}
			\left| u(t,x) -  \ell P_{\alpha}(t)\delta_0 \right| = O\left( R^{-1} \right)|x|^{-\frac{2}{p-1}} \le C t^{\alpha} |x|^{-\frac{2}{p-1}-2}
		\end{equation}
		where $P_{\alpha}(t)$ is the solution of the homogeneous time fractional heat equation with initial data $\delta_0$. See \eqref{eq. defi of Palpha and Salpha} and Proposition~\ref{defi. definition of mild solution} later. Therefore, \eqref{eq. convergence to delta} represents the convergence to the initial data. Actually, we expect that $u(t)\to \ell \delta_0$ in the sense of tempered distribution can be solved by following the argument \cite{CazeWei98}, although we shall avoid this point since the analysis of the profile is rather of our interest.
		
		Furthermore, as mentioned in Remark~\ref{rem. convergence to the initial data}, the \textit{margin} of $O(R^{-1})$ is used to make sense of the nonlocal term $\mathcal{I}_{\phi}$.
	}
\end{rem}

\begin{rem}
	{\rm
		The local and global-in-time solvability of Cauchy problem with singular initial data such as $u(0,x)= \ell  |x|^{-\frac{2}{p-1}}$ or $u(0)= \ell \delta_0$ have already been investigated by \cite{OkaZhan23,HisaKojima24} in appropriate function spaces. However, we shall give proofs for existence of the solutions of \eqref{eq. Cauchy problem for subcritical} and \eqref{eq. Fujita critical}, obviously in order to make this paper self-contained. In addition, not only the existence of solutions itself, the range of admissible Lebesgue exponents is also important in order to investigate properties of solutions.
	}
\end{rem}

We mention the meaning of the coefficient $(1-\alpha)^{N/2}$. As we introduced, the Fujita exponent of the time-fractional equation \eqref{eq. time fractional Fujita} and the classical one \eqref{eq. classical Fujita equaiton} is common; $p=p_F$, but \eqref{eq. time fractional Fujita} is globally-in-time solvable when $p=p_F$, whereas \eqref{eq. classical Fujita equaiton} has no global solutions. Therefore, the self-similar solution of \eqref{eq. time fractional Fujita}, in particular, the global solution, must converge to the trivial one when $\alpha\to 1$. Therefore, the coefficient $(1-\alpha)^{N/2}$ is regarded as the convergence rate of $u\to 0$ as $\alpha \to 1$. Actually, Hisa and the author \cite[Theorem~1.8]{HisaKojima24} provide the same rate for the initial data admitting a global-in-time solution of \eqref{eq. time fractional Fujita} when $p=p_F$:

\vspace{2ex}
\textit{ Let $p=p_F$ and $G_{\alpha}$ be a set of all nonnegative initial data which admit a global-in-time solution of \eqref{eq. time fractional Fujita}. Then, it follows that as $\alpha\to 1$,
	\begin{equation}\label{eq. Hisa Kojima}
		\sup_{\mu \in G_{\alpha} } \mu (\mathbf{R}^N) \simeq (1-\alpha)^{\frac{N}{2}}.
	\end{equation}
}
\vspace{2ex}

For the Fujita critical case, we also obtain properties of the profile $\phi$, in particular, the singularity at $r=0$ varies with $N\ge 1$.

\begin{theo}\label{Theo. p=pF profile}
	Let $p=p_F$. The profile $\phi$ of $u$ obtained by Theorem~\ref{Theo. p=pF} fulfills the equation \eqref{eq. profile equation time fractional} in the classical sense for $r\neq 0$. Furthermore, it follows that for large $r>0$.
	\begin{equation}
		\phi(r) = o\left(r^{-\frac{2}{p-1}}\right)= o(r^{-N}).
	\end{equation}
	On the other hand, the solution fulfills the following asymptotic behavior as $r\to 0$:
	\begin{equation}
		\phi''(r)\simeq r^{-N},
	\end{equation}
	and the behavior of $\phi$ and $\phi'$ varies as follows:
	\begin{enumerate}
		\item If $N=1$, then $\phi(0)$ and $\phi'(0)$ exist but $\phi'(0)\neq 0$. Moreover, $\left| \phi(r)-\phi(0) \right|\simeq r$.
		
		\item If $N=2$, then the solution has a singularity at the origin such that $\phi(r) \simeq \left| \log r \right| $ and $ \phi'(r) \simeq r^{1-N}$.
		
		\item If $N\ge 3$, then the solution has a singularity at the origin such that $\phi(r)\simeq r^{2-N}$ and $\phi'(r)\simeq r^{1-N}$.
	\end{enumerate}
\end{theo}

\begin{rem}
	{\rm 
		Similar to the case of $p>p_F$, for $N=1$, the value of $\phi'(0)$ is exactly obtained. We remark that $\phi''$ is not integrable at $r=0$. This situation makes it difficult for us to investigate the behavior of $\phi$ and $\phi'$. Indeed, we need to use a different way from the proof of Theorem~\ref{Theo. p>pF profile} to estimate the singularity at the origin for Theorem~\ref{Theo. p=pF profile}. In particular, we cannot obtain the rate of convergence $\phi'(r)\to \phi'(0)$ when $N=1$, while for the case $p>p_F$ and $p=3$, we derive $\left| \phi'(r)-\phi'(0) \right|\simeq r$.
	}
\end{rem}

\begin{rem}
	{\rm
		Actually, the decay $\phi(r)=o\left(r^{-N}\right)$ can be improved to $\phi(r) =O(r^{-N-2})$ as $r\to \infty$. See \eqref{eq. decay phi and phi prime critical}. 
		However, it is doubtful whether this estimate is optimal.
		Indeed, for the classical problem \eqref{eq. profile alpha 1}, it is known that $\phi(r)=o(r^{-\frac{2}{p-1}})$ leads to exponential decay. See \cite{PelTerWei86}. 
	}
\end{rem}

\subsection{Comparison with the related topics}
We compare main results with related previous studies.

\vspace{1ex}\noindent\textbf{\underline{Asymptotic behavior as $t\to \infty$.}} 

For the linear time-fractional heat equation in the whole space:
\begin{equation}
	{}^C\partial_t^{\alpha} u-\Delta u=0\quad\text{in}\quad (0,\infty)\times \mathbf{R}^N,
\end{equation}
the asymptotic profile has been studied in \cite{CQW21}. They observed that the decay rate can become slower than that of the classical one. In fact, the decay rate of $t^{-\alpha}$ appears when $N\ge 3$; $t^{-\alpha} \log t $ when $N=2$, whereas the classical heat equation has the decay rate of $t^{-N/2}$.
Also, for bounded domain case:
\begin{equation}\label{eq. linear}
	{}^C\partial_t^{\alpha} u-\Delta u=0\quad\text{in}\quad (0,\infty)\times \Omega\subset \mathbf{R}^N,
\end{equation}
asymptotic behavior as $t\to \infty $ is completely different from that of the classical one $\partial_t u -\Delta u=0$: the solution of classical one has the exponential decay, whereas \eqref{eq. linear} has the polynomial decay with the rate of $t^{-\alpha}$. See \cite{LiLiuYamamoto15,KubRyzYama20} for details.

For the semilinear case, for any global-in-time solution of \eqref{eq. classical Fujita equaiton}, the decay rate is $u(t,x)\le Ct^{-\frac{1}{p-1}}$ under the situation $p<(N+2)/(N-2)_+$, which is so-called Sobolev subcritical for \eqref{eq. classical Fujita equaiton}. See e.g. \cite{Kavian87,Quittner21,Kawanago96}. However, the decay rate of solutions obtained in Theorem~\ref{Theo. p>pF} for $p\le 2$ and Theorem~\ref{Theo. p=pF} for $N\ge 2$ never coincide with $O \left(t^{-\frac{1}{p-1}}\right)$ even when $\alpha \to 1$, at least this range. Therefore, these results imply that similar to \eqref{eq. linear}, the different asymptotic behavior may occur for the semilinear case \eqref{eq. time fractional Fujita}.

\vspace{1ex}\noindent\textbf{\underline{Shooting argument for \eqref{eq. profile alpha 1}.}} For the radially symmetric solution of \eqref{eq. profile alpha 1}, the shooting argument (method to solve the equation under initial data $\phi(0)=\text{const.}$ and $\phi'(0)=0$) is often used. On the other hand, we construct solutions that do not satisfy these conditions in general. We guess that the solutions of Theorem~\ref{Theo. p>pF profile} connect to the  solutions of \eqref{eq. profile alpha 1} constructed by the shooting argument as $\alpha \to 1$ formally in some sense, but the author has not been able to obtain a good idea at this point. 

\vspace{1ex}\noindent\textbf{\underline{Solutions with singularity.}} 
Actually, a solution with a singularity is not a specific concept of the time-fractional equation. Solutions of the Fujita equation with a singularity have been widely investigated. See for instance \cite{Takahashi21,NiSacks85,SatoYana09,SatoYana10,KanTaka16,KanTaka17,Terraneo02,ZhangZhao98}. However, it seems that the singularity of solutions of \eqref{eq. time fractional Fujita} are natural objects, since they inherit the lack of smoothing effect of the time-fractional heat equation. See \eqref{eq. defi of Palpha and Salpha}, definitions of $P_{\alpha}(t)$ and $S_{\alpha}(t)$ and Remark~\ref{rem. singularity of palpha nad salpha}.

\vspace{2ex} 
The rest of the paper is organized as follows. In Section~\ref{sec. Preliminaries}, we prepare notation and properties that shall be used later. In Section~\ref{sec. subcritical}, we mainly treat \eqref{eq. Cauchy problem for subcritical} and prove Theorems~\ref{Theo. p>pF} and \ref{Theo. p>pF profile}. Firstly, we obtain an integral solution of the Cauchy problem \eqref{eq. Cauchy problem for subcritical} and deduce the estimate \eqref{eq. large R subcritical}. After that, we investigate the space regularity of the integral solution and guarantee the profile $\phi$ fulfills \eqref{eq. profile equation time fractional}. In particular, the estimate of $\mathcal{I}_{\phi}$ is essential. Finally, we examine the singularity of the solution at the origin according to $p>1$, and complete the proof. In Section~\ref{sec. critical}, we investigate the Fujita critical case \eqref{eq. Fujita critical} and prove Theorems~\ref{Theo. p=pF} and \ref{Theo. p=pF profile}. The story is similar to the case of $p>p_F$. However, in the critical situation, $\mathcal{I}_{\phi}$ is not integrable at the origin. Therefore, the estimate of singularity is proved by an alternative way.

\section{Preliminaries}\label{sec. Preliminaries}

In this section, we introduce some notation and properties that will be used later.

\subsection{Notation}

Firstly, we introduce some special functions. Let us denote the gamma function as follows
\begin{equation}\label{eq. def of Gamma function}
	\Gamma(z):= \int\limits_{0}^{\infty} t^{z-1}e^{-t}dt
\end{equation}
for $\Re z >0$. It follows that
\begin{equation}\label{eq. property of Gamma function}
	\Gamma(1+z)= z \Gamma (z).
\end{equation}
We remark that the gamma function can be defined in the complex plane as the analytic continuation of \eqref{eq. def of Gamma function}, which has simple poles at zero and the negative integers. Furthermore, since the gamma function has no zeros, $1/\Gamma$ is regarded as an entire function with zeros at $z=0, -1, -2, \cdots$. For $a, b >0$, it is well known that
\begin{equation}\label{eq. Beta function}
	\int\limits_{0}^{t} (t-s)^{a-1}s^{b-1}ds = \frac{\Gamma(a)\Gamma(b)}{\Gamma(a+b)}t^{a+b-1}.
\end{equation}

For $a\in \mathbf{R},\ b\neq 0, -1, -2, \cdots$ and $z\ge 0$, let
\begin{equation}
	{}_1F_1(a;b;z) := \sum_{n=0}^{\infty} \frac{(a)_n}{(b)_n }\frac{z^{n}}{n!}
\end{equation}
be the generalized hypergeometric function. Here, we define the Pochhammer symbol as follows:
\begin{equation}
	(x)_n := x(x+1)(x+2)\cdots (x+n-1) \quad \text{for}\ x\in \mathbf{R}.
\end{equation}
The following integral representation holds for $b>a>0$:
\begin{equation}\label{eq. integral rep. of hypergeometric}
	{}_1F_1(a;b;z)= \frac{\Gamma(b)}{\Gamma(a)\Gamma(b-a)} \int\limits_{0}^{1}s^{a-1}(1-s)^{b-a-1}e^{zs}ds.
\end{equation}
See e.g. \cite[(9.11.1)]{Lebedev72}. Moreover, we introduce the modified Bessel function as follows:
\begin{equation}
	I_{\nu}(z) := \sum_{n=0}^{\infty} \frac{1}{n! \Gamma\left(\nu +n+1\right)} \left(\frac{z}{2}\right)^{2n+\nu}
\end{equation}
for $z\in \mathbf{R}$ and $\nu \in \mathbf{R}$.
For the generalized hypergeometric function and the modified Bessel function, the following identity is known. See \cite[Formula 2.15.5 (4)]{PruBryMar86} or \cite[Lemma 2.2]{NowaStem12}.
\begin{equation}\label{eq. integral of modified Bessel}
	\int\limits_{0}^{\infty} s^{\beta-1} e^{-ps^2}I_{\nu}(qs)ds= \frac{q^{\nu}}{2^{\nu+1} p^{\frac{\beta+\nu}{2}}} \frac{\Gamma\left(\frac{\beta+ \nu}{2}\right)}{\Gamma\left(\nu+1\right)} {}_1F_1\left( \frac{\beta+\nu}{2};\nu+1;\frac{q^{2}}{4p} \right)
\end{equation}
for given $p, q>0$ and $\beta, \nu \in \mathbf{R}$ such that $\nu \neq -1, -2, \cdots$ and $\beta+ \nu >0$.

For a function $f$ and a Radon measure $\mu$, their convolution is defined as follows:
\begin{equation}
	\left(f\ast \mu\right)(x):= \int\limits_{\mathbf{R}^N} f(x-y) \, d\mu(y).
\end{equation}
In what follows, a locally integrable function $\phi$ defined in $\mathbf{R}^N$ shall be identified with the Radon measure $\phi dx$.

We shall introduce the heat semigroup. For $t>0 $ and $x\in \mathbf{R}^N$, let $G(t,x)$ be the fundamental solution of the heat equation:
\begin{equation}
	G(t,x):=\left(4\pi t\right)^{-\frac{N}{2}}\exp\left(-\frac{|x|^2}{4t}\right).
\end{equation}
For a Radon measure $\mu$ on $\mathbf{R}^N$, define the heat semigroup as follows:
\begin{equation}
	\left(e^{t\Delta}\mu\right)(x):= \left(G(t,\cdot)\ast \mu\right)(x)= \int\limits_{\mathbf{R}^N} G(t,x-y)d\mu(y).
\end{equation}
For arbitrarily fixed $t>0$, $1\le q\le p \le \infty$ and $\mu \in L^q\left(\mathbf{R}^N\right)$, the following is a well-known heat semigroup estimate.
\begin{equation}
	\label{MPMQ lambdaN}
	\| e^{t\Delta}\mu \|_{L^p}\le C  t^{-\frac{N}{2}\left( \frac{1}{q}-\frac{1}{p} \right)} \| \mu \|_{L^q}.
\end{equation}

For $0<\alpha<1$ and $\theta \ge 0$, let $h_{\alpha}(\theta)$ be the Wright type function:
\begin{equation}
	h_{\alpha}(\theta):= \sum_{k=0}^{\infty} \frac{\left(-\theta\right)^k}{k! \Gamma\left(1-\alpha -\alpha k\right)}.
\end{equation}
It is known that (see \cite[(3.32)]{Jin21})
\begin{equation}
	h_{\alpha}(\theta)> 0\quad \text{for all}\ \theta\ge 0
\end{equation}
and
\begin{equation}
	\label{eq. integral of halpha}
	\int\limits_0^\infty \theta^{\delta} h_\alpha(\theta) \, d\theta = \frac{\Gamma(1+\delta)}{\Gamma(1+\alpha\delta)}<\infty \quad \mbox{for} \quad \delta>-1.
\end{equation}
Set
\begin{equation}\label{eq. def of Z and Y}
	Z(t,x):= \int\limits_{0}^{\infty} h_{\alpha} (\theta) G \left( t^{\alpha}\theta, x \right)d\theta,\quad Y(t,x):= \alpha  \int\limits_{0}^{\infty} h_{\alpha}(\theta)\theta G\left( t^{\alpha}\theta ,x \right)d\theta
\end{equation}
and
\begin{equation}\label{eq. defi of Palpha and Salpha}
	\begin{aligned}
		&P_{\alpha}(t)\mu := Z(t,\cdot) \ast \mu= \int_{0}^{\infty} h_{\alpha}(\theta) e^{t^{\alpha} \theta \Delta} \mu \, d\theta,\\
		&S_{\alpha}(t)\mu := Y(t,\cdot)\ast \mu = \int_{0}^{\infty} h_{\alpha}(\theta) \theta e^{t^{\alpha}\theta\Delta} \mu \, d\theta.
	\end{aligned}
\end{equation}
Then, $Z(t,x)$ and $Y(t,x)$ are regarded as the fundamental solutions of the time-fractional heat equation. Indeed, we shall introduce  a certain integral equation containing $Z(t,x)$ and $Y(t,x)$ which is necessarily fulfilled by the classical solutions of the time-fractional heat equation.

Let $\mu$ and $f(t,x)$ be sufficiently smooth. Indeed,
\begin{equation}\label{eq. f and mu}
	\begin{aligned}
		\mu &\in C_0(\mathbf{R}^N):= \left\{ u\in C(\mathbf{R}^N) ;\ \lim_{|x|\to \infty} u(x)=0 \right\},\\
		f &\in L^1(0,T;C_0(\mathbf{R}^N))
	\end{aligned}
\end{equation}
are sufficient. Then, consider
\begin{equation}\label{eq. integral eq}
	\left\{
	\begin{aligned}
		{}^{C}\partial_t^{\alpha} u -\Delta u &= f\quad &&\text{in}\ (0,T)\times\mathbf{R}^N,\\
		u(0) &= \mu \quad &&\text{on}\ \mathbf{R}^N.
	\end{aligned}
	\right.
\end{equation}

The following proposition gives us certain integral equation which for the solution of \eqref{eq. integral eq}. See e.g. \cite{Bazh00, WangChenXiao12,ZhanSun15}. See also \cite{Kochubei90,EidKochu04,KemSilZach17} for the fundamental solutions of the time-fractional heat equation.

\begin{prop}\label{defi. definition of mild solution}
	Let $T>0$ be fixed arbitrarily. Suppose that $u(t,x)$ is a solution of \eqref{eq. integral eq} with the condition \eqref{eq. f and mu}. Then, it holds that
	\begin{equation}
		u(t,x)= \left( P_{\alpha}(t)\mu \right)(x)+ \int\limits_{0}^{t}(t-s)^{\alpha-1}\left( S_{\alpha}(t-s) f(s) \right)(x)ds
	\end{equation}
	for all $(t,x)\in (0,T)\times \mathbf{R}^N$.
\end{prop}

For simplicity, we shall often denote
\begin{equation}
	D[f](t,x):= \int\limits_{0}^{t}(t-s)^{\alpha-1}\left( S_{\alpha}(t-s) f(s) \right)(x)ds.
\end{equation}

Based on this proposition, in this paper, for the problems \eqref{eq. Cauchy problem for subcritical} and \eqref{eq. Fujita critical}, we shall firstly obtain solutions of the following integral equation:
\begin{equation}\label{eq. integral equation}
	u(t,x)= \left( P_{\alpha}(t)\mu \right)(x)+ \int\limits_{0}^{t}(t-s)^{\alpha-1}\left( S_{\alpha}(t-s) u^{p}(s) \right)(x)ds.
\end{equation}

If $\mu$ and $u$ are no longer continuous, \eqref{eq. integral equation} itself can make sense under appropriate integrability.

\begin{rem}\label{rem. singularity of palpha nad salpha}
	{\rm
		Operators $P_{\alpha}(t)$ and $S_{\alpha}(t)$ do not have the \textit{smoothing effect} in general, unlike the classical heat semigroup $e^{t\Delta}$. Indeed, for $f\in L^{1}(\mathbf{R}^N)$, let us use \eqref{MPMQ lambdaN}. Then
		\begin{equation}
			\begin{aligned}
				\left\| P_{\alpha}(t) f \right\|_{L^{\infty}} &\le C t^{-\frac{\alpha N}{2}} \int\limits_{0}^{\infty} h_{\alpha}(\theta) \theta^{-\frac{N}{2}} \, d\theta  \|f\|_{L^1}\\
				&\le C t^{-\frac{\alpha N}{2}} \|f\|_{L^1}
			\end{aligned}
		\end{equation}
		holds for only the case $N=1$, due to \eqref{eq. integral of halpha}. Namely,  $P_{\alpha}(t)f$ and $S_{\alpha}(t)f$ can inherit the singularity of $f$. 
	}
\end{rem}

\subsection{Lorentz space}

We introduce the Lorentz space and its some properties. For details, see e.g. \cite{AdamsFournier03,Grafakos08,Ziemer89}.
For a measurable function $f$ on $\mathbf{R}^N$, its distribution function is denoted by
\begin{equation}
	\mu_{f}(\lambda):= \left| \left\{ x\in \mathbf{R}^N;\ |f(x)|>\lambda \right\} \right|\quad \text{for}\ \lambda\ge 0,
\end{equation}
where $|\cdot|$ represents the Lebesgue measure on $\mathbf{R}^N$. The nonincreasing rearrangement of $f$ (possibly taking its value infinity when $f\notin L^{\infty}(\mathbf{R}^N)$) is defined by
\begin{equation}
	f^{*}(s):= \inf \left\{ \lambda\ge 0;\ \mu_{f}(\lambda)\le s \right\}\quad \text{for}\ s\ge 0
\end{equation}
and the radially symmetric nonincreasing rearrangement of $f$  is defined by
\begin{equation}
	f^{\#}(x):= f^{*}(c_N|x|^N)\quad \text{for}\ x\in \mathbf{R}^N\setminus \{0\}
\end{equation}
where $c_N$ denotes the volume of the $N$-dimensional ball with radius $1$. If $f$ is nonnegative, radially symmetric and nonincreasing with respect to $|x|$, it follows that
\begin{equation}\label{eq. Rad sym rearrangement}
	f^{\#}(x)= f(x)\quad \text{for}\ x\in \mathbf{R}^N\setminus\{0\}.
\end{equation}

\begin{defi}
	Suppose that $1\le q<\infty$. The Lorentz space is defined by
	\begin{equation}
		L^{q, \infty}(\mathbf{R}^N):= \left\{ f\in L^1_{\rm loc} (\mathbf{R}^N); \|f \|_{L^{q,\infty}}<\infty   \right\}  ,\quad \|f\|_{L^{q,\infty}}:= \sup_{s>0} s^{\frac{1}{q}} f^{*}(s).
	\end{equation}
\end{defi}
It holds that
\begin{equation}
	f^{\#}(x)= \left( c_N |x|^{N} \right)^{-\frac{1}{q}} \left( c_N |x|^{N} \right)^{\frac{1}{q}} f^{*}\left( c_N |x|^{N} \right)\le c_N^{-\frac{1}{q}} \| f\|_{L^{q,\infty}} |x|^{-\frac{N}{q}}.
\end{equation}
Conversely, if there exists $C>0$ such that $f^{\#}(x)\le C |x|^{-N/q}$ holds for all $x\neq 0$, then
\begin{equation}
	C\ge |x|^{\frac{N}{q}}f^{\#}(x)= c_N^{-\frac{1}{q}} \left( c_N|x|^{N} \right)^{\frac{1}{q}}f^{*}\left( c_N|x|^{N} \right).
\end{equation}
Since $|x|>0$ takes all values, $\|f\|_{L^{q,\infty}}\le C c_N^{1/q}$ follows. In particular, if $f$ is radially symmetric, nonincreasing and nonnegative, by \eqref{eq. Rad sym rearrangement}, we get
\begin{equation}\label{eq. singularity estimate via Lorentz}
	f(x) \le C \|f\|_{L^{q,\infty}} |x|^{-\frac{N}{q}}\quad \text{for}\ x\in \mathbf{R}^N \setminus \{0\}.
\end{equation}
For $q>1$, the following is well known.
\begin{equation}\label{eq. Lorentz le Lebesgue}
	\|f\|_{L^{q,\infty}}\le \|f\|_{L^q}.
\end{equation}
Furthermore, the weak Young's inequality
\begin{equation}
	\|f\ast g\|_{L^{r,\infty}}\le \|f\|_{L^p}\|g\|_{L^{q,\infty}}
\end{equation}
for
\begin{equation}
	\frac{1}{r}=\frac{1}{p}+\frac{1}{q}-1
\end{equation}
holds. Therefore, by the Marcinkiewicz interpolation theorem, it holds that
\begin{equation}\label{eq. LpLq Lorentz}
	\| e^{t\Delta}f \|_{L^r}\le C t^{-\frac{N}{2}\left( \frac{1}{q}-\frac{1}{r} \right)}\| f\|_{L^{q,\infty}}
\end{equation}
for $1<q< r<\infty$.

\subsection{Treatments of radially symmetric functions}

In this subsection, we introduce some properties of radially symmetric functions. Proofs of the following propositions are provided in Appendix.

We note that in what follows we often abuse the notation: for a radially symmetric function $f$ on $\mathbf{R}^N$, we shall denote $f(x)=f(|x|)$. Since adding more symbols would make it harder to read.

For a radially symmetric function $f$, we introduce a specific representation of $e^{t\Delta }f$.
\begin{prop}\label{prop. semigroup represent for rad sym}
	For a radially symmetric function $f$ on $\mathbf{R}^N$, it holds that for $t>0$ and $x\in \mathbf{R}^N$ 
	\begin{equation}\label{eq. semigroup represent for rad sym}
		\left( e^{t\Delta}f \right)(x)= \frac{1}{2}t^{-1} e^{-\frac{|x|^2}{4t}} |x|^{-\nu} \int\limits_{0}^{\infty} e^{-\frac{r^2}{4t}} r^{\frac{N}{2}} I_{\nu}\left( \frac{|x|r}{2t} \right) f(r)dr
	\end{equation}
	where $\nu := \frac{N}{2}-1$.
\end{prop}

\begin{rem}
	{\rm 
		Let $L_{\nu}$ be a self-adjoint extension of an operator 
		\begin{equation}
			-\frac{d^2}{dr^2}-\frac{2\nu +1}{r}\frac{d}{dr}
		\end{equation}
		in $L^2 \left( 0,\infty; r^{2\nu +1}dr \right)$. By using the modified Hankel transform, it is shown that the semigroup generated by $L_{\nu}$ coincides with the right-hand side of \eqref{eq. semigroup represent for rad sym}. See \cite[p.449]{NowaStem12}. However, since we shall use the framework of integral solution, we introduce the deduction of representation \eqref{eq. semigroup represent for rad sym} from the formula of $e^{t\Delta}f$ in Appendix~\ref{appendix. semigroup}.
	}
\end{rem}

The next argument follows from \cite[Lemma~2.2]{Lieb83}, but its proof is not given explicitly. We find website \cite{Radsym} recording the proof of the argument. For convenience, we also describe it in Appendix~\ref{appendix convolution}.

\begin{prop}
	\label{prop. rad sym and convolution}
	Suppose that $f, g\ge 0$ are radially symmetric, nonincreasing with respect to $r=|x|$. In addition, assume that the following decay condition is imposed:
	\begin{equation}
		\mu_{f}(\lambda),\ \mu_{g}(\lambda) < \infty\quad\text{for all}\ \lambda>0.
	\end{equation}
	Then, $f\ast g$ is also radially symmetric and nonincreasing.
\end{prop}

In particular, for a radially symmetric nonincreasing function $f$, we see that $e^{t\Delta }f$ is also radially symmetric and nonincreasing.

\subsection{Decay estimate}

We introduce the following estimates of decay and singularity of the integral kernel $Y(t,x)$ investigated by \cite{Kochubei90} (see also \cite[Proposition~2]{EidKochu04},  \cite[Lemma~3.6, Lemma~3.7]{KemSilZach17}) in order to deduce the decay of the self-similar solution.

\begin{prop}
	Suppose that $t>0$ and $x\in \mathbf{R}^N$. Let $R:= |x|^2/t^{\alpha}$. Then, there exists a constant $\sigma>0$ such that for $m=0,1$ and $R\ge 1$,
	\begin{equation}\label{eq. estimate of Y decay}
		\left| t^{\alpha-1}\nabla ^m Y(t,x) \right|\le C t^{-\frac{\alpha }{2}(N+m)+\alpha -1}\exp\left( -\sigma \frac{|x|^{\frac{2}{2-\alpha}}}{t^{\frac{\alpha}{2-\alpha}}} \right).
	\end{equation}
	On the other hand, if $R\le 1$,
	\begin{equation}\label{eq. estimate of Y singularity}
		\left| t^{\alpha-1}Y(t,x) \right|\le \left\{
		\begin{aligned}
			&Ct^{-\alpha-1} |x|^{4-N}\ &&\text{if}\ N>4;\\
			&Ct^{-\alpha-1}\left[ \left| \log\left(\frac{|x|^2}{t^{\alpha}}\right) \right| +1 \right]\ &&\text{if}\ N=4;\\
			&C t^{-\frac{\alpha (N-2)}{2}-1}\ &&\text{if}\ N\le 3
		\end{aligned}
		\right.
	\end{equation}
	and
	\begin{equation}\label{eq. estimate of nablaY singularity}
		\left| t^{\alpha-1}\nabla Y(t,x) \right|\le \left\{
		\begin{aligned}
			&C t^{-\alpha-1}|x|^{3-N}\ &&\text{if}\ N\ge4;\\
			&C t^{-\frac{\alpha(N-1)}{2}-1}\ &&\text{if}\ N\le 3
		\end{aligned}
		\right.
	\end{equation}
	follow.
\end{prop}

We shall use the following statement for the decay estimate of the Duhamel term.

\begin{prop}\label{prop. decay estimate for Duhamel term}
	Let $a, b<1$, $A<N$, $B>0$. Suppose that a nonnegative function $f(t,x)$ satisfies
	\begin{equation}
		f(t,x)\le \left\{
		\begin{aligned}
			&Ct^{-a}|x|^{-A},\ &&\text{for}\ |x|\le 1,\\
			&Ct^{-b}|x|^{-B},\ &&\text{for}\ |x|\ge 1
		\end{aligned}
		\right.
	\end{equation}
	for $t>0$ and $x\in \mathbf{R}^N\setminus\{0\}$. Then, it follows that
	\begin{equation}
		\left| D[f](1,x) \right|,\ \left| \nabla D[f](1,x) \right|\le C |x|^{-B}
	\end{equation}
	for large enough $|x|$.
\end{prop}

\begin{proof}
	For $m=0$ or $m=1$, decompose
	\begin{equation}
		\begin{aligned}
			&\nabla^{m}D[f](1,x)\\
			&= \int\limits_{0}^{1}\left( \int\limits_{  |x-y|\le (1-s)^{\alpha/2}  } + \int\limits_{  |x-y|\ge (1-s)^{\alpha/2}  } \right) (1-s)^{\alpha-1}\nabla^{m}Y(1-s, x-y) f(s,y) \, dy \, ds\\
			&=: \int\limits_{0}^{1} \left( I_1(s,x)+I_2(s,x) \right) \, ds.
		\end{aligned}
	\end{equation} 
	
	\noindent\textbf{Step. 1} Firstly, we shall obtain an estimate of $ \left| \int\limits_{0}^{1} I_1(s,x) ds\right|$. Note that if $|x-y|\le (1-s)^{\alpha/2} $, then
	\begin{equation}
		|x|-|y|\le |x-y| \le (1-s)^{\alpha/2}\le 1.
	\end{equation}
	So one gain $|y|\ge|x|- 1$. Therefore, $|y|\ge 1$ holds for large enough $|x|$. Thus, by the assumption, it follows that
	\begin{equation}
		\begin{aligned}
			&| I_1(s,x) |\\
			&\le C \int\limits_{  |x-y|\le (1-s)^{\alpha/2}  } (1-s)^{\alpha-1} \left|\nabla^m Y(1-s, x-y)\right| s^{-b} |y|^{-B} \, dy\\
			&\le C  \int\limits_{  |z|\le (1-s)^{\alpha/2}  } (1-s)^{\alpha-1} \left|\nabla^m Y(1-s, z) \right|s^{-b} |x-z|^{-B} \, dz\\
			&\le C |x|^{-B} \int\limits_{  |z|\le (1-s)^{\alpha/2} } (1-s)^{\alpha-1} \left|\nabla^m Y(1-s, z)\right| s^{-b} \left( 1-\frac{|z|}{|x|} \right)^{-B} \, dz\\
			&\le C |x|^{-B} \int\limits_{  |z|\le (1-s)^{\alpha/2} } (1-s)^{\alpha-1} \left|\nabla^m Y(1-s, z) \right|s^{-b} \, dz
		\end{aligned}
	\end{equation}
	for large enough $|x|$. Now, by estimates \eqref{eq. estimate of Y singularity} and \eqref{eq. estimate of nablaY singularity}, we can check that
	\begin{equation}
		(1-s)^{\alpha-1} \int\limits_{  |z|\le (1-s)^{\alpha/2} } \left| \nabla^m Y(1-s, z) \right| \, dz \le C (1-s)^{ \frac{\alpha}{2}(2-m)-1 }
	\end{equation}
	for any $N\ge 1$ and $m=0,1$. Indeed, if $N>4$ or $N=4$ and $m=1$, by \eqref{eq. estimate of Y singularity} and \eqref{eq. estimate of nablaY singularity},
	\begin{equation}
		\begin{aligned}
			&(1-s)^{\alpha-1} \int\limits_{  |z|\le (1-s)^{\alpha/2}  } \left| \nabla^m Y(1-s, z) \right| \, dz \\
			&\le C (1-s)^{-\alpha-1} \int\limits_{|z|\le (1-s)^{\alpha/2}} |z|^{4-N-m} \, dz\\
			&\le C (1-s)^{\alpha-\frac{\alpha m}{2}-1}
		\end{aligned}
	\end{equation}
	follows. If $N\ge 3$, then again by \eqref{eq. estimate of Y singularity} and \eqref{eq. estimate of nablaY singularity},
	\begin{equation}
		\begin{aligned}
			&(1-s)^{\alpha-1} \int\limits_{  |z|\le (1-s)^{\alpha/2}  } \left| \nabla^m Y(1-s, z) \right| \, dz \\
			&\le C(1-s)^{-\frac{\alpha}{2} (N-2+m)-1} \int\limits_{ |z|\le (1-s)^{\alpha/2}  } \, dz\\
			&\le C(1-s)^{\alpha - \frac{\alpha m}{2}-1}
		\end{aligned}
	\end{equation}
	holds. Finally, when $N=4$ and $m=0$, \eqref{eq. estimate of Y singularity} yields that
	\begin{equation}
		\begin{aligned}
			&(1-s)^{\alpha-1} \int\limits_{ |z|\le (1-s)^{\alpha/2} } \left| Y(1-s, z) \right| \, dz \\
			&\le C(1-s)^{-\alpha-1} \int\limits_{ |z|\le (1-s)^{\alpha/2}  } \left[ \log \left(\frac{|z|^{2}}{(1-s)^{\alpha}}\right) +1 \right] \, dz.
		\end{aligned}
	\end{equation}
	On the other hand,
	\begin{equation}
		\begin{aligned}
			&\int\limits_{  |z|\le (1-s)^{\alpha/2}  } \left[ \log \left(\frac{|z|^{2}}{(1-s)^{\alpha}}\right) +1 \right] \, dz\\
			&\le C \int\limits_{0}^{(1-s)^{\alpha/2}} \left[ \log \left(\frac{\rho}{(1-s)^{\alpha/2}}\right) +1 \right]\rho^{N-1} \, d\rho\\
			&\le C(1-s)^{\frac{\alpha N}{2}} \int\limits_{0}^{1} \left( \log \rho +1 \right) \rho^{N-1}\, d\rho\\
			&\le C (1-s)^{\frac{\alpha N}{2}} =C(1-s)^{2\alpha}.
		\end{aligned}
	\end{equation}
	Thus, 
	\begin{equation}
		(1-s)^{\alpha-1} \int\limits_{  |z|\le (1-s)^{\alpha/2}  } \left| Y(1-s, z) \right| \, dz \le C (1-s)^{\alpha-1}
	\end{equation}
	follows.
	
	Therefore, we arrive at
	\begin{equation}
		\left| \int\limits_{0}^{1} I_1(s,x) \, ds \right|\le C |x|^{-B} \int\limits_0^{1} (1-s)^{\frac{\alpha}{2}(2-m)-1} s^{-b} \, ds \le C |x|^{-B}.
	\end{equation}
	
	Next, we deduce the estimate of $\left| \int\limits_0^{1} I_2(s,x)ds. \right|$. We shall decompose the integral domain into the following two subsets: $|y|<|x|/2$ and $|y|>|x|/2$.

	\noindent\textbf{Step. 2} For the estimate of $I_2(s,x)$, firstly we consider the case $|y|<|x|/2$. Note that for any $\beta>0$, there exists a constant $C_{\beta}$ such that 
	\begin{equation}\label{eq. proof of decay exp beta}
		\exp\left( -\sigma \frac{|x-y|^{\frac{2}{2-\alpha}}}{(1-s)^{\frac{\alpha}{2-\alpha}}} \right)\le C_{\beta} |x-y|^{-\beta} (1-s)^{\frac{\alpha \beta}{2}}
	\end{equation}
	for all $x,y \in \mathbf{R^N}$ and $0<s<1$. By \eqref{eq. estimate of Y decay} and \eqref{eq. proof of decay exp beta}, it follows that
	\begin{equation}
		\begin{aligned}
			&\left|\int\limits_{  |x-y|\ge (1-s)^{\alpha/2} } (1-\alpha)^{\alpha-1} \nabla^m Y(1-s, x-y) f(s,y) \, dy\right|\\
			&\le C\int\limits_{  |x-y|\ge (1-s)^{\alpha/2} } (1-s)^{-\frac{\alpha }{2}(N+m)+\alpha-1} \exp\left(-\frac{|x-y|^{\frac{2}{2-\alpha}}}{ (1-s)^{\frac{\alpha}{2-\alpha}} }\right) f(s,y) \, dy\\
			&\le C(1-s)^{\frac{\alpha}{2}(\beta+2-N-m)-1} \int\limits_{ |x-y|\ge (1-s)^{\alpha/2}}|x-y|^{-\beta} f(s,y) \, dy.
		\end{aligned}
	\end{equation}
	Furthermore,  for $|y|<|x|/2$, since $|x-y|\ge |x|-|y|\ge |x|/2$, it follows that
	\begin{equation}
		\begin{aligned}
			&\int\limits_{ \substack{ |x-y|\ge (1-s)^{\alpha/2} \\ |y|<|x|/2 } }  |x-y|^{-\beta} f(s,y) \, dy\\
			&\le C |x|^{-\beta} \int\limits_{ \substack{ |x-y|\ge (1-s)^{\alpha/2} \\ |y|<|x|/2 } }  \left(1-\frac{|y|}{|x|}\right)^{-\beta} f(s,y) \, dy\\
			&\le C |x|^{-\beta} \int\limits_{|y|<|x|/2} f(s,y) \, dy.
		\end{aligned}
	\end{equation}
	Since $A<N$, for $0<s<1$, one obtain
	\begin{equation}
		\begin{aligned}
			&\int\limits_{|y|<|x|/2} f(s,y) \, dy\\
			&\le C s^{-\max(a,b)} \left( \int\limits_{0<|y|<1} |y|^{-A}  dy + \int\limits_{1<|y|<|x|/2} |y|^{-B} \, dy \right)\\
			&\le Cs^{-\max(a,b)} \times \left\{
			\begin{aligned}
				&1\ &&\text{if}\ B>N;\\
				&\log \frac{|x|}{2}\ &&\text{if}\ B=N;\\
				& 1+ |x|^{N-B}\ &&\text{if}\ B\le N.
			\end{aligned}
			\right.
		\end{aligned}
	\end{equation}
	In all cases, we can take $\beta>0$ large enough to obtain
	\begin{equation}
		\int\limits_{ \substack{ |x-y|\ge (1-s)^{\alpha/2} \\ |y|<|x|/2 } }  |x-y|^{-\beta} f(s,y) \, dy  \le C s^{-\max(a,b)} |x|^{-B}.
	\end{equation}
	Thus, we arrive at
	\begin{equation}\label{eq. x-y large1}
		\begin{aligned}
			&\left|\int\limits_{  \substack { |x-y|\ge (1-s)^{\alpha/2} \\ |y|<|x|/2}} (1-\alpha)^{\alpha-1} \nabla^m Y(1-s, x-y) f(s,y) \, dy\right|\\
			&\le C (1-s)^{\frac{\alpha}{2} (\beta+2-N-m) -1 }s^{-\max(a,b)} |x|^{-B}.
		\end{aligned}
	\end{equation}
	
	\noindent\textbf{Step. 3} We shall consider the case $|y|>|x|/2$. By assumption and \eqref{eq. estimate of Y decay}, we get
	\begin{equation}\label{eq. x-y large 2}
		\begin{aligned}
			&\left|\int\limits_{ \substack{ |x-y|\ge (1-s)^{\alpha/2} \\ |y|>|x|/2 } } (1-s)^{\alpha-1} \nabla^m Y(1-s, x-y)  f(s,y) \, dy\right|\\
			&\le C (1-s)^{-\frac{\alpha N}{2} (N+m)+\alpha-1 }s^{-b} \int\limits_{ \substack{ |x-y|\ge (1-s)^{\alpha/2} \\ |y|>|x|/2 } } \exp\left(-\frac{|x-y|^\frac{2}{2-\alpha}}{(1-s)^{\frac{\alpha}{2-\alpha}}}\right) |y|^{-B} \, dy\\
			&\le C (1-s)^{-\frac{\alpha N}{2} (N+m)+\alpha-1 }s^{-b} |x|^{-B}  \int\limits_{\mathbf{R}^N}  \exp\left(-\frac{|z|^\frac{2}{2-\alpha}}{(1-s)^{\frac{\alpha}{2-\alpha}}}\right) \, dz\\
			&\le C (1-s)^{ \frac{\alpha}{2}(2-m) -1 }s^{-b} |x|^{-B}.
		\end{aligned}
	\end{equation}
	
	\noindent\textbf{Step. 4} Now, combining \eqref{eq. x-y large1} and \eqref{eq. x-y large 2}, we obtain
	\begin{equation}
		\begin{aligned}
			&\left| \int\limits_{0}^{1} I_2(s,x) \, ds \right|\\
			&\le C \int\limits_{0}^{1} \left( (1-s)^{\frac{\alpha}{2} (\beta+2-N-m)-1 } s^{-\max(a,b)} + (1-s)^{\frac{\alpha}{2}(2-m)-1} s^{-b} \right)\, ds |x|^{-B}\\
			&\le C |x|^{-B}
		\end{aligned}
	\end{equation}
	if we choose $\beta>N$. Thus, we complete the proof. 
\end{proof}

\subsection{On Wright type functions}

We shall denote the general Wright function as follows:
\begin{equation}
	W_{\rho, \mu}(z):= \sum_{k=0}^{\infty} \frac{z^{k}}{k!\Gamma\left(k\rho +\mu\right)}.
\end{equation}
Then, we see that $h_{\alpha}(\theta)= W_{-\alpha, 1-\alpha}(-\theta)$. For the treatment of the initial data, we shall obtain several properties of $h_{\alpha}$.

\begin{lem}\label{lem. estimate of halpha}
	There exist $c_{\alpha}, C_{\alpha}\in (0,\infty)$ such that
	\begin{equation}
		\inf_{0<\theta<1} h_{\alpha}(\theta)>c_{\alpha} ,\quad \sup_{0<\theta<\infty}h_{\alpha}(\theta)<C_{\alpha}.
	\end{equation}
\end{lem}

\begin{proof}
	Firstly, it is known that
	\begin{equation}\label{eq. decay of halpha exponent}
		0<h_{\alpha}(\theta)\le C e^{-\sigma \theta^{\frac{1}{1-\alpha}} }\quad \text{for all}\ \theta\ge 0
	\end{equation}
	with appropriate constants $C, \sigma>0$. See \cite[Theorem~3.8, p.83]{Jin21}. Therefore, $\sup_{0<\theta<\infty} h_{\alpha}(\theta)<\infty$ follows. On the other hand, by \cite[Lemma~3.5, p.80]{Jin21}, for $\gamma= \max(1-\alpha, \alpha)$, it follows that $\theta\mapsto W_{-\alpha, \gamma}(-\theta)$ is monotonically decreasing and for $0<\theta <1$,
	\begin{equation}
		h_{\alpha}(\theta) \ge \frac{\Gamma(\gamma)}{\Gamma(1-\alpha)} W_{-\alpha, \gamma}(-\theta) \ge \frac{\Gamma(\gamma)}{\Gamma(1-\alpha)} W_{-\alpha, \gamma}(-1)
	\end{equation}
	follows. Moreover, by \cite[(3.26), p.75]{Jin21}, we get
	\begin{equation}
		\begin{aligned}
			W_{-\alpha ,\gamma}(-1)& = \frac{1}{\Gamma(\gamma)} \int\limits_{0}^{1} (1-s)^{\gamma-1} s^{-1} W_{-\alpha, 0} (-s^{-\alpha})ds\\
			&\ge \frac{1}{\Gamma(\gamma)} \int\limits_{1/2}^{1} (1-s)^{\gamma-1} s^{-1} W_{-\alpha ,0}(-s^{-\alpha})ds \\
			&\ge \frac{1}{\Gamma(\gamma)} \int\limits_{1/2}^{1}W_{-\alpha ,0}(-s^{-\alpha})ds.
		\end{aligned}
	\end{equation}
	By \cite[Lemma~3.4, p.79]{Jin21}, for $s\in (1/2, 1)$, since $s^{-\alpha}\in (1, 2^{\alpha})$,
	\begin{equation}
		\begin{aligned}
			&W_{-\alpha,0} (-s^{-\alpha})\\
			&= \frac{1}{\pi (1-\alpha)}\int\limits_{0}^{\pi} \left( \frac{s^{-\alpha} \sin(\alpha \varphi) }{\sin \varphi} \right)^{\frac{1}{1-\alpha}}
			\frac{\alpha \sin (1-\alpha )\varphi}{\sin \alpha \varphi}\\
			&\hspace{3cm}\times\exp\left( -s^{-\alpha} \left(  \frac{s^{-\alpha} \sin\alpha \varphi}{\sin \varphi}  \right)^{\frac{\alpha }{1-\alpha}} \frac{\sin (1-\alpha)\varphi}{\sin\varphi} \right) d\varphi\\
			&\ge \frac{1}{\pi (1-\alpha)} \int\limits_{0}^{\pi}\left( \frac{ \sin(\alpha \varphi) }{\sin \varphi} \right)^{\frac{1}{1-\alpha}}
			\frac{\alpha \sin (1-\alpha )\varphi}{\sin \alpha \varphi}\\
			&\hspace{3cm}\times\exp\left( -2^{\alpha} \left(  \frac{2^{\alpha} \sin\alpha \varphi}{\sin \varphi}  \right)^{\frac{\alpha }{1-\alpha}} \frac{\sin (1-\alpha)\varphi}{\sin\varphi} \right) d\varphi\\
			&=: C_{\alpha}\neq0.
		\end{aligned}
	\end{equation}
	In conclusion,
	\begin{equation}
		\begin{aligned}
			h_{\alpha} (\theta)\ge \frac{\Gamma(\gamma)}{\Gamma(1-\alpha)} \cdot \frac{1}{\Gamma(\gamma)} \int\limits_{1/2}^{1} C_{\alpha} ds = \frac{C_{\alpha}}{2 \Gamma(1-\alpha)} \neq 0
		\end{aligned}
	\end{equation}
	for $0<\theta<1$.
\end{proof}

The following statement is used to evaluate a singularity of $P_{\alpha}|\cdot|^{-\frac{2}{p-1}}$ and $P_{\alpha}(t)\delta_0$.

\begin{prop}\label{prop. singularity of the halpha integral}
	For $\beta\ge 1$, it follows that
	\begin{equation}
		\int\limits_{0}^{\infty} h_{\alpha}(\theta) \theta^{-\beta} e^{-\frac{q}{\theta}}d\theta \simeq\left\{
		\begin{aligned}
			& q^{1-\beta}\ &&\text{if}\ \beta>1,\\
			& \left| \log q \right| \ &&\text{if}\ \beta=1
		\end{aligned}
		\right.
	\end{equation}
	for sufficiently small $q>0$.
\end{prop}
\begin{proof}
	For $\beta>1$, by Lemma~\ref{lem. estimate of halpha},
	\begin{equation}
		\begin{aligned}
			\int\limits_{0}^{\infty} h_{\alpha}(\theta) \theta^{-\beta} e^{-\frac{q}{\theta}}d\theta&\le \left(\sup_{0<\theta<\infty} h_{\alpha}(\theta)\right) \int\limits_{0}^{\infty} \theta^{-\beta}e^{-\frac{q}{\theta}}d\theta\\
			&\le C \int\limits_{0}^{\infty} w^{\beta-2} e^{-w}dw q^{1-\beta}\le C q^{1-\beta}.
		\end{aligned}
	\end{equation}
	On the other hand, if $q>0$ is sufficiently small, again by Lemma~\ref{lem. estimate of halpha},
	\begin{equation}
		\begin{aligned}
			\int\limits_{0}^{\infty} h_{\alpha}(\theta) \theta^{-\beta} e^{-\frac{q}{\theta}}d\theta&\ge \left( \inf_{0<\theta<1} h_{\alpha}(\theta) \right)\int\limits_{0}^{1} \theta^{-\beta}e^{-\frac{q}{\theta}}d\theta\\
			&\ge C \int\limits_{q}^{\infty} w^{\beta-2} e^{-w}dw q^{1-\beta}\\
			&\ge C\int\limits_{1}^{\infty} w^{\beta-2} e^{-w}dw q^{1-\beta}\ge C q^{1-\beta}.
		\end{aligned}
	\end{equation}
	Suppose that $\beta=1$. Then, by using Lemma~\ref{lem. estimate of halpha} and the integrability of $h_{\alpha}(\theta)$ for large $\theta>0$ (see \eqref{eq. integral of halpha} or \eqref{eq. decay of halpha exponent}), we get
	\begin{equation}
		\begin{aligned}
			\int\limits_{0}^{\infty}  h_{\alpha}(\theta) \theta^{-1} e^{-\frac{q}{\theta}}d\theta&= \left( \int\limits_{0}^{1} + \int\limits_{1}^{\infty} \right) h_{\alpha}(\theta) \theta^{-1} e^{-\frac{q}{\theta}}d\theta\\
			&\simeq \int\limits_{0}^{1} \theta^{-1} e^{-\frac{q}{\theta}}d\theta + \int\limits_{1}^{\infty} h_{\alpha}(\theta)\theta^{-1}d\theta\\
			&\simeq \int\limits_{0}^{1} \theta^{-1}e^{-\frac{q}{\theta}}d\theta +1
		\end{aligned}
	\end{equation}
	since for small $q$ and $1<\theta<\infty$, we have $e^{-1 }<e^{-\frac{q}{\theta}}<1$. Moreover, 
	\begin{equation}
		\begin{aligned}
			\int\limits_{0}^{1} \theta^{-1} e^{-\frac{q}{\theta}}d\theta  & = \int\limits_{q}^{\infty} w^{-1} e^{-w}dw\\
			&= \left(\int\limits_{q}^{1} + \int\limits_{1}^{\infty}\right) w^{-1} e^{-w}dw\\
			&\simeq \int\limits_{q}^{1} w^{-1}dw+1 =-\log q+1.
		\end{aligned}
	\end{equation}
	Then, we complete the proof.
\end{proof}

\section{Discussion for the case $p>p_F$}\label{sec. subcritical}

This section is devoted to proving Theorems~\ref{Theo. p>pF} and \ref{Theo. p>pF profile}.

\subsection{Existence and convergence to the initial data}

In this subsection, we shall obtain a solution with the self-similarity \eqref{eq. def of self similar alpha < 1} of the integral equation \eqref{eq. integral equation} with $\mu (x)= \ell |x|^{-\frac{2}{p-1}}$ via the fixed point argument. Moreover, the convergence to the initial data \eqref{eq. large R subcritical} shall be deduced in Proposition~\ref{prop. large R subcritical}. 

\begin{prop}\label{prop. mild solution for subcritical}
	Suppose that $p>p_F$. For sufficiently small $\ell>0$, there exists a radially symmetric, nonincreasing and nonnegative function $u(t,x)$ which satisfies \eqref{eq. integral equation} with $\mu(x)= \ell |x|^{-\frac{2}{p-1}}$ for $t>0$ and  $x\in \mathbf{R}^N$ with the self-similarity \eqref{eq. def of self similar alpha < 1}. Furthermore, for any $q$ satisfying
	\begin{equation}
		q_c<q< \frac{q_c}{(2-p)_{+}}\ \text{and}\ p\le q,
	\end{equation}
	there exists $C=C_q$ such that,
	\begin{equation}\label{eq. Lq estimate under q*}
		\| u(t)\|_{L^q}\le C t^{-\frac{\alpha N}{2}\left(\frac{1}{q_c} -\frac{1}{q} \right)}\quad \text{for all}\quad t>0.
	\end{equation}
\end{prop}

We interpret $q< \frac{q_c}{(2-p)_+}$ as $q<\infty$ when $p\ge 2$. That is, any large $q$ can be admitted. Similar notation shall be often used later.

\begin{proof}
	
	\noindent\underline{\textbf{Step 1.} Fixed point argument}
	
	The essential idea is based on the proof of \cite[Theorem~1]{BreCaz96}. Take $q$ so that
	\begin{equation}\label{eq. Brezis Cazenave range of q}
		q_c< q< pq_c \quad \text{and}\quad p\le q.
	\end{equation}
	Note that the conditions \eqref{eq. Brezis Cazenave range of q} guarantee that
	\begin{equation}\label{eq. proof fixed pnt 1}
		q_c<q\ \Rightarrow\ \frac{N}{2}\left( \frac{p}{q}-\frac{1}{q} \right)<1
	\end{equation}
	and
	\begin{equation}\label{eq. proof fixed pnt 2}
		q<pq_c\ \Rightarrow\ \frac{N}{2}\left( \frac{1}{q_c}-\frac{1}{q} \right)<\frac{1}{p}.
	\end{equation}
	Let
	\begin{equation}
		\begin{aligned}
			X:= &C  \left((0,\infty)  ; L^q \left( \mathbf{R}^N \right) \right)\\
			&\cap\left\{ x\mapsto u(t,x) \text{ is radially symmetric and nonincreasing with respect to }|x| \right\}
		\end{aligned}
	\end{equation}
	and
	\begin{equation}
		\begin{aligned}
			\|u \|_{X}&:=\sup_{t>0}t^{\frac{\alpha N}{2} \left(\frac{1}{q_c}-\frac{1}{q}\right) }\|u(t)\|_{L^q}<\infty,\\
			B_{K}^{X}&:= \left\{ u\in X; \|u\|_{X}\le K,\ u(t,x)\ge 0\ \text{for each $t>0$ and }x\in \mathbf{R}^N \right\}.
		\end{aligned}
	\end{equation}
	We shall obtain a fixed point of a map $\Phi$ defined as follows:
	\begin{equation}
		\Phi (u)(t):=   \ell P_{\alpha}(t)|\cdot|^{-\frac{2}{p-1}} + \int\limits_{0}^{t}(t-s)^{\alpha-1} S_{\alpha}(t-s) u^{p}(s)ds
	\end{equation}
	in $B_{K}^{X}$ for appropriate $K>0$ and $\ell>0$. By Proposition~\ref{prop. rad sym and convolution}, it is guaranteed that $x\mapsto \Phi(u)(t,x)$ is radially symmetric and nonincreasing with respect to $|x|$. Additionally, note that $\Phi(u)(t,x)$ is eventually defined every $x\neq 0$ via Proposition~\ref{prop. rad everywhere}.
	
	Firstly, we shall show that $\Phi$ maps $B_{K}^{X}$ into itself. By the semigroup estimate \eqref{eq. LpLq Lorentz}, since $|\cdot |^{-\frac{2}{p-1}} \in L^{q_c,\infty}(\mathbf{R}^N)$, one has 
	\begin{equation}\label{eq. Lq of P alpha}
		\| P_{\alpha}(t) |\cdot|^{-\frac{2}{p-1}} \|_{L^q} \le C \int\limits_{0}^{\infty} h_{\alpha}(\theta) \theta^{-\frac{N}{2}\left(\frac{1}{q_c}-\frac{1}{q}\right)}d\theta t^{-\frac{\alpha N}{2} \left( \frac{1}{q_c}-\frac{1}{q}\right)}.
	\end{equation}
	Since $q<pq_c$, by \eqref{eq. integral of halpha} and \eqref{eq. proof fixed pnt 2},
	\begin{equation}\label{eq. halpha p alpha}
		\int\limits_{0}^{\infty} h_{\alpha}(\theta) \theta^{-\frac{N}{2}\left(\frac{1}{q_c}-\frac{1}{q}\right)}d\theta= \frac{\Gamma\left(1-\frac{N}{2}\left( \frac{1}{q_c}-\frac{1}{q} \right)\right)}{\Gamma \left(1- \frac{\alpha N}{2} \left(\frac{1}{q_c}-\frac{1}{q}\right)\right) }<\infty.
	\end{equation}
	Moreover, since $q_c<q$ and $q<pq_c$, by \eqref{MPMQ lambdaN},
	\begin{equation}
		\begin{aligned}
			\left\| D[u^p](t) \right\|_{L^q} &\le C \int\limits_{0}^{t} (t-s)^{\alpha-1} \left\| S_{\alpha}(t-s) u^{p}(s) \right\|_{L^q} ds\\
			&\le C  \int\limits_{0}^{\infty} h_{\alpha}(\theta) \theta^{1-\frac{N}{2}\left(\frac{p}{q}-\frac{1}{q}\right)} d\theta \int\limits_{0}^{t} (t-s)^{\alpha-1 - \frac{\alpha N}{2}\left(\frac{p}{q}-\frac{1}{q}\right)} \| u(s)\|_{L^q}^{p}ds.
		\end{aligned}
	\end{equation}
	Here, since $q_c<q$, by \eqref{eq. integral of halpha} and \eqref{eq. proof fixed pnt 1}, we have
	\begin{equation}
		\int\limits_{0}^{\infty} h_{\alpha}(\theta) \theta^{1-\frac{N}{2}\left(\frac{p}{q}-\frac{1}{q}\right)} d\theta = \frac{\Gamma\left(  2- \frac{N}{2} \left(\frac{p}{q}-\frac{1}{q}\right) \right)}{\Gamma\left(1+\alpha- \frac{\alpha N}{2} \left(\frac{p}{q}-\frac{1}{q}\right) \right)}<\infty.
	\end{equation}
	Thus, we get by \eqref{eq. Beta function}, and \eqref{eq. proof fixed pnt 1}, \eqref{eq. proof fixed pnt 2},
	\begin{equation}
		\begin{aligned}
			\left\| D[u^p](t) \right\|_{L^q} &\le CK^p  \int\limits_{0}^{t} (t-s)^{\alpha-1 - \frac{\alpha N}{2}\left(\frac{p}{q}-\frac{1}{q}\right)} s^{-\frac{\alpha N}{2}\left(\frac{1}{q_c}-\frac{1}{q}\right)p} ds\\
			&\le CK^p t^{-\frac{\alpha N}{2}\left(\frac{1}{q_c}-\frac{1}{q}\right)}.
		\end{aligned}
	\end{equation}
	Therefore, for any $u\in B_{K}^{X}$, we obtain
	\begin{equation}
		\left\| \Phi(u) \right\|_{X}\le C \ell + CK^{p}.
	\end{equation}
	Take $\ell >0$ and $K>0$ small enough so that $ \left\| \Phi(u) \right\|_{X}\le C\ell + CK^{p}\le K$, i.e., $\Phi(u)\in B_{K}^{X}$. In the same way, we conclude that $\Phi: B_{K}^{X}\to B_{K}^{X}$ is a contraction for sufficiently small $K>0$. 
	
	\vspace{1ex}\noindent\underline{\textbf{Step 2.} Self-similarity} The fixed point $u\in X$ obtained in Step~1 fulfills the self-similarity \eqref{eq. def of self similar alpha < 1}. Indeed,
	\begin{equation}
		\begin{aligned}
			\| u_{\lambda}\|_{X} &= \lambda^{\frac{2\alpha}{p-1}} \sup_{t>0} t^{\frac{\alpha N}{2}\left(\frac{1}{q_c}-\frac{1}{q}\right)} \left\| u\left(\lambda^2t, \lambda^{\alpha} \cdot\right) \right\|_{L^q}\\
			&= \lambda^{\frac{2\alpha}{p-1}  -\alpha N\left(\frac{1}{q_c} -\frac{1}{q} \right) -\frac{\alpha N}{q} } \sup_{t>0} \left(\lambda^{2} t\right)^{\frac{\alpha N}{2}\left(\frac{1}{q_c}-\frac{1}{q}\right)} \left\| u\left( \lambda^2t \right) \right\|_{L^q}\\
			&= \left\| u \right\|_{X}\le K.
		\end{aligned} 
	\end{equation}
	Therefore, it holds that $u_{\lambda}\in B_{K}^{X}$. On the other hand, $u_{\lambda}$ is also the fixed point of $\Phi$. Thus, by the uniqueness guaranteed by the fixed point theorem, we arrive at $u_{\lambda}=u$. 
	
	\vspace{1ex}\noindent\underline{\textbf{Step 3.} Estimate \eqref{eq. Lq estimate under q*}} The estimate \eqref{eq. Lq estimate under q*} for all $q<\frac{q_c}{(2-p)_+}$ can be obtained by the standard iteration argument. We remark that the significant difference from the classical heat equation is that the term $P_{\alpha}|\cdot|^{-\frac{2}{p-1}}$ cannot be $L^{\infty}$ provided $p\le 2$. We only gain \eqref{eq. Lq of P alpha} if \eqref{eq. halpha p alpha} is true, that is, $q<\frac{q_c}{(2-p)_+}$. Thus, the iteration argument \textit{stops} before $q$ reaches $\frac{q_c}{(2-p)_+}$.
\end{proof}

\begin{rem}\label{rem. singularity of u subcritical}
	{\rm 
		By \eqref{eq. singularity estimate via Lorentz} and  \eqref{eq. Lorentz le Lebesgue}, the estimate \eqref{eq. Lq estimate under q*} yields
		\begin{equation}\label{eq. singularity of u subcritical}
			u(t,x) \le C t^{-\frac{\alpha N}{2}\left(\frac{1}{q_c}-\frac{1}{q}\right)} |x|^{-\frac{N}{q}}
		\end{equation}
		since $x\mapsto u(t,x)$ is radially symmetric and nonincreasing with respect to $|x|$.
	}
\end{rem}

\begin{rem}
	{\rm 
		With suitable modifications, we can obtain solutions that are not necessarily radially symmetric even if we consider initial data of the form
		\begin{equation}
			u(0,x) = a \left(\frac{x}{|x|}\right) |x|^{-\frac{2}{p-1}}
		\end{equation}
		for $a\in L^{\infty} \left(\mathbf{S}^{N-1}\right)$ under the condition that $\|a\|_{L^{\infty} \left(\mathbf{S}^N\right)}$ is sufficiently small. Furthermore, we can admit possibly sign-changing solutions by the same argument as in the proof of Proposition~\ref{prop. mild solution for subcritical}.
		
		However, in this paper, since we want to mainly focus on the behavior of self-similar solutions near $x=0$, we have chosen to only consider radially symmetric ones. In addition, we impose nonnegativity in order to ensure the estimates of solutions from below, which cannot be obtained for nonnegative ones in general.
	}
\end{rem}

\begin{rem}
	{\rm We use \eqref{eq. LpLq Lorentz} for the estimate of $\| P_{\alpha}(t)|\cdot|^{-\frac{2}{p-1}}\|_{L^q}$. Actually, we can obtain the desired estimate via a direct representation by Proposition~\ref{prop. representation of singular initial data} below.
	}
\end{rem}

Now we shall prove that the fixed point obtained in Proposition~\ref{prop. mild solution for subcritical} satisfies \eqref{eq. large R subcritical}. In particular, convergence to its initial data $ \ell |x|^{-\frac{2}{p-1}}$ is verified. See Remark~\ref{rem. convergence to the initial data}. We need some direct representation of $P_{\alpha}(t)|\cdot|^{-\frac{2}{p-1}}$. See \cite[Section~3]{CazeWei98} for analogous results, though their arguments mainly focus on the Schr\"{o}dinger group.

\begin{prop}\label{prop. representation of singular initial data}
	Let $0<A<N$. Then, for any $t>0$ and $x\in \mathbf{R}^N$, if follows that
	\begin{equation}
		\begin{aligned}
			\left(e^{t\Delta}|\cdot|^{-A} \right)(x)&=t^{-\frac{A}{2}}e^{-\frac{|x|^2}{4t}} \frac{\Gamma\left(  \frac{N-A}{2}\right)}{\Gamma(\frac{N}{2})}  4^{-\frac{A}{2}} {}_1F_1\left( \frac{N-A}{2}; \frac{N}{2};\frac{|x|^2}{4t} \right)\\
			&= t^{-\frac{A}{2}} \frac{4^{-\frac{A}{2}} }{\Gamma\left( \frac{A}{2} \right)} \int\limits_{0}^{1 } s^{\frac{A}{2}-1} \left(1-s\right)^{\frac{N-A}{2}-1} e^{-\frac{|x|^2}{4t}s}ds.
		\end{aligned}
	\end{equation}
\end{prop}

\begin{proof}
	By Proposition~\ref{prop. semigroup represent for rad sym}, we have the  following representation:
	\begin{equation}
		\left(e^{t\Delta}|\cdot|^{-A}\right)(x)= \frac{1}{2}t^{-1} e^{-\frac{|x|^2}{4t}}|x|^{-\nu} \int\limits_{0}^{\infty} e^{-\frac{r^2}{4t}} I_{\nu}\left( \frac{|x|r}{2t} \right)r^{\frac{N}{2}-A}dr
	\end{equation}
	where $\nu = \frac{N}{2}-1$. On the other hand, by \eqref{eq. integral of modified Bessel}, we obtain
	\begin{equation}
		\begin{aligned}
			&\int\limits_{0}^{\infty} e^{-\frac{r^2}{4t}} I_{\nu}\left( \frac{|x|r}{2t} \right)r^{\frac{N}{2}-A}dr\\
			&= 2^{-\nu-1} \left(\frac{|x|}{2t}\right)^{\nu} \left( 4t \right)^{\frac{N-A}{2}} \frac{\Gamma\left(  \frac{N-A}{2}\right)}{\Gamma(\frac{N}{2})}{}_1F_1\left( \frac{N-A}{2}; \frac{N}{2};\frac{|x|^2}{4t} \right).
		\end{aligned}
	\end{equation}
	Therefore,
	\begin{equation}
		\left(e^{t\Delta}|\cdot|^{-A}\right)(x)=t^{-\frac{A}{2}}e^{-\frac{|x|^2}{4t}} \frac{\Gamma\left( \frac{N-A}{2}\right)}{\Gamma(\frac{N}{2})}  4^{-\frac{A}{2}} {}_1F_1\left( \frac{N-A}{2}; \frac{N}{2};\frac{|x|^2}{4t} \right)
	\end{equation}
	follows. Moreover, by the integral representation of the generalized hypergeometric function \eqref{eq. integral rep. of hypergeometric}, we get
	\begin{equation}
		\left(e^{t\Delta}|\cdot|^{-A}\right)(x)=t^{-\frac{A}{2}} \frac{4^{-\frac{A}{2}} }{\Gamma\left( \frac{A}{2} \right)} \int\limits_{0}^{1 } s^{\frac{A}{2}-1} \left(1-s\right)^{\frac{N-A}{2}-1} e^{-\frac{|x|^2}{4t}s}ds.
	\end{equation}
	Thus, we complete the proof.
\end{proof}

By using Proposition~\ref{prop. representation of singular initial data}, we can deduce estimates for space singularity of $P_{\alpha}(t) |\cdot|^{-A}$ and $S_{\alpha}(t) |\cdot|^{-A}$.

\begin{prop}\label{prop. representation of Palpha singular init data}
	Suppose that $0<A<N$. Let $R:=|x|^2/t^{\alpha}$. Then, the following hold:
	\begin{equation}
		\left( P_{\alpha}(t)|\cdot|^{-A} \right) (x) \le |x|^{-A} \left(1+ CR^{-1} \right),\quad \left( S_{\alpha}(t)|\cdot|^{-A} \right) (x) \le C |x|^{-A} \left(1+ R^{-1} \right)
	\end{equation}
	for $t>0$ and $x\neq 0$.
\end{prop}
\begin{proof}
	The essence of proof is the same for both cases $P_{\alpha}(t)|\cdot|^{-A}$ and $S_{\alpha}(t)|\cdot|^{-A}$. Therefore we shall only show the proof for $P_{\alpha}(t)|\cdot|^{-A}$.
	By Proposition~\ref{prop. representation of singular initial data}, we have the following representation:
	\begin{equation}
		\begin{aligned}
			&\left( P_{\alpha}(t)|\cdot|^{-A} \right) (x) \\
			&= \int\limits_{0}^{\infty} h_{\alpha}(\theta)\left(  e^{t^{\alpha}\theta\Delta } |\cdot|^{-A} \right) (x) d\theta\\
			&=t^{-\frac{A\alpha}{2}} 4^{-\frac{A}{2}}
			\frac{\Gamma\left( \frac{N-A}{2} \right)}{\Gamma\left(\frac{N}{2}\right)} \int\limits_{0}^{\infty} h_{\alpha} (\theta) \theta^{-\frac{A}{2}} e^{-\frac{|x|^2}{4t^{\alpha}\theta}} {}_1F_1\left( \frac{N-A}{2}; \frac{N}{2};\frac{|x|^2}{4t^{\alpha}\theta} \right)d\theta.
		\end{aligned}
	\end{equation}
	We use the following estimate
	\begin{equation}\label{eq. estimate of 1F1}
		{}_1F_1\left( \eta; \gamma ;u \right) =
		\left\{
		\begin{aligned}
			&\frac{\Gamma(\gamma)}{\Gamma(\eta)} e^u u^{\eta-\gamma}\left(1+ O(u^{-1})\right)\ &&\text{as}\ u\to \infty,\\
			&\simeq 1,\ &&\text{as}\ u\to 0.
		\end{aligned}
		\right.
	\end{equation}
	See for instance \cite[(9.12.8)]{Lebedev72}. Set
	\begin{equation}\label{eq. decomposition of 1F1}
		{}_1F_1(\eta;\gamma;u) - \frac{\Gamma(\gamma)}{\Gamma(\eta)} e^{u}u^{\eta-\gamma} =:k(u),
	\end{equation}
	Then, we see that $|g(u)|\le C e^{u}u^{\eta-\gamma-1}$ if $\eta-\gamma-1\le 0$, in particular if $\eta-\gamma<0$. Therefore, by \eqref{eq. decomposition of 1F1} with $\eta=\frac{N-A}{2}$ and $\gamma=\frac{N}{2}$,  we get
	\begin{equation}
		\begin{aligned}
			&P_{\alpha}(t)|x|^{-A}\\
			&=t^{-\frac{A\alpha}{2}}4^{-\frac{A}{2}}  \frac{\Gamma\left(\frac{N-A}{2}\right)}{\Gamma\left(N/2\right)} \int\limits_{0}^{\infty} h_{\alpha}(\theta) \theta^{-\frac{A}{2}} e^{-\frac{|x|^2}{4t^{\alpha}\theta}} {}_1F_1\left(\frac{N-A}{2}; \frac{N}{2};\frac{|x|^2}{4t^{\alpha}\theta}\right)d\theta\\
			&=t^{-\frac{A\alpha}{2}}4^{-\frac{A}{2}} \frac{\Gamma\left(\frac{N-A}{2}\right)}{\Gamma\left(\frac{N}{2}\right)} \int\limits_{0}^{\infty} h_{\alpha}(\theta) \theta^{-\frac{A}{2}} e^{-\frac{|x|^2}{4t^{\alpha}\theta}}\\
			&\hspace{4cm}\times\left( \frac{\Gamma\left(\frac{N}{2}\right)}{\Gamma\left( \frac{N-A}{2} \right)} e^{\frac{|x|^2}{4t^{\alpha}\theta}}
			\left(\frac{|x|^2}{4t^{\alpha}\theta}\right)^{-\frac{A}{2}} + k\left(\frac{|x|^2}{4t^{\alpha}\theta}\right)  \right)d\theta\\
			&= |x|^{-A} + Ct^{-\frac{ A\alpha}{2}} \int\limits_{0}^{\infty}h_{\alpha}(\theta) \theta^{-\frac{A}{2}} e^{-\frac{|x|^2}{4t^{\alpha}\theta}} k\left(\frac{|x|^2}{4t^{\alpha}\theta}\right) d\theta.
		\end{aligned}
	\end{equation}
	On the other hand, by \eqref{eq. integral of halpha}, we can deduce that
	\begin{equation}
		\begin{aligned}
			t^{-\frac{A\alpha}{2}}\int\limits_{0}^{\infty}h_{\alpha}(\theta)\theta^{-\frac{A}{2}} e^{-\frac{|x|^2}{4t^{\alpha}\theta}} k\left(\frac{|x|^2}{4t^{\alpha}\theta}\right) d\theta &\le C t^{-\frac{A\alpha}{2}}\int\limits_0^{\infty}h_{\alpha}(\theta) \theta^{-\frac{A}{2}} \left(\frac{|x|^2}{4t^{\alpha}\theta}\right)^{-\frac{A}{2}-1}d\theta\\
			&\le C t^{\alpha} |x|^{-A-2}\\
			&\le C |x|^{-A} R^{-1}.
		\end{aligned}
	\end{equation}
	Thus, we obtain the conclusion.
\end{proof}

\begin{prop}\label{prop. large R subcritical}
	Let $R=|x|^{2}/t^{\alpha}$. For sufficiently large $R>0$, the asymptotic behavior \eqref{eq. large R subcritical} holds. In particular, \eqref{eq. converge to initial data subcritical} follows.
\end{prop}
\begin{proof}
	Take $q$ so that $q_c<q<pq_c$ and $p\le q$. Then, by Proposition~\ref{prop. mild solution for subcritical} and \eqref{MPMQ lambdaN}, we get
	\begin{equation}
		\begin{aligned}
			\| D[u^p](t)\|_{ L^{\frac{q}{p},\infty}}\le \left\| D[u^p](t) \right\|_{L^{\frac{q}{p}}} &\le C \int\limits_{0}^{t} (t-s)^{\alpha-1} \|u(s)\|_{L^q}^{p}ds\\
			&\le C \int\limits_{0}^{t} (t-s)^{\alpha-1}s^{-\frac{\alpha N}{2}\left(\frac{1}{q_c}-\frac{1}{q}\right)p}ds\\
			&\le C t^{-\frac{\alpha N}{2}\left(\frac{1}{q_c}- \frac{p}{q}\right)}.
		\end{aligned}
	\end{equation}
	In particular, by \eqref{eq. singularity estimate via Lorentz}, it follows that $D[u^p](t,x)\le C t^{-\frac{\alpha N}{2} \left(\frac{1}{q_c}-\frac{p}{q}\right)}|x|^{-\frac{pN}{q}}$. Since $q<pq_c$, we see that
	\begin{equation}
		\frac{pN}{q}>\frac{2}{p-1}.
	\end{equation}
	Set $2\delta:= \frac{pN}{q}-\frac{2}{p-1}>0$. Then, we derive
	\begin{equation}
		D[u^p](t,x) \le C |x|^{-\frac{2}{p-1}} |x|^{-2\delta} t^{ \alpha \delta}= C |x|^{-\frac{2}{p-1}} R^{-\delta}.
	\end{equation}
	Therefore, by Proposition~\ref{prop. representation of Palpha singular init data} with $A=\frac{2}{p-1}$, it follows that
	\begin{equation}
		\begin{aligned}
			u(t,x)&=  \ell \left( P_{\alpha}(t)|\cdot|^{-\frac{2}{p-1}} \right)(x)+ D[u^p](t,x)\\
			&= \ell |x|^{-\frac{2}{p-1}} + |x|^{-\frac{2}{p-1}}\left( O\left(R^{-1}\right) +  O\left(R^{-\delta}\right) \right).
		\end{aligned}
	\end{equation}
	Therefore, $u(t,x)= \left(\ell + O \left(R^{-\epsilon}\right)\right)|x|^{-\frac{2}{p-1}}$
	with $\epsilon = \min (1, \delta)$ follows. In particular, we can take
	\begin{equation}\label{eq. exact value of epsilon}
		\epsilon\left\{
		\begin{aligned}
			&= \frac{N}{2}- \frac{1}{p-1}\quad &&\text{if}\ q_c \le p,\\
			&<1 \quad &&\text{if}\ p<q_c.
		\end{aligned}
		\right.
	\end{equation}
\end{proof}

Now, Propositions~\ref{prop. mild solution for subcritical} and \ref{prop. large R subcritical} yield the existence of the solution of the integral equation corresponds to the Cauchy problem \eqref{eq. Cauchy problem for subcritical} with self-similarity and \eqref{eq. converge to initial data subcritical}. In the next subsection, we shall obtain the space regularity of the integral solution and prove that it actually fulfills the differential equation \eqref{eq. time fractional Fujita} for $t>0$ and $x\neq 0$.

\subsection{Space regularity}

In this subsection, we verify that $u(t,x)$ obtained by Proposition~\ref{prop. mild solution for subcritical} satisfies certain space regularity, and finally guarantee that the equation \eqref{eq. time fractional Fujita} holds for each $t>0$ and $x\neq 0$. As a consequence, the equation of profile \eqref{eq. profile equation time fractional} is also deduced.

We firstly gain the differentiability of $u(t,x)$ with respect to the space variables, and evaluate $\nabla u(t,x)$. After that, we get the decay estimate of $\phi$ and $\phi'$ as $|x|\to \infty$. By using these preparations, we gain the estimate of $\mathcal{I}_{\phi}$. Finally, we arrive at a certain weak form of $u(t,x)$ and its profile $\phi$. Then, the regularity of $\phi$ is guaranteed and the equation \eqref{eq. profile equation time fractional} does have make sense.

Since $u(t,x)$ is nonincreasing with respect to $|x|$, differentiability for almost all $x\neq 0$ holds. The following proposition states the pointwise estimate of $\nabla u(t,x)$ for $x\neq 0$.

\begin{prop}\label{prop. singularity of derivative subcritical}
	Suppose that $p>p_F$. Let $u$ be the solution obtained in Proposition~\ref{prop. mild solution for subcritical}. Then, for each $t>0$, $\nabla u(t,x)$ exists for almost all $x\in \mathbf{R}^N$. Furthermore, for any $r$ satisfying
	\begin{equation}
		\frac{2q_c}{p+1}<r<\frac{2q_c}{(3-p)_+}\ \text{and}\ 1\le r,
	\end{equation}
	there exists $C=C_r$ such that for all $t>0$ and almost all $x\neq 0$,
	\begin{equation}\label{eq. singularity of derivative subcritical}
		\left| \nabla u(t, x) \right| \le Ct^{-\frac{\alpha N}{2}\left(\frac{1}{q_c}-\frac{1}{r}\right)-\frac{\alpha}{2}} |x|^{-\frac{N}{r}}.
	\end{equation}
\end{prop}

\begin{proof}
	For the initial data, by Proposition~\ref{prop. representation of singular initial data} with $A=\frac{2}{p-1}$, we directly compute
	\begin{equation}
		\begin{aligned}
			&\frac{\partial }{\partial |x|}\left(e^{t\Delta}|\cdot|^{-\frac{2}{p-1}}\right)(x)\\
			&= -\frac{|x|}{2t} (4t)^{-\frac{1}{p-1}} \frac{1}{\Gamma\left(\frac{1}{p-1}\right)} \int\limits_{0}^{1} s^{\frac{1}{p-1}} (1-s)^{\frac{N}{2}-\frac{1}{p-1}-1} e^{-\frac{|x|^2}{4t}s}ds.
		\end{aligned}
	\end{equation}
	Thus, provided $\frac{2q_c}{p+1} <r$, we see that
	\begin{equation}
		\begin{aligned}
			&\left| \frac{\partial}{\partial |x|} \left(e^{t\Delta}|\cdot|^{-\frac{2}{p-1}}\right)(x) \right|\\
			&\le C t^{-\frac{1}{p-1}-1} \int\limits_{0}^{1}s^{\frac{1}{p-1}} (1-s)^{\frac{N}{2}-\frac{1}{p-1}-1} \left( |x|^{1+\frac{N}{r}} e^{-\frac{|x|^2}{4t}s} \right)\, ds |x|^{-\frac{N}{r}}\\
			&\le C t^{-\frac{N}{2} \left(\frac{1}{q_c} - \frac{1}{r}\right)-\frac{1}{2} } \int\limits_{0}^{1} s^{\frac{1}{p-1}-\frac{N}{2r} -\frac{1}{2}} (1-s)^{\frac{N}{2} -\frac{1}{p-1}-1}\, ds |x|^{-\frac{N}{r}}\\
			&\le C t^{-\frac{N}{2} \left(\frac{1}{q_c} - \frac{1}{r}\right)-\frac{1}{2} } |x|^{-\frac{N}{r}}.
		\end{aligned}
	\end{equation}
	Therefore, if
	\begin{equation}
		-\frac{ N}{2}\left( \frac{1}{q_c}-\frac{1}{r} \right)-\frac{1}{2}>-1\ \Leftrightarrow\ r<\frac{2q_c}{(3-p)_+},
	\end{equation} 
	then, by \eqref{eq. integral of halpha},
	\begin{equation}
		\begin{aligned}
			&\left| \frac{\partial}{\partial |x|} \left(P_{\alpha}(t)|\cdot|^{-\frac{2}{p-1}} \right)(x) \right|\\
			&\le C \int\limits_{0}^{\infty} h_{\alpha}(\theta) \theta^{-\frac{N}{2}\left(\frac{1}{q_c}-\frac{1}{r}\right)-\frac{1}{2}} \, dr t^{-\frac{\alpha N}{2}\left(\frac{1}{q_c}-\frac{1}{r}\right)} |x|^{-\frac{N}{r}-\frac{\alpha}{2}}\le C t^{-\frac{\alpha N}{2}\left(\frac{1}{q_c}-\frac{1}{r}\right)-\frac{\alpha}{2}} |x|^{-\frac{N}{r}}
		\end{aligned}
	\end{equation}
	follows.
	
	We shall obtain the estimate of $\nabla D[u^p](t,x)$. Note that
	\begin{equation}\label{eq. nabla G}
		\left| \nabla G(t,x) \right| \le C t^{-\frac{N}{2}-\frac{1}{2}} e^{-\frac{|x|^2}{8t}}\le C t^{-\frac{1}{2}}  G\left( 2t, x \right).
	\end{equation}
	Therefore, by the mean value theorem, for suitable $\tau\in (0,1)$, we get
	\begin{equation}
		\begin{aligned}
			&\left| \frac{ D[u^p](t,x+he_i)-D[u^p](t,x) }{h}  \right|\\
			&\le C \int\limits_{0}^{t} \int\limits_{0}^{\infty} h_{\alpha}(\theta) \theta (t-s)^{\alpha-1} \int\limits_{\mathbf{R}^N} \left((t-s)^{\alpha}\theta\right)^{-\frac{1}{2}} G \left( 2(t-s)^{\alpha}\theta, x+ \tau he_i -y \right) u^{p}(y) dy d\theta ds\\
			&= C \int\limits_{0}^{t} \int\limits_{0}^{\infty} h_{\alpha}(\theta) \theta (t-s)^{\alpha-1}\\
			&\hspace{2cm}\times \int\limits_{\mathbf{R}^N} \left((t-s)^{\alpha}\theta\right)^{-\frac{1}{2}} G \left( 2(t-s)^{\alpha}\theta, x+ \tau he_i -y \right) u^{p}(y) dy d\theta ds\\
			&=C \int\limits_{0}^{t} \int\limits_{0}^{\infty} h_{\alpha}(\theta)\theta^{\frac{1}{2}} (t-s)^{\frac{\alpha}{2}-1} \left(e^{2(t-s)^{\alpha}\theta\Delta}u^{p}(s)\right)(x+ \tau he_i) \, d\theta ds. 
		\end{aligned}
	\end{equation}
	We use \eqref{eq. singularity estimate via Lorentz}, where $f$ and $x$ are replaced with $e^{2(t-s)^{\alpha}\theta\Delta}u^{p}(s)$ and $x+\tau h e_i$ respectively to deduce 
	\begin{equation}
		\left(e^{2(t-s)^{\alpha}\theta\Delta}u^{p}(s)\right)(x+ \tau he_i) \le C \left\| e^{2(t-s)^{\alpha}\theta \Delta} u^{p}(s) \right\|_{L^{r,\infty}}  |x+ \tau he_i|^{-\frac{N}{r}}.
	\end{equation}
	Moreover, take $q$ arbitrarily from the range \eqref{eq. Brezis Cazenave range of q}. Then, by \eqref{eq. LpLq Lorentz},
	\begin{equation}
		\left\| e^{ 2 (t-s)^{\alpha}\theta \Delta  }u^{p}(s) \right\|_{L^{r,\infty}} \le C \left(  (t-s)^{\alpha}\theta\right)^{-\frac{N}{2}\left( \frac{p}{q} -\frac{1}{r} \right)} s^{-\frac{\alpha N}{2}\left(\frac{1}{q_c}-\frac{1}{q}\right)p}
	\end{equation}
	follows. Therefore, we arrive at
	\begin{equation} 
		\begin{aligned}
			&\left| \frac{ D[u^p](t,x+he_i)-D[u^p](t,x) }{h}  \right| \\
			&\le C  \int\limits_{0}^{t} \int\limits_{0}^{\infty} h_{\alpha}(\theta) \theta^{\frac{1}{2}-\frac{N}{2}\left(\frac{p}{q}-\frac{1}{r}\right)} \left( t-s \right)^{\alpha -1 - \frac{\alpha N}{2}\left( \frac{p}{q}-\frac{1}{r} \right)-\frac{\alpha }{2}} s^{-\frac{\alpha N}{2}\left(\frac{1}{q_c}-\frac{1}{q} \right)p}  |x+ \tau he_i|^{-\frac{N}{r}} \, d\theta \, ds.
		\end{aligned}
	\end{equation}
	Taking the limit $h\to 0$ and using \eqref{eq. Beta function}, we get
	\begin{equation}
		\begin{aligned}
			&\left| \partial_{x_i} D[u^p](t,x) \right|\\
			&\le C  \int\limits_{0}^{t} \int\limits_{0}^{\infty} h_{\alpha}(\theta) \theta^{\frac{1}{2}-\frac{N}{2}\left(\frac{p}{q}-\frac{1}{r}\right)} \left( t-s \right)^{\alpha -1 - \frac{\alpha N}{2}\left( \frac{p}{q}-\frac{1}{r} \right)-\frac{\alpha }{2}} s^{-\frac{\alpha N}{2}\left(\frac{1}{q_c}-\frac{1}{q} \right)p}\, d\theta \, ds |x|^{-\frac{N}{r}} \\
			&\le C t^{-\frac{\alpha N}{2}\left(\frac{1}{q_c}-\frac{1}{r}\right)-\frac{\alpha}{2}} |x|^{-\frac{N}{r}}
		\end{aligned}
	\end{equation}
	provided $q/p \le r$ and
	\begin{equation}
		N\left(\frac{p}{q}-\frac{1}{r}\right)<1\ \Leftrightarrow\ r<\frac{qN}{pN-q}.
	\end{equation}
	Moreover,  since 
	\begin{equation}
		\sup_{q<pq_c}\frac{qN}{pN-q}= \frac{2q_c}{(3-p)_+},
	\end{equation}
	we can take $r< \frac{2q_c}{(3-p)_+}$ arbitrarily. Then, we finish the proof.
\end{proof}

The next proposition guarantees that the behavior of $\nabla u(1,x)$ for large $|x|$ coincides with $\frac{\partial }{\partial |x|} \left(  \ell |x|^{-\frac{2}{p-1}}\right)=-\frac{2\ell}{p-1} |x|^{-\frac{2}{p-1}-1}$. Compare with \eqref{eq. large R subcritical}, which in particular argues that $u(1,x)$ behaves like $\ell |x|^{-\frac{2}{p-1}}$ as $|x|\to \infty$.

\begin{prop}\label{prop. decay of derivative subcritical}
	Suppose that $p>p_F$. Let $u(t,x)$ be the solution of \eqref{defi. definition of mild solution} obtained by Proposition~\ref{prop. mild solution for subcritical}. Then, it holds that
	\begin{equation}
		\left| \nabla u(1, x) + \frac{2\ell }{p-1}|x|^{-\frac{2}{p-1}-1} \right| \le C |x|^{-\frac{2}{p-1}-2}
	\end{equation}
	for large enough $|x|>0$.
\end{prop}

\begin{proof}
	By Proposition~\ref{prop. mild solution for subcritical} or \eqref{eq. singularity of u subcritical}, for fixed $p<q<pq_c$, it follows that
	\begin{equation}
		|u^p(t,x)|\le C t^{-\frac{\alpha N}{2} \left( \frac{1}{q_c}-\frac{1}{q} \right)p} |x|^{-\frac{pN}{q}}.
	\end{equation}
	On the other hand, by Proposition~\ref{prop. large R subcritical}, for $|x|^2>t^{\alpha}$ and $0<t<1$, we have
	\begin{equation}
		|u^{p}(t,x)|\le C R^{-\epsilon p}|x|^{-\frac{2p}{p-1}}\le C t^{\alpha \epsilon p}|x|^{-\frac{2}{p-1} -2-2\epsilon p}
	\end{equation}
	for $\epsilon>0$ given by \eqref{eq. exact value of epsilon}.Then, we use Proposition~\ref{prop. decay estimate for Duhamel term} with $f(t,x)=u^p(t,x)$ and
	\begin{equation}
		\left| u^{p}(t,x) \right| \le  \left\{
		\begin{aligned}
			&C t^{-\frac{\alpha N}{2} \left( \frac{1}{q_c}-\frac{1}{q} \right)p} |x|^{-\frac{pN}{q}}\ &&\ \text{for}\ |x|\le 1,\\
			&C t^{\alpha \epsilon p} |x|^{-\frac{2}{p-1}-2-2\epsilon p}\ &&\text{for}\ |x|\ge 1.
		\end{aligned}
		\right.
	\end{equation}
	Note that $\frac{\alpha N}{2} \left( \frac{1}{q_c}-\frac{1}{q} \right)p<1$ by \eqref{eq. proof fixed pnt 2}. Thus, we obtain 
	\begin{equation}\label{eq. proof of decay 1}
		\left| \nabla D[u^p](1,x)\right| \le C |x|^{-\frac{2}{p-1} -2 -2\epsilon p}.
	\end{equation}
	
	On the other hand, by using Proposition~\ref{prop. representation of singular initial data} with $A=\frac{2}{p-1}$, we have
	\begin{equation}
		\begin{aligned}
			&\frac{\partial }{\partial |x|}\left(e^{t\Delta}|\cdot|^{-\frac{2}{p-1}}\right)(x)\\
			&= -\frac{|x|}{2t} (4t)^{-\frac{1}{p-1}} \frac{1}{\Gamma\left(\frac{1}{p-1}\right)} \int\limits_{0}^{1} s^{\frac{1}{p-1}} (1-s)^{\frac{N}{2}-\frac{1}{p-1}-1} e^{-\frac{|x|^2}{4t}s}ds\\
			&= -\frac{|x|}{2t} (4t)^{-\frac{1}{p-1}} \frac{1}{\Gamma\left(\frac{1}{p-1}\right)} e^{-\frac{|x|^2}{4t}} \int\limits_{0}^{1} s^{\frac{N}{2}-\frac{1}{p-1}-1}(1-s)^{\frac{1}{p-1} }e^{\frac{|x|^2}{4t}s}ds\\
			&=-\frac{|x|}{2t} (4t)^{-\frac{1}{p-1}} \frac{1}{\Gamma\left(\frac{1}{p-1}\right)} \frac{\Gamma\left(\frac{N}{2}-\frac{1}{p-1}\right) \Gamma\left(\frac{1}{p-1}+1\right) }{\Gamma\left(\frac{N}{2}+1\right)}e^{-\frac{|x|^2}{4t}}  {}_1F_1\left(\frac{N}{2}-\frac{1}{p-1}; \frac{N}{2}+1;\frac{|x|^2}{4t}\right)\\
			&= -\frac{|x|}{2t}(4t)^{-\frac{1}{p-1}} \frac{1}{p-1} \frac{\Gamma\left(\frac{N}{2}-\frac{1}{p-1}\right)}{\Gamma\left(\frac{N}{2}+1\right)}e^{-\frac{|x|^2}{4t}}  {}_1F_1\left(\frac{N}{2}-\frac{1}{p-1}; \frac{N}{2}+1;\frac{|x|^2}{4t}\right).
		\end{aligned}
	\end{equation}
	Then, similar to Proposition~\ref{prop. representation of Palpha singular init data}, we use \eqref{eq. estimate of 1F1} to obtain
	\begin{equation}
		\frac{\partial }{\partial |x|}\left(e^{t\Delta}| \cdot|^{-\frac{2}{p-1}} \right)(x)= |x|^{-\frac{2}{p-1}-1} \left(-\frac{2}{p-1} + O \left( \left(|x|^2/t\right)^{-1} \right) \right)
	\end{equation}
	for large $|x|^2/t$. Hence,
	\begin{equation}\label{eq. proof of decay 2}
		\frac{\partial }{\partial |x|}\left(P_{\alpha}(t) |\cdot|^{-\frac{2}{p-1}} \right)(x)=|x|^{-\frac{2}{p-1}-1}\left( -\frac{2}{p-1} + O \left(R^{-1}\right)\right)
	\end{equation}
	follows. By \eqref{eq. proof of decay 1} and \eqref{eq. proof of decay 2}, we arrive at 
	\begin{equation}
		\left| \nabla u(1,x) + \frac{2\ell}{p-1}|x|^{-\frac{2}{p-1}-1} \right| \le O\left(|x|^{-\frac{2}{p-1}-3}\right)+C|x|^{-\frac{2}{p-1}-2-2\epsilon p}\le O\left(|x|^{-\frac{2}{p-1} -2}\right)
	\end{equation}
	for large enough $|x|>0$.
\end{proof}

By \eqref{eq. large R subcritical} and Proposition~\ref{prop. decay of derivative subcritical}, we arrive at the following corollary, which states the asymptotic behavior of the profile $\phi(r)$ as $r\to \infty$. Note that for $\epsilon>0$ given by \eqref{eq. exact value of epsilon}, we have $0<\epsilon<1$.

\begin{cor}\label{cor. decay estimate of phi}
	For $\epsilon>0$ given by \eqref{eq. exact value of epsilon}, for sufficiently large $r>0$, it follows that
	\begin{equation}\label{eq. decay of phi subcritical}
		\phi(r)= \ell r^{-\frac{2}{p-1}} + O \left(r^{-\frac{2}{p-1}-\epsilon}\right),\quad \phi'(r)= -\frac{2}{p-1} \ell r^{-\frac{2}{p-1}-1} + O \left( r^{-\frac{2}{p-1}-1-\epsilon} \right).
	\end{equation}
\end{cor}

By Corollary~\ref{cor. decay estimate of phi}, we prove that the nonlocal term $\mathcal{I}_{\phi}(x)$ makes sense for $x\neq 0$. The next proposition is essential for the estimate of $\phi$.

\begin{prop}\label{prop. estimate of I}
	It follows that $\left|\mathcal{I}_{\phi} (r) \right|< \infty$ for all $r>0$. Furthermore, one has
	\begin{equation}
		\mathcal{I}_{\phi}(r) \simeq r^{-\frac{2}{p-1}}\quad \text{near}\ r=0
	\end{equation}
	and for $\epsilon>0$ given by \eqref{eq. exact value of epsilon},
	\begin{equation}
		\mathcal{I}_{\phi}(r)\le C r^{-\frac{2}{p-1}-\epsilon}
	\end{equation}
	for $r\to \infty$.
\end{prop}

\begin{proof}
	Firstly,  we shall prove the estimate for small $r>0$. Denote
	\begin{equation}\label{eq. notation of f}
		f(y):= \frac{\alpha }{2} y \phi'\left( y \right) + \frac{\alpha}{p-1}\phi \left(y\right)
	\end{equation}
	for simplicity. Then,
	\begin{equation}\label{eq. formulation of I}
		\begin{aligned}
			\Gamma(1-\alpha)\mathcal{I}_{\phi}(r)&= \int\limits_{0}^{1} (1-\tau)^{-\alpha} \tau^{-\frac{\alpha}{p-1}-1} f\left( \frac{r}{\tau^{\alpha/2}} \right)d\tau\\
			&= \frac{2}{\alpha}\int\limits_{r}^{\infty} \left( 1 - \left(\frac{r}{w}\right)^{\frac{2}{\alpha}} \right)^{-\alpha} w^{\frac{2}{p-1}-1} f(w) dw r^{-\frac{2}{p-1}}
		\end{aligned}
	\end{equation}
	follows. We note that $w\mapsto w^{\frac{2}{p-1}-1} f(w)$ is integrable at $w=\infty$. Indeed, let $w>0$ be large enough. By \eqref{eq. decay of phi subcritical}, we see that there exists large enough $W>0$ and $\epsilon_1,\ \epsilon_2$ such that for any $w\ge W$,
	\begin{equation}
		\phi(w)= \ell w^{-\frac{2}{p-1}}+ \epsilon_1(w),\quad \phi'(w)= -\frac{2}{p-1} \ell w^{-\frac{2}{p-1}-1}+\epsilon_2(w)
	\end{equation}
	and
	\begin{equation}\label{eq. estimate of epsilon}
		w^{\frac{2}{p-1}}|\epsilon_1(w)| \le C w^{-\epsilon},\quad w^{\frac{2}{p-1}+1}| \epsilon_2(w)|\le C w^{-\epsilon}
	\end{equation}
	for some $\epsilon>0$. Therefore, for $w>W$,
	\begin{equation}\label{eq. estimate of f}
		\begin{aligned}
			f(w)&=\frac{\alpha}{2} w\phi'(w)+ \frac{\alpha}{p-1}\phi(w)\\
			&=\frac{\alpha}{2}w \left(-\frac{2}{p-1} \ell w^{-\frac{2}{p-1}-1} + \epsilon_2 (w)\right) + \frac{\alpha}{p-1} \left(\ell w^{-\frac{2}{p-1}} + \epsilon_1(w) \right)\\
			&= \frac{\alpha}{2} w \epsilon_2(w) + \frac{\alpha}{p-1} \epsilon_1(w).
		\end{aligned}
	\end{equation}
	Hence, by \eqref{eq. estimate of epsilon}, we have $w^{\frac{2}{p-1}-1}|f(w)| \le C w^{-1-\epsilon}$ for large $w>0$.
	Therefore, for any $r>0$,
	\begin{equation}
		\begin{aligned}
			&\left| \int\limits_{r}^{\infty} \left( 1 - \left(\frac{r}{w}\right)^{\frac{2}{\alpha}} \right)^{-\alpha} w^{\frac{2}{p-1}-1} f(w) dw r^{-\frac{2}{p-1}} \right|\\
			&\le C \int\limits_{r}^{\infty} \left(1- \left(\frac{r}{w}\right)^{\frac{2}{\alpha}}\right)^{-\alpha} w^{-1-\epsilon}<\infty 
		\end{aligned}
	\end{equation}
	follows. That is, one has $\mathcal{I}_{\phi}(r)<\infty$ for each $r>0$.
	Furthermore, let
	\begin{equation}
		\begin{aligned}
			\Gamma(1-\alpha)\mathcal{I}_{\phi}(r)&= \frac{2}{\alpha}\int\limits_{r}^{\infty} \left( 1 - \left(\frac{r}{w}\right)^{\frac{2}{\alpha}} \right)^{-\alpha} w^{\frac{2}{p-1}-1} f(w) dw r^{-\frac{2}{p-1}}\\
			&=\frac{2}{\alpha} r^{-\frac{2}{p-1}} \left( \int\limits_{r}^{1}+ \int\limits_1^{\infty} \right)  \left( 1 - \left(\frac{r}{w}\right)^{\frac{2}{\alpha}} \right)^{-\alpha} w^{\frac{2}{p-1}-1} f(w) dw.
		\end{aligned}
	\end{equation}
	Then, by the monotone convergence theorem, we get
	\begin{equation}
		\int\limits_{1}^{\infty} \left(1-\left(\frac{r}{w}\right)^{\frac{2}{\alpha}}\right)^{-\alpha} w^{\frac{2}{p-1}-1}f(w)dw \to \int\limits_1^{\infty} w^{\frac{2}{p-1}-1} f(w)dw \quad \text{as}\quad r\to 0.
	\end{equation}
	On the other hand, we shall show that
	\begin{equation}
		\begin{aligned}
			\int\limits_{r}^{1} \left(1- \left(\frac{r}{w}\right)^{\frac{2}{\alpha}}\right)^{-\alpha}w^{\frac{2}{p-1}-1} f(w)dw&=\int\limits_{r}^{1} \left(w^{\frac{2}{\alpha}}-r^{\frac{2}{\alpha}}\right)^{-\alpha} w^{\frac{2}{p-1}+1}f(w)dw\\
			&=\frac{\alpha}{2}\int\limits_{r^{2/\alpha}}^{1} \left(\tau - r^{\frac{2}{\alpha}}\right)^{-\alpha} \tau^{\frac{\alpha}{p-1}+\alpha-1}f\left(\tau^{\alpha/2}\right)d\tau\\
			&\to \frac{\alpha}{2}\int\limits_{0}^{1} \tau^{\frac{\alpha}{p-1}-1}f\left(\tau^{\alpha/2}\right)d\tau
		\end{aligned}
	\end{equation}
	as $r\to 0$. Indeed, set
	\begin{equation}\label{eq. notation of g}
		g(\tau):=\tau^{\frac{\alpha}{p-1}+\alpha-1}f\left(\tau^{\alpha/2}\right).
	\end{equation}
	By Propositions~\ref{prop. mild solution for subcritical} (see also \eqref{eq. singularity of u subcritical}) and \ref{prop. singularity of derivative subcritical}, the singularity of $g(\tau)$ near $\tau=0$ is at most
	\begin{equation}
		\begin{aligned}
			|g(\tau)|&\le C \tau^{\frac{\alpha}{p-1}+\alpha-1}\left( \phi\left(\tau^{\frac{\alpha}{2}}\right) + \tau^{\frac{\alpha}{2}} \phi'\left(\tau^{\frac{\alpha}{2}}\right) \right)\\
			&\le C \tau^{\frac{\alpha}{p-1}+\alpha-1} \left(\left(\tau^{\frac{\alpha}{2}} \right)^{-\frac{N}{q}} + \left(\tau^{\frac{\alpha}{2}}\right)^{1-\frac{N}{r}} \right)\\
			&\le C \tau^{\frac{\alpha}{p-1}-\frac{\alpha N}{2q} + \alpha -1}+C \tau^{\frac{\alpha}{p-1}-\frac{\alpha N}{2r} + \frac{3\alpha }{2} -1}
		\end{aligned}
	\end{equation}
	where we take $q$ and $r$ satisfying the assumptions in Propositions~\ref{prop. mild solution for subcritical} and \ref{prop. decay of derivative subcritical}, respectively.
	Therefore, take 
	\begin{equation}
		\gamma:= \max \left(0,\ -\frac{\alpha }{p-1}+\frac{\alpha N}{2q}-\alpha +1,\  -\frac{\alpha }{p-1}+\frac{\alpha N}{2r}-\frac{3\alpha}{2}+1\right)
	\end{equation}
	to obtain
	\begin{equation}
		\begin{aligned}
			&\left|\int\limits_{r^{2/\alpha}}^{1} \left(\tau -r^{\frac{2}{\alpha}} \right)^{-\alpha}g(\tau)\, d\tau-\int\limits_{r^{2/\alpha}}^{1} \tau^{-\alpha}g(\tau)\, d\tau\right|\\
			&\le \int\limits_{r^{2/\alpha}}^{1} \left[ \left( \tau-r^{\frac{2}{\alpha}} \right)^{-\alpha} - \tau^{-\alpha} \right] \left| g(\tau) \right|d\tau\\
			&\le \int\limits_{0}^{1-r^{2/\alpha}} \left[ \tau^{-\alpha} - \left(\tau+r^{\frac{2}{\alpha}}\right)^{-\alpha} \right] \left| g\left(\tau+r^{\frac{2}{\alpha}}\right) \right|d\tau\\
			&\le C \int\limits_{0}^{1} \left[ \tau^{-\alpha} - \left(\tau+r^{\frac{2}{\alpha}}\right)^{-\alpha}  \right] \left( \tau+r^{\frac{2}{\alpha}} \right)^{-\gamma}d\tau\\
			&\le C \int\limits_{0}^{1} \left[ \tau^{-\alpha} - \left(\tau+r^{\frac{2}{\alpha}}\right)^{-\alpha}  \right] \tau^{-\gamma}d\tau.
		\end{aligned}
	\end{equation}
	We take $q,r$ satisfying
	\begin{equation}
		\frac{1}{p-1} - \frac{N}{2q} >0\quad \text{and}\quad \frac{\alpha }{p-1}-\frac{\alpha N}{2r}+\frac{\alpha}{2}>0
	\end{equation}
	in order to guarantee the integrability of $\tau\mapsto \tau^{-\alpha-\gamma}$. That is,
	\begin{equation}
		\begin{aligned}
			&\frac{1}{p-1} - \frac{N}{2q} >0\ \Leftrightarrow\ q>q_c,\\
			&\frac{1}{p-1}-\frac{N}{2r} +\frac{1}{2}>0\ \Leftrightarrow\ r> \frac{q_cN}{N+q_c}.
		\end{aligned}
	\end{equation}
	We can take such $q$ and $r$ since 
	\begin{equation}
		\frac{Nq_c}{N+q_c}<\frac{2q_c}{3-p}\ \Leftrightarrow\ 1<p.
	\end{equation}
	Thus, by the monotone convergence theorem, it holds that
	\begin{equation}
		\begin{aligned}
			&\left|\int\limits_{r^{2/\alpha}}^{1} \left(\tau -r^{\frac{2}{\alpha}} \right)^{-\alpha}g(\tau) \, d\tau-\int\limits_{r^{2/\alpha}}^{1} \tau^{-\alpha}g(\tau)\, d\tau\right|\\
			&\le C \int\limits_{0}^{1} \left[ \tau^{-\alpha} - \left(\tau+r^{\frac{2}{\alpha}}\right)^{-\alpha}  \right] \tau^{-\gamma}d\tau\to 0.
		\end{aligned}
	\end{equation}
	In conclusion, 
	\begin{equation}\label{eq. convergence of I as r to 0}
		\begin{aligned}
			r^{\frac{2}{p-1}}\mathcal{I}_{\phi}(r) &= \frac{2}{\alpha}\int\limits_{r}^{\infty} \left(1-\left(\frac{r}{w}\right)^{\frac{2}{\alpha}}\right)^{-\alpha}w^{\frac{2}{p-1}-1}f(w)dw \\
			&\to \frac{2}{\alpha}\int\limits_{0}^{\infty} w^{\frac{2}{p-1}-1}f(w)dw
		\end{aligned}
	\end{equation}
	as $r\to 0$.
	
	Next, let $r>0$ be large enough. By \eqref{eq. estimate of epsilon} and \eqref{eq. estimate of f}, there exists $R>0$ such that for $r>R$, one has
	\begin{equation}
		\frac{\alpha}{2}\frac{r}{\tau^{\alpha/2}} \phi'\left( \frac{r}{\tau^{\alpha/2}} \right) + \frac{\alpha}{p-1}\phi\left(  \frac{r}{\tau^{\alpha/2}}\right)= \frac{\alpha}{2} \frac{r}{\tau^{\alpha/2}} \epsilon_2\left(\frac{r}{\tau^{\alpha/2}}\right)+ \frac{\alpha}{p-1}\epsilon_1\left(\frac{r}{\tau^{\alpha/2}}\right).
	\end{equation}
	Therefore, for large $r>0$, it follows that by \eqref{eq. estimate of epsilon},
	\begin{equation}
		\begin{aligned}
			\left| \mathcal{I}_{\phi}(r) \right| &\le C \int\limits_{0}^{1} (1-\tau)^{-\alpha}\tau^{-\frac{\alpha}{p-1}-1} \left[ \frac{r}{\tau^{\alpha/2}}\epsilon_2\left( \frac{r}{\tau^{\alpha/2}} \right)  + \epsilon_1\left( \frac{r}{\tau^{\alpha/2}} \right) \right]d\tau\\
			&\le C \int\limits_{0}^{1} (1-\tau)^{-\alpha} \tau^{-\frac{\alpha}{p-1}-1} \left[\frac{r}{\tau^{\alpha/2}} \left(\frac{r}{\tau^{\alpha/2}}\right)^{-\frac{2}{p-1}-\epsilon -1} + \left(\frac{r}{\tau^{\alpha/2}}\right)^{-\frac{2}{p-1}-\epsilon}  \right] \, d\tau\\
			&\le C \int\limits_{0}^{1} (1-\tau)^{-\alpha} \tau^{\epsilon -1} \, d\tau r^{-\frac{2}{p-1}-\epsilon}\\
			&\le C r^{-\frac{2}{p-1}-\epsilon}.
		\end{aligned}
	\end{equation}
	Thus, we complete the proof.
\end{proof}

Proposition~\ref{prop. estimate of I} implies that ${}^C\partial_{t}^{\alpha} \left( u(t,x) \right)$ makes sense. Indeed, since $u(t,x)= t^{-\frac{\alpha}{p-1}}\phi\left(|x|/t^{\alpha/2}\right)$, it follows that for arbitrary $x\in \mathbf{R}^N\setminus \{0\}$,
\begin{equation}
	\frac{\partial }{\partial t} \left(u(t,x)\right) = - t^{-\frac{\alpha }{p-1}-1} \left( \frac{\alpha}{p-1} \phi\left(\frac{|x|}{t^{\alpha/2}}\right) + \frac{\alpha}{2} \frac{|x|}{t^{\alpha/2}} \phi\left(\frac{|x|}{t^{\alpha/2}}\right) \right).
\end{equation}
Thus,
\begin{equation}\label{eq. Caputo = nonlocal term}
	\begin{aligned}
		{}^{C}\partial_{t}^{\alpha} \left(u(t,x)\right) &= -\int\limits_{0}^{t} \left( t-s \right)^{-\alpha} s^{-\frac{\alpha}{p-1}-1}  \left( \frac{\alpha}{p-1} \phi\left(\frac{|x|}{s^{\alpha/2}}\right) + \frac{\alpha}{2} \frac{|x|}{s^{\alpha/2}} \phi\left(\frac{|x|}{s^{\alpha/2}}\right) \right)ds\\
		&=- \mathcal{I}_{\phi}\left(\frac{|x|}{t^{\alpha/2}}\right)
	\end{aligned}
\end{equation}
takes finite value provided $x\neq 0$. 

Next, we show that the solution $u(t,x)$ of the integral form obtained in Proposition~\ref{prop. mild solution for subcritical} fulfills a certain weak form. Firstly, we see that $P_{\alpha}(t) |\cdot|^{-\frac{2}{p-1}}$ fulfills a time-fractional linear heat equation. We introduce new notation. Let ${}_0I_{t}^{1-\alpha}$ denote the Riemann-Liouville fractional integral:
\begin{equation}
	\left({}_0I_{t}^{1-\alpha}f \right) (t) := \frac{1}{\Gamma(1-\alpha)}\int\limits_{0}^{t} (t-s)^{-\alpha}f(s)ds.
\end{equation}

\begin{lem}\label{lem. equation for initial data}
	Suppose that $p>p_F$. For each $t>0$, it holds that
	\begin{equation}
		\frac{\partial}{\partial t} {}_0I_t^{1-\alpha} \left( P_{\alpha}(t) |\cdot|^{-\frac{2}{p-1}}-|\cdot|^{-\frac{2}{p-1}}\right) (x)= \Delta\left( P_{\alpha}(t)|\cdot|^{-\frac{2}{p-1}}\right)(x)
	\end{equation}
	for almost all $x\in \mathbf{R}^N\setminus \{0\}$.
\end{lem}

\begin{proof}
	We take a cut-off function $\eta$ such that $\eta (r)\equiv 1$ for $0\le r\le 1$, $\eta \equiv 0$ for $r\ge 2$ and $\eta'(r)\le 0$ for all $r>0$. Decompose $|x|^{-\frac{2}{p-1}} =\eta (|x|)|x|^{-\frac{2}{p-1}} + (1-\eta(x))|x|^{-\frac{2}{p-1}} =: \varphi_1(x)+\varphi_2(x)$. Then, it holds that $\varphi_1\in L^{q_1} (\mathbf{R}^N)$ for $1<q_1 <q_c$ and $\varphi_2\in L^{q_2} (\mathbf{R}^N)$ for $q_c <q_2$. We introduce the abstract result by \cite[Lemma~3.3, (iii)]{ZLS19} with $\omega=0$, $X=L^{q_i}(\mathbf{R}^N)$, $D(A)=W^{2, q_i}(\mathbf{R}^N)\ (i=1,2)$ for $\varphi_1, \varphi_2$ respectively to obtain for each $t>0$,
	\begin{equation}
		\frac{\partial}{\partial t} {}_0I_t^{1-\alpha} \left(P_{\alpha}(t)\varphi_i-\varphi_i\right)=\Delta P_{\alpha}\varphi_i\quad \text{in}\ L^{q_i}(\mathbf{R}^N)\ (i=1,2).
	\end{equation}
	In particular,
	\begin{equation}
		\frac{\partial}{\partial t} {}_0I_t^{1-\alpha} \left(P_{\alpha}(t)\varphi_i-\varphi_i\right)(x)=\Delta \left(P_{\alpha}\varphi_i\right)(x)\ (i=1,2)
	\end{equation}
	follows for almost all $x\in \mathbf{R}^N\setminus \{0\}$. Thus, $|x|^{-\frac{2}{p-1}}=\varphi_1(x)+\varphi_2(x)$ satisfies the desired equation.
\end{proof}

Now we shall deduce a certain weak form for the solution $u(t,x)$. The essential idea is based on the proof of \cite[Lemma 4.2]{ZhanSun15}. However, we need some modifications since in our setting, the solution cannot have the regularity, which is assumed in \cite{ZhanSun15}.

\begin{prop}\label{prop. weak form of u}
	Suppose that $u(t,x)$ is the solution obtained by Proposition~\ref{prop. mild solution for subcritical}. Then for each $t>0$, it follows that 
	\begin{equation}
		\int\limits_{\mathbf{R}^N} \left\{\frac{\partial }{\partial t} {}_0I_t^{1-\alpha} \left( u(\cdot,x)- \ell |x|^{-\frac{2}{p-1}}\right) \varphi(x) + u(t,x) \left(-\Delta \varphi(x)\right)\right\} \, dx= \int\limits_{\mathbf{R}^N} u^{p}(t,x) \varphi(x) \, dx
	\end{equation}
	for all $\varphi \in C_{\rm c}^{\infty} \left(\mathbf{R}^N \setminus\{0\}\right)$.  
\end{prop}

\begin{proof}
	Denote $f(t,x)=u^p(t,x)$ for simplicity. Then, 
	\begin{equation}\label{eq. prf of weak mild solution}
		u(t)= \ell P_{\alpha}(t)|\cdot|^{-\frac{2}{p-1}}+  \int\limits_{0}^{t} (t-s)^{\alpha-1}S_{\alpha}(t-s) f(s)ds
	\end{equation}
	holds. Note that
	\begin{equation}\label{eq. prf of weak 1}
		{}_{0}I_{t}^{1-\alpha} \left(\int\limits_{0}^{t} (t-s)^{\alpha-1}S_{\alpha}(t-s)f(s)ds\right)(t) =\int\limits_{0}^{t}P_{\alpha}(t-s)f(s)ds
	\end{equation}
	is guaranteed by \cite[Lemma~3.7]{ZLS19}, \cite[Lemma~2.4]{ZhanSun15} with some modifications by using the fact that $f(s)$ belongs to the Lebesgue space with exponent larger than one.
	
	We operate ${}_0I_t^{1-\alpha}$ on both sides of \eqref{eq. prf of weak mild solution}, and use \eqref{eq. prf of weak 1}  to obtain
	\begin{equation}\label{eq. prf of weak integrant}
		\begin{aligned}
			&{}_0I_t^{1-\alpha}\left(u(\cdot)- |\cdot|^{-\frac{2}{p-1}}\right) (t)\\
			&= {}_0I_t^{1-\alpha} \left(P_{\alpha}(\cdot)|\cdot|^{-\frac{2}{p-1}} -|\cdot|^{-\frac{2}{p-1}}\right)(t) + {}_0I_t^{1-\alpha} \left[ \int\limits_{0}^{t} (t-s)^{\alpha-1}S_{\alpha}(t-s)f(s)ds \right]\\
			&={}_0I_t^{1-\alpha} \left(P_{\alpha}(\cdot)|\cdot|^{-\frac{2}{p-1}} -|\cdot|^{-\frac{2}{p-1}}\right)(t) + \int\limits_{0}^{t}P_{\alpha}(t-s) f(s)ds.
		\end{aligned}
	\end{equation}
	We see that by Lemma~\ref{lem. equation for initial data}, the first term of \eqref{eq. prf of weak 1} is partial diffirentiable with respect to $t>0$ and 
	\begin{equation}
		\frac{\partial}{\partial t} {}_0I_t^{1-\alpha} \left( P_{\alpha}(t) |\cdot|^{-\frac{2}{p-1}}-|\cdot|^{-\frac{2}{p-1}}\right) (x)= \Delta\left( P_{\alpha}(t)|\cdot|^{-\frac{2}{p-1}}\right)(x)
	\end{equation}
	holds for $x\neq 0$. For the second term of \eqref{eq. prf of weak integrant}, we shall see that the partial derivative with respect to $t>0$ exists for almost all $x\in \mathbf{R}^N$ and 
	\begin{equation}
		\int\limits_{\mathbf{R}^N}  \left(\frac{\partial }{\partial t} \int\limits_{0}^{t} P_{\alpha}(t-s)f(s, x )\, ds \right) \varphi(x)dx= \int\limits_{\mathbf{R}^N}  D[u^p](t,x)  \Delta \varphi(x) dx + \int\limits_{\mathbf{R}^N} f(t,x) \varphi(x) dx
	\end{equation}
	follows for all $\varphi\in C_{\rm c}(\mathbf{R}^N\setminus \left\{ 0 \right\})$. Indeed, set
	\begin{equation}
		I(t,x):= \int\limits_{0}^{t} P_{\alpha}(t-s) f(s,x)ds.
	\end{equation}
	Then, for $h>0$,
	\begin{equation}
		\begin{aligned}
			&\frac{1}{h} \left(I(t+h,x)-I(t,x)\right)\\
			&= \frac{1}{h} \int\limits_{t}^{t+h} P_{\alpha}(t+h-s)f(s,x )ds+ \frac{1}{h} \int\limits_{0}^{t} \left(P_{\alpha}(t+h-s) - P_{\alpha}(t-s) \right) f(s,x)ds  \\
			&=: J_1(t,x) + J_2(t,x).
		\end{aligned}
	\end{equation}
	By \eqref{eq. singularity of u subcritical} in Remark~\ref{rem. singularity of u subcritical}, we have
	\begin{equation}
		f(t,x) \le C t^{-\frac{\alpha Np}{2} \left(\frac{1}{q_c} - \frac{1}{q}\right) } |x|^{-\frac{Np}{q}}.
	\end{equation}
	Set for simplicity $a:= \frac{\alpha Np}{2} \left(\frac{1}{q_c} - \frac{1}{q}\right) $ and $A:= \frac{Np}{q}$. In particular, we can take $q$ so that $0<a<1$ and $0<A<N$. That is,
	\begin{equation}\label{eq. assumption of weak form}
		f(t,x) \le C t^{-a}|x|^{-A}.
	\end{equation}
	Therefore, by Proposition~\ref{prop. representation of Palpha singular init data}, we get
	\begin{equation}\label{eq. weak form Palpha}
		\left(P_{\alpha}(t)f(s,\cdot)\right)|x|\le s^{-a} |x|^{-A} (1+|x|^{-2} t^{\alpha})
	\end{equation}
	and 
	\begin{equation}\label{eq. weak form Salpha}
		\left(S_{\alpha}(t)f(s,\cdot)\right)|x|\le C s^{-a} |x|^{-A} (1+|x|^{-2} t^{\alpha}).
	\end{equation}
	For arbitrarily fixed $\varphi \in C_{\rm c}^{\infty}\left(\mathbf{R}^N\setminus \{0\}\right) $, take small $\delta>0$ so that $\operatorname{supp} \varphi \subset \{ |x|>\delta \}$. Then,
	\begin{equation}
		\begin{aligned}
			\int\limits_{\mathbf{R}^N} J_1(t,x) \varphi(x)dx &= \int\limits_{\mathbf{R}^N} \left( \frac{1}{h} \int\limits_{t}^{t+h}  \left(P_{\alpha}\left( t+h-s \right)f(s,\cdot)\right)d s\right)  \varphi(x) dx\\
			&= \int\limits_{|x|>\delta} \left( \frac{1}{h} \int\limits_{t}^{t+h}  \left(P_{\alpha}\left( t+h-s \right)f(s,\cdot)\right)d s\right)  \varphi(x)\textbf{1}_{\operatorname{supp}\varphi}(x)\, dx.
		\end{aligned}
	\end{equation}
	Here, we denote by $\mathbf{1}_{E}$ the characteristic function of a set $E$. 
	Furthermore, by the estimate \eqref{eq. weak form Palpha}, for $|x|>\delta$, we have
	\begin{equation}
		\begin{aligned}
			&\left|\frac{1}{h} \int\limits_{t}^{t+h}\left(P_{\alpha}\left( t+h-s \right)f(s,\cdot)\right) ds \right| \\
			&\le C \frac{1}{h} \int\limits_{t}^{t+h} s^{-a}|x|^{-A} \left(1+|x|^{-2}(t+h-s)^{\alpha}\right)ds\\
			&\le C \frac{1}{h}\delta^{-A}  \int\limits_{t}^{t+h} s^{-a} \left(1+\delta^{-2}h^{\alpha}\right)ds\\
			&\le C \delta^{-A} t^{-a} \left( 1+\delta^{-2}h^{\alpha} \right).
		\end{aligned}
	\end{equation}
	Thus, for small $h>0$, it holds that
	\begin{equation}
		\left|J_1(t,x) \varphi(x) \right| \le C_{\delta} t^{-\alpha} \left| \varphi(x)\right| \textbf{1}_{\operatorname{supp}\varphi}(x).
	\end{equation}
	Therefore, by the dominated convergence theorem, we get
	\begin{equation}
		\begin{aligned}
			\int\limits_{\mathbf{R}^N} J_1(t,x) \varphi(x)dx &=  \int\limits_{\mathbf{R}^N} \left( \frac{1}{h} \int\limits_{t}^{t+h} f(s,x) P_{\alpha}\left( t+h-s \right)\varphi (x) d s\right)dx\\
			&\to \int\limits_{\mathbf{R}^N} f(t,x)\varphi(x) dx
		\end{aligned}
	\end{equation}
	as $h\to 0+$. Here, we use the fact that $\left(P_{\alpha}(t) \varphi \right)\to \varphi(x)$ as $t\to 0$. Indeed, note that $\left( e^{t\Delta}\varphi \right)(x) \to \varphi(x)$ as $t\to 0$ and 
	\begin{equation}
		\left(P_{\alpha}(t)\right)(x) = \int\limits_{0}^{\infty} h_{\alpha}(\theta) \left(e^{t^\alpha \theta} \varphi \right) (x) d\theta \to \int\limits_{0}^{\infty} h_{\alpha}(\theta) \varphi(x) d\theta = \varphi(x)
	\end{equation}
	by \eqref{eq. integral of halpha} and the dominated convergence theorem for $\varphi \in C_{c}\left(\mathbf{R}^N\setminus \{0\}\right)$.
	
	On the other hand, by \cite[Lemma~3.5, (ii)]{ZLS19}, we know that
	\begin{equation}\label{eq. prf of weak difference of Palpha}
		P_{\alpha}(t+h-s)g-P_{\alpha}(t-s)g=h  \Delta  \int\limits_{0}^{1}  (t+\tau h-s)^{\alpha-1}S_{\alpha}(t+\tau h -s) gd\tau.
	\end{equation}
	for $g\in L^{q}(\mathbf{R}^N)$ with some $1<q<\infty$.  Therefore, by the integration by parts,
	\begin{equation}
		\begin{aligned}
			&\int\limits_{\mathbf{R}^N} J_2(t,x) \varphi(x)dx\\
			&= \int\limits_{\mathbf{R}^N} \Delta \left(  \int\limits_{0}^{t} \int\limits_{0}^{1} \left(t+\tau h -s\right)^{\alpha-1} \left( S_{\alpha}(t+\tau h -s) f(s,\cdot)\right)(x) d\tau  ds  \right) \varphi (x)dx\\
			&= \int\limits_{\mathbf{R}^N} \left(  \int\limits_{0}^{t} \int\limits_{0}^{1} \left(t+\tau h -s\right)^{\alpha-1} \left( S_{\alpha}(t+\tau h -s) f(s,\cdot)\right)(x) d\tau  ds \right)\Delta \varphi(x) dx\\
			&= \int\limits_{|x|>\delta} \left(  \int\limits_{0}^{t} \int\limits_{0}^{1} \left(t+\tau h -s\right)^{\alpha-1} \left( S_{\alpha}(t+\tau h -s) f(s,\cdot)\right)(x) d\tau  ds \right)\Delta \varphi(x) \textbf{1}_{\operatorname{supp}\varphi}(x) dx.
		\end{aligned}
	\end{equation}
	Furthermore, by \eqref{eq. Beta function} and \eqref{eq. weak form Salpha}, for $|x|>\delta$, it holds that
	\begin{equation}
		\begin{aligned}
			&\left| \int\limits_{0}^{t} \int\limits_{0}^{1} \left(t+\tau h -s\right)^{\alpha-1} \left( S_{\alpha}(t+\tau h -s) f(s,\cdot)\right)(x)d\tau  ds \right|\\
			&\le C\int\limits_{0}^{t} \int\limits_{0}^{1} s^{-a}  |x|^{-A} \left(t+\tau h -s\right)^{\alpha-1} \left( 1+ |x|^{-2} (t+\tau h - s)^{\alpha} \right) \, d\tau \, ds\\
			&\le C\delta^{-A} \int\limits_{0}^{t} s^{-a} (t-s)^{\alpha-1} \left(1+\delta^{-2} (t-s+h)^{\alpha} \right) \, ds\\
			&\le C \delta^{-A}t^{\alpha-a}\left( 1 +(t+h)^{\alpha} \right).
		\end{aligned}
	\end{equation}
	Hence, for small enough $h>0$, we get
	\begin{equation}
		\left| J_2(t,x)\varphi(x) \right| \le C_{\delta} t^{\alpha-a} (1+(t+1)^{\alpha}) \left| \Delta\varphi(x) \right| \textbf{1}_{\operatorname{supp}\varphi}(x).
	\end{equation}
	Therefore, by the dominated convergence theorem, it holds that
	\begin{equation}
		\begin{aligned}
			&\int\limits_{\mathbf{R}^N} J_2(t,x) \varphi(x)dx\\
			&=\int\limits_{\mathbf{R}^N} \left( \int\limits_{0}^{t} \int\limits_{0}^{1} \left(t+\tau h -s\right)^{\alpha-1} \left( S_{\alpha}(t+\tau h -s)  f(s,x) \right)(x) d\tau  ds \right) \Delta \varphi(x) dx\\
			&\to \int\limits_{\mathbf{R}^N} \left(\int\limits_{0}^{t} (t-s)^{\alpha-1} \left(S_{\alpha}(t-s)f(s)\right) (x) ds\right)\Delta \varphi(x)dx \\
			&= \int\limits_{\mathbf{R}^N} D[u^p](t,x) \Delta \varphi(x)dx
		\end{aligned}
	\end{equation}
	as $h\to 0+$. Hence
	\begin{equation}
		\begin{aligned}
			\frac{d}{dt^{+}}\int\limits_{\mathbf{R}^N} \varphi(x) I(t,x) dx 
			&=\int\limits_{\mathbf{R}^N} \varphi(x) \frac{\partial }{\partial t^{+} } I(t,x) dx\\
			&= \int\limits_{\mathbf{R}^N} \left(f(t,x) \varphi(x)+D[u^p](t,x)\Delta \varphi(x) \right)dx
		\end{aligned}
	\end{equation}
	and $t\mapsto \frac{d}{dt^{+}}\int\limits_{\mathbf{R}^N} \varphi(x) I(t,x) dx $ is continuous. Here, $\frac{d}{dt^{+}} f(t) := \lim_{h\to 0+} \left(f(t+h)-f(t)\right)/h$ denotes the right derivative. Thus, 
	\begin{equation}
		\int\limits_{\mathbf{R}^N} \varphi(x) \frac{\partial }{\partial t} I(t,x) dx= \int\limits_{\mathbf{R}^N} \left(f(t,x) \varphi(x)+D[u^p](t,x)\Delta \varphi(x) \right)dx
	\end{equation}
	follows. Then, multiplying both sides of \eqref{eq. prf of weak integrant} by $\varphi\in C_{\rm c}^{\infty}\left(\mathbf{R}^N\setminus\{0\}\right)$ and integrating with respect to $x\in \mathbf{R}^N$, we arrive at the weak form
	\begin{equation}
		\int\limits_{\mathbf{R}^N} \left\{ \frac{\partial}{\partial t} {}_0I_t^{1-\alpha} \left( u(\cdot,x)-\ell |x|^{-\frac{2}{p-1}} \right) \varphi(x)+ u(t,x)\left(-\Delta \varphi(x)\right) \right\}dx= \int\limits_{\mathbf{R}^N} u^{p}(t,x)\varphi(x)dx
	\end{equation}
	for arbitrary $t>0$. 
\end{proof}

We note that
\begin{equation}\label{eq. RL integral and Caputo}
	\frac{\partial}{\partial t} {}_0I_t^{1-\alpha} \left(f(\cdot)-f(0)\right) = {}_0I_t^{1-\alpha} f' = {}^{C} \partial_t^{\alpha}f
\end{equation}
if $f$ is differentiable. Combining with \eqref{eq. large R subcritical} (namely,  $u(t,x)\to \ell |x|^{-\frac{2}{p-1}}$ for each $x\neq 0$ as $t\to 0$), \eqref{eq. RL integral and Caputo}, \eqref{eq. Caputo = nonlocal term} and Proposition~\ref{prop. weak form of u}, we arrive at the following weak form of the profile $\phi$:
\begin{equation}\label{eq. weak form of phi}
	\begin{aligned}
		\int\limits_{\mathbf{R}^N} \left( \mathcal{I}_{\phi}(x)+\phi^{p}(x) \right)\varphi(x)dx &= \int\limits_{\mathbf{R}^N} \phi(x) \left( -\Delta \varphi(x) \right)dx\\
		&= \int\limits_{\mathbf{R}^N} \nabla \phi(x) \cdot \nabla \varphi(x) \, dx
	\end{aligned}
\end{equation}
for all $\varphi\in C_{\rm c}^\infty(\mathbf{R}^N\setminus\left\{ 0 \right\})$. Here, we use the divergence theorem and Proposition~\ref{prop. decay of derivative subcritical} at the second equality.

Now, we shall derive that $\phi$ satisfies the equation of profile \eqref{eq. profile equation time fractional}. 

\begin{prop}
	For all $r>0$, it follows that
	\begin{equation}\label{eq. equation of phi}
		-\phi''(r)-\frac{N-1}{r}\phi'(r) = \mathcal{I}_{\phi}(r)+\phi^{p}(r).
	\end{equation}
	In particular, \eqref{eq. profile equation time fractional} holds.
\end{prop}

\begin{proof}
	By estimates \eqref{eq. singularity of u subcritical} and \eqref{eq. singularity of derivative subcritical}, it follows that $\phi=u(1,\cdot) \in W^{1,q}_{\rm loc}(\mathbf{R}^N\setminus\{0\})$ for any $1\le q\le \infty$. In particular, for arbitrarily interval $I \Subset (0,\infty)$, one has $\phi \in W^{1,q}(I)$ for all $1\le q\le \infty$.
	
	For any fixed $0<a<b$, let $K:= \{ x\in \mathbf{R}^N;\ a\le|x|\le b \}$. We take arbitrarily $\tilde{\varphi}\in C_{\rm c}^{\infty}([a,b])$ and set $\varphi(x):= |x|^{1-N} \tilde{\varphi}(|x|)$. We substitute this test function for \eqref{eq. weak form of phi}. Then, the left-hand side is computed as follows:
	\begin{equation}\label{eq. L of weak}
		\int\limits_{K}\left(\mathcal{I}_{\phi}(x)+\phi^{p}(x)\right) \varphi(x) \, dx=\left| \mathbb{S}^{N-1} \right| \int\limits_{a}^{b} \left(\mathcal{I}_{\phi}(r)+\phi^{p}(r)\right)\tilde{\varphi}(r) \, dr.
	\end{equation}
	On the other hand, since
	\begin{equation}
		\nabla \phi(x) = \phi'(|x|) \frac{x}{|x|}
	\end{equation}
	and
	\begin{equation}
		\nabla \varphi(x) = \frac{x}{|x|}\left[  (1-N) |x|^{-N} \tilde{\varphi}(|x|) + |x|^{1-N} \tilde{\varphi}'(|x|) \right],
	\end{equation}
	the right-hand side of \eqref{eq. weak form of phi} is computed as follows:
	\begin{equation}\label{eq. R of weak}
		\begin{aligned}
			&\int\limits_{K} \nabla \phi(x) \cdot \nabla \varphi(x) \, dx\\
			&= \left| \mathbb{S}^{N-1} \right| \int\limits_{a}^{b} \phi'(r) \left[  (1-N) r^{-N} \tilde{\varphi}(r) + r^{1-N} \tilde{\varphi}'(r) \right] r^{N-1} \, dr\\
			&= \left| \mathbb{S}^{N-1} \right| \int\limits_{a}^{b} \left( \phi'(r) \tilde{\varphi}'(r) -\frac{N-1}{r} \phi'(r) \tilde{\varphi}(r) \right)\, dr.
		\end{aligned}
	\end{equation}
	Thus, combining \eqref{eq. L of weak} and \eqref{eq. R of weak}, we get
	\begin{equation}\label{eq. weak form with r}
		\int\limits_{a}^{b} \phi'(r) \tilde{\varphi}'(r) \, dr= \int\limits_{a}^{b} \left(\frac{N-1}{r} \phi'(r) + \mathcal{I}_{\phi}(r) +\phi^p(r) \right)\tilde{\varphi}(r) \, dr
	\end{equation}
	for any $\tilde{\varphi}\in C_{\rm c}^{\infty} ([a,b])$. Now we see that \eqref{eq. weak form with r} is nothing but the weak form of the equation \eqref{eq. equation of phi} in the interval $(a,b)$.
	
	Fix $I \Subset (0,\infty)$ arbitrarily. 
	We regard $\frac{N-1}{r} \phi'(r) + \mathcal{I}_{\phi}(r) +\phi^p(r)\in L^2(I)$ as a \textit{given} inhomogeneous term. Then, by Proposition~\ref{prop. estimate of I}, the weak form of \eqref{eq. weak form with r}, and the interior regularity theory for elliptic equations (see e.g. \cite[Chapter~8, Section~3, Theorem~8.8]{GilbargTrudinger}), for any $I'\Subset I$, it follows that $\phi \in H^{2}_{\rm loc}(I')$ and the equation \eqref{eq. equation of phi} holds for almost all $r\in I'$. Actually, this is true for all $r>0$ by the arbitrariness of $I\Subset (0,\infty)$, Proposition~\ref{prop. continuity of I}, or Corollary~\ref{cor. c2} proved below.
\end{proof}

Since $\phi$ belongs to the locally Sobolev space as mentioned in the above proof, for any $I \Subset(0,\infty)$, there exist $C_I$ and $\gamma_1,\ \gamma_2\in (0, 1)$ such that 
\begin{equation}\label{eq. continuity of phi an phi prime}
	\left|\phi'(r)-\phi'(s)\right| \le  C_{I}\left| r-s \right|^{\gamma_1},\quad \left|\phi(r)-\phi(s)\right| \le C_{I} \left| r-s \right|^{\gamma_2}
\end{equation}
By using these continuity, we get the following proposition.

\begin{prop}\label{prop. continuity of I}
	It follows that $(0,\infty)\ni x\to \mathcal{I}_{\phi}(x)$ is continuous. 
\end{prop}

\begin{proof}
	We use the notation \eqref{eq. notation of f} and \eqref{eq. notation of g} in the proof of Proposition~\ref{prop. estimate of I}:
	\begin{equation}
		\begin{aligned}
			f(y)&:= \frac{\alpha }{2} y \phi'(y) + \frac{\alpha}{p-1} \phi(y),\\
			g(\tau)&:= \tau^{ \frac{\alpha}{p-1} +\alpha -1 } f\left(\tau^{\alpha/2}\right).
		\end{aligned}
	\end{equation}
	By the continuity of $\phi'$ and $\phi$ \eqref{eq. continuity of phi an phi prime}, for any compact interval $I\Subset (0,\infty)$, there exists $C_{I}>0$ and $\theta\in (0,1)$ such that for any $r,s\in I$,
	\begin{equation}
		\left| g(r)-g(s) \right| \le C_{I} \left| r-s \right|^{\theta}.
	\end{equation}
	By the formulation \eqref{eq. formulation of I}, we see that
	\begin{equation}
		r^{\frac{2}{p-1}} \mathcal{I}_{\phi}(r)= \frac{2}{\alpha} \int\limits_{r}^{\infty} \left( 1- \left( \frac{r}{w} \right)^{\frac{2}{\alpha}} \right)^{-\alpha} w^{\frac{2}{p-1}-1} f(w)dw= \int\limits_{r^{2/\alpha}}^{\infty} \left(\tau -r^{\frac{2}{\alpha}}\right)^{-\alpha} g(\tau)d\tau.
	\end{equation}
	For arbitrarily fixed $0<a<b<\infty$, set $I:=(a,b)$ and take $s<r$ from $I$.  Then, for large enough $R>0$,
	\begin{equation}
		\begin{aligned}
			&r^{\frac{2}{p-1}} \mathcal{I}_{\phi}(r) - s^{\frac{2}{p-1}} \mathcal{I}_{\phi}(s)\\
			&=\int\limits_{r^{2/\alpha}}^{\infty} \left(\tau-r^{\frac{2}{\alpha}}\right)^{-\alpha} g(\tau) d\tau -  \int\limits_{s^{2/\alpha}}^{\infty} \left(\tau-s^{\frac{2}{\alpha}}\right)^{-\alpha} g(\tau)d\tau\\
			&= \int\limits_{0}^{\infty} \tau^{-\alpha}g\left( \tau+r^{2/\alpha} \right)d\tau- \int\limits_{0}^{\infty} \tau^{-\alpha} g\left(\tau+s^{2/\alpha}\right) d\tau\\
			&= \left(\int\limits_{0}^{R}+\int\limits_{R}^{\infty}\right) \tau^{-\alpha} \left( g\left(\tau+r^{2/\alpha}\right)-g\left(\tau+s^{2/\alpha}\right) \right)d\tau\\
			&=: J_1 +J_2.
		\end{aligned}
	\end{equation}
	For $J_1$, since $\tau +r^{2/\alpha},\ \tau+s^{2/\alpha} \in (a^{2/\alpha}, b^{2/\alpha})$, we have
	\begin{equation}
		|J_1|\le \int\limits_{0}^{R} \tau^{-\alpha}\left| g\left(\tau+r^{2/\alpha}\right)-g\left(\tau+s^{2/\alpha}\right) \right|d\tau\le \int\limits_{0}^{R} \tau^{-\alpha} \, d\tau \left(r-s\right)^{\theta} C_{(a^{2/\alpha}, b^{2/\alpha})}.
	\end{equation}
	For $J_2$, by Corollary~\ref{cor. decay estimate of phi}, for large enough $\tau$, it follows that
	\begin{equation}
		\begin{aligned}
			g(\tau)&=\tau^{\frac{\alpha}{p-1}+\alpha-1}\left[ \frac{\alpha}{2} \tau^{\frac{\alpha}{2}} \phi'\left(\tau^{\frac{\alpha}{2}}\right) +\frac{\alpha}{p-1} \phi\left(\tau^{\frac{\alpha}{2}}\right) \right]\\
			&=\tau^{\frac{\alpha}{p-1}+\alpha-1} \left[ \frac{\alpha}{2} \tau^{\frac{\alpha}{2}}\left( -\frac{2\ell }{p-1}\tau^{-\frac{\alpha}{p-1}-\frac{\alpha}{2}} + O\left(\tau^{-\frac{\alpha}{p-1}-\frac{\alpha}{2}-\frac{\alpha}{2}\epsilon}\right) \right)\right.\\
			&\hspace{5cm}\left.+ \frac{\alpha}{p-1} \left( \ell \tau^{-\frac{\alpha}{p-1}} + O \left( \tau^{-\frac{\alpha}{p-1}-\frac{\alpha}{2}\epsilon} \right) \right)
			\right]\\
			&= \tau^{\frac{\alpha}{p-1}+\alpha-1} O \left(\tau^{-\frac{\alpha}{p-1}-\frac{\alpha}{2}\epsilon}\right).
		\end{aligned}
	\end{equation}
	Thus, $\left| g(\tau) \right| \le C \tau^{\alpha-1-\frac{\alpha}{2}\epsilon}$ follows. Since $\tau+r^{2/\alpha},\ \tau+s^{2/\alpha}\ge R$, 
	\begin{equation}
		|J_2| \le C \int\limits_{R}^{\infty} \tau^{-\alpha} \left(\tau+s^{2/\alpha}\right)^{ \alpha -1-\frac{\alpha}{2}\epsilon } \, d\tau \le \int\limits_{R}^{\infty} \tau^{-\alpha} \left(\tau+ a^{2/\alpha}\right)^{\alpha-1-\frac{\alpha}{2}\epsilon} \, d\tau.
	\end{equation}
	Therefore,
	\begin{equation}
		\begin{aligned}
			\limsup_{r-s\to 0} \left|J_1+J_2\right| &\le \limsup_{r-s\to 0} R^{1-\alpha}\left(r-s\right)^{\theta}C_{(a^{2/\alpha}, b^{2/\alpha})} + \int\limits_{R}^{\infty} \tau^{-\alpha} \left(\tau+ a^{2/\alpha}\right)^{\alpha-1-\frac{\alpha}{2}\epsilon}\, d\tau\\
			&=\int\limits_{R}^{\infty} \tau^{-\alpha} \left(\tau+ a^{2/\alpha}\right)^{\alpha-1-\frac{\alpha}{2}\epsilon}\, d\tau.
		\end{aligned}
	\end{equation}
	Take $R\to \infty$ to obtain the conclusion.
\end{proof}

\begin{cor}\label{cor. c2}
	One has
	\begin{equation}
		\phi \in C^2 (0,\infty).
	\end{equation}
\end{cor}
\begin{proof}
	By $\mathcal{I}_{\phi}\in C(0,\infty)$ and equation \eqref{eq. equation of phi}, the conclusion follows.
\end{proof}

\subsection{Singularity at the origin}\label{subsection. singularity subcritical}
It is guaranteed that the solution fulfills the equation in the classical sense at least $x\neq 0$. This subsection is devoted to obtaining the behavior of $\phi$ at $x=0$ according to the exponent $p>1$, and finishing the proof of Theorems~\ref{Theo. p>pF} and \ref{Theo. p>pF profile}.

\subsubsection{$p>3$}

We further show that $D[u^p](t)\in L^{\infty}(\mathbf{R}^N)$ if $p>2$. In the proof of Proposition~\ref{prop. mild solution for subcritical}, we can further impose the condition
\begin{equation}
	\frac{N}{2}p<q,
\end{equation}
which is possible if $Np/2<pq_c\ \Leftrightarrow p>2$. Then, we get
\begin{equation}
	\left\| D[u^p](t) \right\|_{L^{\infty}} \le C\int\limits_{0}^{t} (t-s)^{\alpha-1 -\frac{\alpha Np}{2q}}s^{-\frac{\alpha N}{2}\left( \frac{1}{q_c}-\frac{1}{q} \right)p}ds\le C t^{-\frac{\alpha N}{2q_c}}\le Ct^{-\frac{\alpha}{p-1}}
\end{equation}
which is possible since
\begin{equation}
	\frac{Np}{2q}<1\ \Leftrightarrow \frac{N}{2}p<q.
\end{equation}
Furthermore, by Proposition~\ref{prop. representation of singular initial data} with $A=\frac{2}{p-1}$, we see that
\begin{equation}
	\begin{aligned}
		\left|\left( P_{\alpha}(t)|\cdot|^{-\frac{2}{p-1}}\right)(x) \right|&\le C t^{-\frac{\alpha}{p-1}} \int\limits_{0}^{\infty}h_{\alpha}(\theta) \theta^{-\frac{1}{p-1}}d\theta \int\limits_{0}^{1} s^{\frac{1}{p-1}-1}(1-s)^{\frac{N}{2}-\frac{1}{p-1}-1}ds\\
		&\le Ct^{-\frac{\alpha}{p-1}}
	\end{aligned}
\end{equation}
provided $p>2$, since
\begin{equation}
	\int\limits_0^{\infty} h_{\alpha}(\theta)\theta^{-\frac{1}{p-1}}d\theta<\infty
\end{equation}
by \eqref{eq. integral of halpha}. In conclusion, we get
\begin{equation}
	|u(t,x)|\le C t^{-\frac{\alpha}{p-1}}.
\end{equation}

Next, we evaluate $\phi'$. Note that for a radially symmetric function $f$, we see that
\begin{equation}
	\begin{aligned}
		\nabla \left(e^{\Delta} f\right)(x) &= -C \int\limits_{\mathbf{R^N}}(x-y)e^{-\frac{|x-y|^2}{4}}f(y)dy\\
		&\to C \int\limits_{\mathbf{R}^N} y e^{-\frac{y^2}{4}} f(y)dy=0
	\end{aligned}
\end{equation}
as $x\to 0$. Hence, we get
\begin{equation}
	\phi'(0)=  \lim_{x\to 0} \nabla \left( \ell P_{\alpha}(1)|\cdot |^{-\frac{2}{p-1}}\right)(x).
\end{equation}
On the other hand, as in the proof of Proposition~\ref{prop. decay of derivative subcritical}, we can directly compute
\begin{equation}\label{eq. derivative of Palpha 1}
	\begin{aligned}
		& \frac{\partial }{\partial |x|}\left(P_{\alpha}(1)|\cdot |^{-\frac{2}{p-1}}\right)(x)\\
		&=  -|x|\frac{4^{-\frac{1}{p-1}}}{2\Gamma\left(\frac{1}{p-1}\right)}  \int\limits_{0}^{1} s^{\frac{1}{p-1}} (1-s)^{\frac{N}{2}-\frac{1}{p-1}-1} \int\limits_{0}^{\infty} h_{\alpha}(\theta) \theta^{-\frac{1}{p-1}-1}e^{-\frac{|x|^2}{4\theta}s} d\theta ds\\
		&= - \frac{4^{-\frac{1}{2}}}{2\Gamma\left(\frac{1}{p-1}\right)} \int\limits_{0}^{1} s^{\frac{1}{p-1}} \left(1-s\right)^{\frac{N}{2} -\frac{1}{p-1}-1} \int\limits_{0}^{\infty}h_{\alpha}\left(\frac{|x|^2}{w}\right) w^{\frac{1}{p-1}-1} e^{-\frac{ws}{4}} dw ds |x|^{1-\frac{2}{p-1}}.
	\end{aligned}
\end{equation}
Note that $h_{\alpha}(0)= \frac{1}{\Gamma(1-\alpha)}$ and 
\begin{equation}
	\int\limits_{0}^{1} s^{\frac{1}{p-1}} \left(1-s\right)^{\frac{N}{2} -\frac{1}{p-1}-1} \int\limits_{0}^{\infty}w^{\frac{1}{p-1}-1} e^{-\frac{ws}{4}} dw ds<\infty.
\end{equation}
Thus, if $p>3$, we get
\begin{equation}
	\frac{\partial }{\partial |x|}\left(P_{\alpha}(1)|\cdot |^{-\frac{2}{p-1}}\right)(x) \to 0
\end{equation}
as $|x|\to 0$. In particular, $\phi'(r)\to 0$ as $r\to 0$ follows.

By the equation \eqref{eq. equation of phi}, one has
\begin{equation}
	-r^{1-N} \frac{d}{dr} \left( r^{N-1} \frac{d\phi}{dr} \right) = \mathcal{I}_{\phi}(r)+\phi^p.
\end{equation}
Integrating both sides and using $\phi'(0)=0$, Proposition~\ref{prop. estimate of I}, we obtain
\begin{equation}\label{eq. phi prime from equation}
	\left| \phi'(r) \right|\simeq r^{1-\frac{2}{p-1}} + r^{1-N}\int\limits_{0}^{r}\rho^{N-1}\phi^{p}(\rho)d\rho
\end{equation}
near $r=0$.

By \eqref{eq. phi prime from equation} and $\phi\in L^{\infty}(0,\infty)$,
\begin{equation}
	\left| \phi'(r) \right| \simeq r^{1-\frac{2}{p-1}}
\end{equation}
and 
\begin{equation}
	\phi'(r) \simeq \int\limits_{0}^{r} \rho^{1-\frac{2}{p-1}}d\rho\ \Rightarrow\ \left| \phi(r)-\phi(0) \right|\simeq r^{2-\frac{2}{p-1}}
\end{equation}
follow.

\subsubsection{$3\ge p >2$}

We already show that $D[u^p](t)\in L^{\infty}(\mathbf{R}^N)$ for $p>2$. We shall obtain the boundedness of $\phi'$.

Note that by Proposition~\ref{prop. singularity of derivative subcritical},
\begin{equation}
	|\nabla u(t,x)|\le C t^{-\frac{\alpha N}{2} \left( \frac{1}{q_c}-\frac{1}{r} \right)-\frac{\alpha }{2}} |x|^{-\frac{N}{r}}\ \Rightarrow\ |\phi'(r)| \le C r^{-\frac{N}{r}}
\end{equation}
for any $2q_c/(p+1)<r<2q_c/(3-p)_+$. Since we now assume that $p\le 3$, we impose inevitably $N\ge2$. Take $r$ so that
\begin{equation}
	N\left(1-\frac{1}{r}\right)>1\ \Leftrightarrow\ r>\frac{N}{N-1}.
\end{equation}
This is possible since
\begin{equation}
	\frac{N}{N-1}<\frac{2q_c}{3-p}\ \Leftrightarrow\ p>p_F.
\end{equation}
Therefore, as $r\to 0$,
\begin{equation}
	\left| r^{N-1}\phi'(r) \right|\le C r^{N-1-\frac{N}{r}} \to 0.
\end{equation}
Thus, by the same argument as in the case of $p>3$, we can obtain \eqref{eq. phi prime from equation}. Thus,
\begin{equation}
	\left| \phi'(r) \right|\simeq r^{1-\frac{2}{p-1}}\quad \text{and}\quad \left| \phi(r)-\phi(0) \right|\simeq r^{2-\frac{2}{p-1}}
\end{equation}
follows. Hence, if $3>p>2$, we get $\left|\phi'(r)\right|\to \infty$ as $r\to 0$.

If $p=3$, then by \eqref{eq. phi prime from equation},
\begin{equation}
	\phi'(r)= \frac{ \int\limits_{0}^{r} \rho^{N-1} \left( \mathcal{I}_{\phi}(\rho)+\phi^{p}(\rho) \right) d\rho }{r^{N-1}}=\frac{  \int\limits_{0}^{r} \rho^{N-1} \mathcal{I}_{\phi}(\rho) d\rho }{r^{N-1}}+ \frac{\int\limits_{0}^{r}\rho^{N-1} \phi^{p}(\rho)d\rho }{r^{N-1}}
\end{equation}
and
\begin{equation}
	\frac{\int\limits_{0}^{r}\rho^{N-1} \phi^{p}(\rho)d\rho }{r^{N-1}}\le Cr \to 0.
\end{equation}
Note that $p=3>1+2/N$ means $N>1$. Therefore, by the l'H\^{o}pital's rule, if 
\begin{equation}
	\lim_{r\to 0} \frac{ r^{N-1} \mathcal{I}_{\phi}(r) }{(N-1)r^{N-2}}= \frac{1}{N-1} \lim_{r\to 0} r \mathcal{I}_{\phi}(r)
\end{equation}
exists, we obtain the desired conclusion. Indeed, at \eqref{eq. convergence of I as r to 0} in the proof of Proposition~\ref{prop. estimate of I}, we already proved that 
\begin{equation}
	r^{\frac{2}{p-1}} \mathcal{I}_{\phi}(r) = r \mathcal{I}_{\phi}(r)\to \frac{2}{\alpha } \int\limits_{0}^{\infty} w^{\frac{2}{p-1}-1}f(w)dw 
\end{equation}
as $r\to 0$. We can in fact obtain the exact value of $\phi'(0)$ when $p=3$. Indeed, by \eqref{eq. derivative of Palpha 1}, if $p=3$, then
\begin{equation}
	\begin{aligned}
		&\frac{\partial }{\partial |x|} \left(P_{\alpha}(1) |\cdot |^{-\frac{2}{p-1}} \right)(x)\\
		&= -\frac{4^{-\frac{1}{2}}}{2\Gamma\left(\frac{1}{2}\right)} \int\limits_{0}^{1} s^{\frac{1}{2}} (1-s)^{\frac{N}{2} -\frac{3}{2} } \int\limits_{0}^{\infty} h_{\alpha}\left(\frac{|x|^2}{w}\right) w^{-\frac{1}{2}} e^{-\frac{ws}{4}} \, dw \, ds\\
		&\to -\frac{1}{4\Gamma(1/2)} \frac{1}{\Gamma(1-\alpha)} \int\limits_{0}^{1} s^{\frac{1}{2}}(1-s)^{\frac{N}{2}-\frac{3}{2}} \int\limits_{0}^{\infty} w^{-\frac{1}{2}}e^{-w}dw \left(2 s^{-\frac{1}{2}}\right) ds\\
		&=- \frac{1}{(N-1)\Gamma(1-\alpha)}
	\end{aligned}
\end{equation}
as $|x|\to 0$. Thus, we arrive at 
\begin{equation}
	\phi'(0) = -\frac{\ell }{(N-1)(1-\alpha)} \neq 0.
\end{equation}

\subsubsection{$p=2$}

Take $r$ so that $\frac{Np}{2}<r$ and
\begin{equation}
	r<\frac{\alpha p q_c}{\left(1-p (1-\alpha) \right)_+}\ \Leftrightarrow\ \frac{\alpha N}{2}\left(\frac{1}{q_c}-\frac{1}{r}\right)<\frac{1}{p}.
\end{equation}
This is possible since
\begin{equation}
	\frac{Np}{2} <\frac{\alpha p q_c}{\left(1-p (1-\alpha) \right)_+}\ \Leftrightarrow\ \alpha < p-1 =1.
\end{equation}
Then,
\begin{equation}
	\begin{aligned}
		\left\| D[u^p](t) \right\|_{L^{\infty}} &\le C \int\limits_0^{t} (t-s)^{\alpha-1 -\frac{\alpha N}{2}\frac{p}{r} } s^{-\frac{\alpha N}{2} \left(\frac{1}{q_c}-\frac{1}{r}\right)p }ds\\
		&\le C t^{ \alpha -\frac{\alpha N}{2}\left( \frac{p}{r} -\frac{p}{q_c}-\frac{p}{r} \right) }\le Ct ^{-\frac{\alpha}{p-1}}= C t^{-\alpha}.
	\end{aligned}
\end{equation}
The above calculation makes sense since 
\begin{equation}
	1-\frac{N}{2} \frac{p}{r}>0\ \Leftrightarrow\ r>\frac{Np}{2}.
\end{equation}
It suffices to see the log singularity of $ P_{\alpha}(t)|\cdot|^{-\frac{2}{p-1}}$ . Indeed, by Proposition~\ref{prop. representation of singular initial data} with $A=\frac{2}{p-1}$,
\begin{equation}
	\begin{aligned}
		\left( P_{\alpha}(t)|\cdot|^{-\frac{2}{p-1}} \right)(x)&\simeq t^{-\alpha} \int\limits_{0}^{\infty} h_{\alpha}(\theta) \theta^{-1}\int\limits_{0}^{1} (1-s)^{\frac{N}{2}-2} e^{-\frac{|x|^2}{4t^{\alpha}\theta}s}ds d\theta\\
		&= t^{-\alpha} \int\limits_{0}^{1} (1-s)^{\frac{N}{2}-2}\int\limits_{0}^{\infty} h_{\alpha}(\theta) \theta^{-1}e^{-\frac{|x|^2}{4t^{\alpha}\theta}s}d\theta ds.
	\end{aligned}
\end{equation}
Here, since $s<1$, if $|x|^2/t^{\alpha}$ is sufficiently small, by Proposition~\ref{prop. singularity of the halpha integral} with $\beta=1$ and $q=\frac{|x|^2s}{4t^{\alpha}}$,
\begin{equation}
	\int\limits_{0}^{\infty} h_{\alpha}(\theta) \theta^{-1}e^{-\frac{|x|^2}{4t^{\alpha}\theta}s}d\theta \simeq \left|
	\log \frac{|x|^2}{t^{\alpha}} +\log s \right| \le \left| \log\frac{|x|^2}{t^{\alpha}} \right| + \left|\log s\right|
\end{equation}
and
\begin{equation}
	\int\limits_{0}^{\infty} h_{\alpha}(\theta) \theta^{-1}e^{-\frac{|x|^2}{4t^{\alpha}\theta}s}d\theta \ge \int\limits_{0}^{\infty} h_{\alpha}(\theta) \theta^{-1}e^{-\frac{|x|^2}{4t^{\alpha}\theta}}d\theta \simeq \left|\log \frac{|x|^2}{t^{\alpha}} \right| 
\end{equation}
follow. Thus,
\begin{equation}
	\begin{aligned}
		\left( P_{\alpha}(t)|\cdot|^{-\frac{2}{p-1}} \right)(x)&\le C t^{-\alpha} \int\limits_{0}^{1} \left(1+ \left| \log s \right|\right)(1-s)^{\frac{N}{2}-2} ds  \left| \log \frac{|x|^2}{t^{\alpha}} \right| \\
		&\le Ct^{-\alpha}\left| \log \frac{|x|^2}{t^{\alpha}} \right| 
	\end{aligned}
\end{equation}
and
\begin{equation}
	\begin{aligned}
		\left( P_{\alpha}(t)|\cdot|^{-\frac{2}{p-1}} \right)(x)&\ge C t^{-\alpha} \int\limits_{0}^{1}(1-s)^{\frac{N}{2}-2} ds  \left| \log \frac{|x|^2}{t^{\alpha}} \right| \\
		&\ge Ct^{-\alpha}\left| \log \frac{|x|^2}{t^{\alpha}} \right| 
	\end{aligned}
\end{equation}
are obtained. Note that we premise $N\ge 3$ in this situation. Therefore, we arrive at
\begin{equation}
	u(t,x) \simeq t^{-\alpha}  \left|
	\log\frac{|x|^2}{t^{\alpha}} \right| .
\end{equation}
Moreover, from \eqref{eq. phi prime from equation}, we obtain $\left| \phi'(r) \right| \ge C r^{1-\frac{2}{p-1}}$. Furthermore, for sufficiently small $r\ll1$,
\begin{equation}
	\begin{aligned}
		\left| \phi'(r) \right|  &\simeq r^{1-\frac{2}{p-1}} + r^{1-N} \int\limits_{0}^{r} \rho^{N-1} \left| \log \rho \right|^{p}d\rho\\
		&\le C r^{1-\frac{2}{p-1}} +  C \int\limits_{0}^{r} \left(-\log \rho\right)^{2}d\rho\\
		&\le Cr^{1-\frac{2}{p-1}} +C\le C r^{1-\frac{2}{p-1}}.
	\end{aligned}
\end{equation}
Therefore, we arrive at $\phi'(r)\simeq r^{1-\frac{2}{p-1}}$.

\subsubsection{$p<2$}

Take $r$ so that
\begin{equation}
	r<\min \left(\frac{\alpha p q_c}{\left(1-p (1-\alpha) \right)_+},\  \frac{q_c}{2-p}  \right)\quad \text{and}\quad pq_c<r.
\end{equation}
This is possible since 
\begin{equation}
	pq_c<\frac{\alpha p q_c}{1-p (1-\alpha)}\ \Leftrightarrow\ 1-p(1-\alpha)<\alpha\ \Leftrightarrow\ 1<p.
\end{equation}
By \eqref{MPMQ lambdaN}, we see that
\begin{equation}
	\begin{aligned}
		\| D[u^p](t)\|_{L^{\frac{q_c}{2-p}}}&\le \int\limits_{0}^{\infty}h_{\alpha}(\theta) \theta^{1-\frac{N}{2} \left(\frac{p}{r} - \frac{2-p}{q_c}\right)}d\theta
		\int\limits_{0}^{t} (t-s)^{\alpha-1 - \frac{\alpha N}{2}\left( \frac{p}{r}-\frac{2-p}{q_c} \right)} s^{-\frac{ \alpha N}{2}\left( \frac{1}{q_c}-\frac{1}{r} \right)p}ds\\
		&\le C t^{-\frac{\alpha N}{2}\left( \frac{1}{q_c}-\frac{2-p}{q_c} \right)}=Ct^{-\alpha}.
	\end{aligned}
\end{equation}
This is possible since
\begin{equation}
	1-\frac{\alpha N}{2} \left(\frac{p}{r} -\frac{2-p}{q_c}\right)>0\ \Leftrightarrow\ r>pq_c.
\end{equation}
We get by \eqref{eq. singularity estimate via Lorentz} and \eqref{eq. Lorentz le Lebesgue},
\begin{equation}
	D[u^p](t,x)\le C t^{-\alpha}|x|^{2-\frac{2}{p-1}}
\end{equation}
since
\begin{equation}
	\frac{N}{ \frac{q_c}{2-p} }= 2-\frac{2}{2-p}.
\end{equation}
On the other hand, by Proposition~\ref{prop. representation of singular initial data} with $A=\frac{2}{p-1}$,
\begin{equation}
	\begin{aligned}
		\left( P_{\alpha}(t)|\cdot|^{-\frac{2}{p-1}} \right) &\simeq t^{-\frac{\alpha}{p-1}} \int\limits_{0}^{\infty} h_{\alpha}(\theta) \theta^{-\frac{1}{p-1}} \int\limits_{0}^{1} s^{\frac{1}{p-1}-1} (1-s)^{\frac{N}{2}-\frac{1}{p-1}-1} e^{-\frac{|x|^2s}{4t^{\alpha}\theta}}ds d\theta\\
		& = t^{-\frac{\alpha}{p-1}}\int\limits_{0}^{1} s^{\frac{1}{p-1}-1} (1-s)^{\frac{N}{2}-\frac{1}{p-1}-1} \left( \int\limits_{0}^{\infty} h_{\alpha}(\theta)\theta^{-\frac{1}{p-1}} e^{-\frac{|x|^2 s}{4t^{\alpha}\theta}} d\theta \right)ds.
	\end{aligned}
\end{equation}
Furthermore, by Proposition~\ref{prop. singularity of the halpha integral} with $\beta=\frac{1}{p-1}>1$ and $q= \frac{|x|^2s}{4t^{\alpha}}$,
\begin{equation}
	\begin{aligned}
		\int\limits_{0}^{\infty} h_{\alpha}(\theta)\theta^{-\frac{1}{p-1}} e^{-\frac{|x|^2 s}{4t^{\alpha}\theta}} d\theta &\simeq \left( \frac{|x|^2s}{t^{\alpha}} \right)^{1-\frac{1}{p-1}}.
	\end{aligned}
\end{equation}
Therefore, we get
\begin{equation}
	\begin{aligned}
		\left( P_{\alpha}(t)|\cdot|^{-\frac{2}{p-1}} \right) &\simeq t^{-\alpha} |x|^{2-\frac{2}{p-1}} \int\limits_{0}^{1} (1-s)^{\frac{N}{2}-\frac{1}{p-1}} ds \\
		&\simeq t^{-\alpha} |x|^{2-\frac{2}{p-1}} .
	\end{aligned}
\end{equation}
Then, we arrive at
\begin{equation}
	u(t,x) \simeq t^{-\alpha} |x|^{2-\frac{2}{p-1}}
\end{equation}
for $R\le 1$. Therefore, near $r=0$,
\begin{equation}
	\begin{aligned}
		r^{1-N}\int\limits_{0}^{r}\rho^{N-1} \phi^{p}(\rho)d\rho &\le C r^{1-N}\int\limits_{0}^{t} \rho^{N-1+ 2(p-1)-\frac{2}{p-1}}d\rho\\
		&\le C r^{2p-1 -\frac{2}{p-1}}\\
		&\le Cr^{1-\frac{2}{p-1}}
	\end{aligned}
\end{equation} 
since $2p-1>1$. By \eqref{eq. phi prime from equation}, $|\phi'(r)|\simeq r^{1-\frac{2}{p-1}}$ and $\phi(r)\simeq r^{2-\frac{2}{p-1}}$ are proved.

\section{Discussion for $p=p_F$}\label{sec. critical}

This section is devoted to proving Theorems~\ref{Theo. p=pF} and \ref{Theo. p=pF profile}. Main arguments are similar to the discussion for $p>p_F$. The principal statements of the following discussion can be obtained formally by replacing $p$ with $p_F$ in the previous calculations in Section~\ref{sec. subcritical}. One of the major differences is the initial condition: $\left(P_{\alpha}(t)\delta_0\right)(x)= Z(t,x)$, another is the deduction of the coefficient $(1-\alpha)^{N/2}$.

\subsection{Existence and convergence to the initial data}
We shall obtain a solution with the self-similarity \eqref{eq. def of self similar alpha < 1} of the integral equation with $\mu= \ell \delta_0$ via the fixed point argument referring to the proof of  \cite[Theorem~1.4]{HisaKojima24}.

\begin{prop}\label{prop. mild solution for critical}
	Suppose that $p=p_F$. For sufficiently small $\ell>0$, there exists a radially symmetric, nonincreasing and nonnegative function $u(t,x)$ which satisfies \eqref{eq. integral equation} with $\mu= \ell \delta_0$ for $t>0$ and $x\in\mathbf{R}^N$ with the self-similarity \eqref{eq. def of self similar alpha < 1}. Furthermore, for any $1\le q < \frac{N}{(N-2)_+}$, there exists $C=C_q$ such that
	\begin{equation}\label{eq. Lq estimate under q* for critical}
		\left\| u(t) \right\|_{L^q}\le C(1-\alpha)^{\frac{N}{2}} t^{-\frac{\alpha N}{2}\left(1-\frac{1}{q}\right)}\quad \text{for all}\quad t>0.
	\end{equation}
\end{prop}

\begin{proof}
	
	\noindent \underline{\textbf{Step 1.} Fixed point argument}
	
	The proof is based on the fixed point theorem by \cite[Theorem~1.4]{HisaKojima24}. Set
	\begin{equation}
		\begin{aligned}
			X:= &C  \left((0,\infty)  ; L^p \left( \mathbf{R}^N \right) \right)\\
			&\cap\left\{ x\mapsto u(t,x) \text{ is radially symmetric and non increasing with respect to }|x| \right\}
		\end{aligned}
	\end{equation}
	and
	\[
	\begin{aligned}
		\|u\|_X&:= \sup_{t\in(0,\infty)} t^{\frac{\alpha N}{2}\left(1-\frac{1}{p}\right)} \|u(t)\|_{L^p},\\ 
		B_{K}^{X}&:= \left\{ u\in X; \|u\|_{X}\le K,\quad u(t,x)\ge 0\ \text{for}\ t>0\ \text{and}\ x\in \mathbf{R}^N \right\}.
	\end{aligned}
	\]
	For $u\in X$, define
	\[
	\Phi(u)(t):= \ell P_\alpha(t)\delta_0 +\int\limits_0^t  (t-s)^{\alpha-1}S_\alpha(t-s)u(s)^p \,ds.
	\]
	We are going to show below that $\Phi$ maps $B_{K}^{X}$ into itself. Firstly, by Proposition~\ref{prop. rad sym and convolution}, $\Phi(u)(t,x)$ is radially symmetric and nonincreasing. Also, $\Phi(u)(t,x)$ is defined every $x\neq 0$ via Proposition~\ref{prop. rad everywhere}. Take any $u\in B_{K}^{X}$. Since
	\[
	\frac{N}{2}\left(1-\frac{1}{p}\right) = \frac{1}{p}<1
	\]
	for $p= p_F$, then \eqref{eq. integral of halpha} yields
	\[
	\int\limits_0^\infty h_\alpha(\theta) \theta^{-\frac{N}{2}(1-\frac{1}{p})} \, d\theta= \frac{\Gamma\left(1-\frac{N}{2}(1-\frac{1}{p})\right)}{\Gamma\left(1-\frac{N\alpha}{2}(1-\frac{1}{p})\right)} <\infty
	\]
	and
	\[
	\int\limits_0^\infty h_\alpha(\theta) \theta^{1-\frac{N}{2}(1-\frac{1}{p})} \, d\theta=\frac{\Gamma\left(2-\frac{N}{2}(1-\frac{1}{p})\right)}{\Gamma\left(1+\alpha-\frac{N\alpha}{2}(1-\frac{1}{p})\right)} <\infty.
	\]
	Furthermore, since 
	\begin{equation}
		\left(P_{\alpha}(t)\delta_0\right)(x)= \int\limits_{0}^{\infty} h_{\alpha}(\theta) G\left(t^{\alpha}\theta, x\right)\, d\theta,
	\end{equation}
	it follows that 
	\begin{equation*}
		\begin{aligned}
			\left\| P_{\alpha}(t)\delta_0 \right\|_{L^p} &\le \int\limits_{0}^{\infty } h_{\alpha}(\theta) \left\| G\left(t^{\alpha}\theta, \cdot\right) \right\|_{L^p} d\theta\\
			& \le C \int\limits_{0}^{\infty} h_{\alpha}(\theta)  \left(t^{\alpha}\theta\right)^{-\frac{N}{2}\left(1-\frac{1}{p}\right)}d\theta \\
			&\le C_1 t^{-\frac{\alpha N}{2}\left(1-\frac{1}{p}\right)}.
		\end{aligned}
	\end{equation*}
	On the other hand, by \eqref{eq. Beta function} and \eqref{MPMQ lambdaN}, we get
	\begin{equation*}
		\begin{split}
			\left\|D[u^p](t)\right\|_{L^p} &\le\int\limits_0^t  (t-s)^{\alpha-1}\|S_\alpha(t)u(s)^p\|_{L^p}\,ds \\
			&\le C\int\limits_0^t (t-s)^{\alpha-1-\frac{\alpha N}{2}\left(1-\frac{1}{p}\right)} \|u(s)^p\|_{L^1} \, ds\\
			&\le CK^pt^{- \frac{\alpha N}{2}\left(1-\frac{1}{p}\right) } 
			\frac{\Gamma\left(\alpha -\frac{\alpha N}{2}\left(1-\frac{1}{p}\right) \right) \Gamma\left( 1-\frac{\alpha N}{2}(p-1) \right) }{\Gamma\left( \alpha +1 -\frac{\alpha N}{2}(p-1) \left(\frac{1}{p}+1\right) \right)}.
		\end{split}
	\end{equation*}
	Here, since $p=p_F$, we use \eqref{eq. property of Gamma function} to obtain
	\begin{equation}
		\begin{aligned}
			\Gamma\left(1-\frac{\alpha N}{2} \left(p-1\right)\right)&= \Gamma(1-\alpha)\\
			&=(1-\alpha)^{-1}\Gamma(2-\alpha).
		\end{aligned}
	\end{equation}
	Thus, we arrive at
	\begin{equation}
		\| D[u^p](t)\|_{L^p}\le C_2 (1-\alpha)^{-1} K^pt^{-\frac{\alpha N}{2}\left(1-\frac{1}{p}\right)}.
	\end{equation}
	Note that $C_1$ and $C_2$ can be taken independent of $\alpha$ if $\alpha$ is close to $1$. Now, take $K>0$ so that
	\begin{equation}
		C_1 \ell + C_2(1-\alpha)^{-1}K^p \le  \frac{K}{2}.
	\end{equation}
	Indeed, choose
	\begin{equation}
		K= c (1-\alpha)^{\frac{N}{2}}\ \text{and}\ \ell= c^*(1-\alpha)^{\frac{N}{2}},
	\end{equation}
	where $c$ and $c^*$ are small constants independent of $\alpha$ so that
	\begin{equation}
		\begin{aligned}
			C_1 \ell + C_2(1-\alpha)^{-1} c^p (1-\alpha)^{\frac{Np }{2}} &=\left( C_1 c^* + C_2 c^p\right) (1-\alpha)^{\frac{N}{2}} \\
			&\le \frac{1}{2} c (1-\alpha)^{\frac{N}{2}}= \frac{K}{2}.
		\end{aligned}
	\end{equation}
	Therefore, $\Phi$ maps $B_{K}^{X}$ into $B_{K}^{X}$. By the same argument, we can show that $\Phi:B_K^{X}\to B_K^{X}$ is a contraction mapping for $K=c(1-\alpha)^{\frac{N}{2}}$ for small $c>0$. In particular,
	\begin{equation}
		\left\| u(t) \right\|_{L^p}\le C (1-\alpha)^{\frac{N}{2}} t^{-\frac{\alpha N}{2}\left( 1-\frac{1}{p} \right)}
	\end{equation}
	follows.
	
	\noindent \underline{\textbf{Step 2.} Self-similarity}
	
	The fixed point fulfills a self-similarity \eqref{eq. def of self similar alpha < 1}. Indeed, we observe that
	
	\begin{equation}
		\begin{aligned}
			\|u_{\lambda}\|_X&= \sup_{t\in(0,\infty)} t^{\beta}\|u_{\lambda}(t)\|_{L^p}\\
			&= \sup_{t\in(0,\infty)} t^{\beta} \|u(\lambda^{2}t)\|_{L^p}\lambda^{\frac{2\alpha}{p-1}-\frac{\alpha N}{p}}\\
			&= \|u\|_{X} \lambda^{\frac{2\alpha}{p-1}-2\beta-\frac{\alpha N}{p}}
		\end{aligned}
	\end{equation}
	and
	\[
	\frac{2\alpha}{p-1} -2\beta -\frac{\alpha N}{p}=0
	\]
	provided $p=p_F$. It implies that $\|u_{\lambda}\|_X=\|u\|_X \le K$. Note that
	\[
	\left( P_{\alpha}(t)\delta_0 \right)_{\lambda}=\left(Z(t,\cdot)\right)_{\lambda} P_{\alpha}(t)\delta_0.
	\]
	Therefore, $u_{\lambda}$ is also a fixed point of $\Phi$ in $B_{M}$. Thus, the uniqueness yields $u_{\lambda}=u$.
	
	\noindent \underline{\textbf{Step 3.} Estimate \eqref{eq. Lq estimate under q* for critical}}
	
	Since $u^p(t)\in L^1(\mathbf{R}^N)$, by \eqref{eq. Beta function},
	\begin{equation}
		\begin{aligned}
			\| u(t)\|_{L^1} &\le \ell \int\limits_{0}^{\infty} h_{\alpha}(\theta) \left\| G\left(t^{\alpha}\theta, \cdot\right) \right\|_{L^1} d\theta +  C \int\limits_{0}^{t} (t-s)^{\alpha-1} \| u^p(s)\|_{L^1} ds\\
			&\le C \ell +C \int\limits_{0}^{t} (t-s)^{\alpha-1} s^{-\alpha}ds (1-\alpha )^{\frac{Np}{2}}\le C (1-\alpha)^{\frac{N}{2}}.
		\end{aligned}
	\end{equation}
	Therefore, the interpolation inequality implies
	\begin{equation}
		\|u(t)\|_{L^r} \le C(1-\alpha)^{\frac{N}{2}} t^{-\frac{\alpha N}{2} \left( 1-\frac{1}{r} \right) }
	\end{equation}
	for $1\le r\le p$. Finally, we see that for $q<\frac{N}{(N-2)_+}$,
	\begin{equation}
		\| P_{\alpha}(t)\delta_0\|_{L^q}\le C \int\limits_{0}^{\infty}h_{\alpha}(\theta) \left\| G\left(t^{\alpha}\theta ,\cdot\right) \right\|_{L^q} d\theta\le C t^{-\frac{\alpha N}{2}\left(1-\frac{1}{q}\right)}
	\end{equation}
	since $\frac{N}{2}\left(1-\frac{1}{q} \right)<1 $. Note that $p_F<\frac{N}{(N-2)_+}$, therefore we can take $q\in \left(p, \frac{N}{(N-2)_+}\right)$. Then, by \eqref{eq. property of Gamma function}, \eqref{eq. Beta function} and \eqref{MPMQ lambdaN},
	\begin{equation}
		\begin{aligned}
			\| D[u^p](t)\|_{L^q} &\le C \int\limits_{0}^{\infty}h_{\alpha}\theta^{1-\frac{N}{2}\left( 1-\frac{1}{q} \right)}\,d\theta \int\limits_{0}^{t} (t-s)^{\alpha-1-\frac{\alpha N}{2}\left( 1-\frac{1}{q} \right)} \|u(s)\|_{L^p}^pds\\
			&\le C(1-\alpha)^{\frac{Np}{2}} \int\limits_{0}^{t}(t-s)^{\alpha -1-\frac{\alpha N}{2}\left( 1-\frac{1}{q} \right)} s^{-\alpha}ds\\
			&\le C(1-\alpha)^{\frac{N}{2}} t^{-\frac{\alpha N}{2}\left( 1-\frac{1}{q} \right)}.
		\end{aligned}
	\end{equation}
	Therefore, $\|u(t)\|_{L^q}\le C (1-\alpha)^{\frac{N}{2}}t^{-\frac{\alpha N}{2}\left( 1-\frac{1}{q} \right)}$ holds for all $p\le q <\frac{N}{(N-2)_+}$. 
\end{proof}

Next, we obtain the estimate \eqref{eq. convergence to delta} for large $R= |x|^2/t^{\alpha}$, which is regarded as the representation of the convergence to the initial data. See Remark~\ref{rem. convergence to the initial data critical}. Combining with the decay estimate of $P_{\alpha}(t)\delta_0$, we can obtain \eqref{eq. large R critical}.

\begin{prop}\label{prop. decay of D critical}
	Let $u$ be the solution obtained in Proposition~\ref{prop. mild solution for critical}. Then, for large enough $R>0$, it follows that
	\begin{equation}
		D[u^p](t,x) \le CR^{-1}|x|^{-N}
	\end{equation}
	for all $t>0$ and $x\neq0$. Furthermore, we can take constant $C>0$ so that
	\begin{equation}\label{eq. 1-alpha}
		C\le C'(\alpha) (1-\alpha)^{N/2}
	\end{equation}
	and $\limsup_{\alpha\to 1} C'(\alpha) \in (0,\infty)$.
\end{prop}

\begin{proof}
	By the self-similarity, it suffices to prove that
	\begin{equation}
		D[u^p](1,x) \le C(1-\alpha)^{\frac{N}{2}} |x|^{-N-2}.
	\end{equation}
	We use \eqref{eq. Lq estimate under q* for critical} and Proposition~\ref{prop. decay estimate for Duhamel term} with $f(t,x)=u^{p}(t,x)$, which satisfies the following:
	\begin{equation}
		f(t,x) \le \left\{
		\begin{aligned}
			& C(1-\alpha)^{\frac{N}{2}} t^{- \frac{\alpha N}{2}\left(1-\frac{1}{q}\right)p } |x|^{-\frac{pN}{q}}\ &&\text{for}\ |x|\le 1,\\
			& C(1-\alpha)^{\frac{N}{2}} t^{-\frac{\alpha N}{2}\left(1-\frac{1}{r}\right)p} |x|^{-\frac{pN}{r}}\ &&\text{for}\ |x|\ge 1.
		\end{aligned}
		\right.
	\end{equation}
	Note that $(1-\alpha)^{Np/2}\le (1-\alpha)^{N/2}$ since $0<\alpha<1$.
	Here, in \eqref{eq. Lq estimate under q* for critical}, we take $q$ and $r$ satisfying
	\begin{equation}
		p<q< \frac{\alpha (N+2)}{\left( \alpha (N+2)-2 \right)_+},\quad \text{and}\quad1\le r<p
	\end{equation}
	so that
	\begin{equation}
		\frac{\alpha N}{2}\left(1-\frac{1}{q}\right) p <1,\quad \frac{p}{q} <1
	\end{equation}
	and
	\begin{equation}
		\frac{\alpha N}{2}\left(1-\frac{1}{r}\right) p <1,\quad \frac{p}{r}>1.
	\end{equation}
	Note that
	\begin{equation}\label{eq. p<p alpha}
		p=p_F<\frac{\alpha (N+2)}{ \alpha (N+2)-2 }\ \Leftrightarrow\ \alpha<1
	\end{equation}
	is true for $0<\alpha<1$. 
	
	Since $p/r>1$, it follows by Proposition~\ref{prop. decay estimate for Duhamel term} that 
	\begin{equation}
		D[u^p](1,x) \le C |x|^{-\frac{pN}{r}}.
	\end{equation}
	In particular, if we take $r=1$, one has
	\begin{equation}
		D[u^p](1,x) \le C |x|^{-pN}= C |x|^{-N-2}.
	\end{equation}
	Thus, we complete the proof.
\end{proof}

Proposition~\ref{prop. decay of D critical} says that
\begin{equation}
	D[u^p](t,x) \le C t^{\alpha} |x|^{-N-2}.
\end{equation}
Therefore, the convergence to the initial data \eqref{eq. convergence to delta} follows:
\begin{equation}
	\left| u(t,x) - \ell P_{\alpha}(t)\delta_0 \right| = \left| D[u^p](t,x) \right|\le C t^{\alpha} |x|^{-N-2}.
\end{equation}

Moreover, by \cite{Kochubei90} or \cite[Proposition~1]{EidKochu04}, it is known that for $R\ge 1$,
\begin{equation}\label{eq. decay Z}
	0\le Z(t,x) \le C t^{-\frac{\alpha N}{2}} \exp\left(-\sigma R^{-\frac{1}{2-\alpha}}\right)
\end{equation}
follows for some $C,\ \sigma >0$. Therefore,
\begin{equation}
	\begin{aligned}
		\left(P_{\alpha}(t)\delta_0\right) (x)& = Z(t,x) \\
		&\le C t^{-\frac{\alpha N}{2}} \exp\left(-\sigma R^{\frac{1}{2-\alpha}}\right)\\
		&\le C |x|^{-N} R^{\frac{N}{2}} \exp\left(-\sigma R^{\frac{1}{2-\alpha}}\right)\\
		&\le C |x|^{-N} R^{-1}
	\end{aligned}
\end{equation}
for large $R>0$. On the other hand, one has $\ell \simeq C (1-\alpha)^{N/2}$ by \eqref{eq. Hisa Kojima}. Combining with \eqref{eq. 1-alpha}, we get \eqref{eq. large R critical}.

Now, we have gave the existence of the integral solution of \eqref{eq. Fujita critical} satisfying \eqref{eq. large R critical}. We further show the regularity in the next subsection.

\subsection{Space regularity}

This subsection is devoted to deducing the regularity of the integral solution obtained in the previous subsection.

\begin{prop}\label{prop. decay of derivative critical}
	Let $u$ be the solution obtained in Proposition~\ref{prop. mild solution for critical}. Then, for each $t>0$, $\nabla u(t,x)$ exists for almost all $x \neq 0$. Furthermore, for any $r$ satisfying
	\begin{equation}
		1<r<\frac{N}{(N-1)_+},
	\end{equation}
	there exists $C=C_r$ such that for all $t>0$ and almost all $x\neq 0$,
	\begin{equation}
		\left| \nabla u(t,x) \right| \le C t^{-\frac{\alpha N}{2} \left( 1-\frac{1}{r}\right)-\frac{\alpha }{2}} |x|^{-\frac{N}{r}}.
	\end{equation}
\end{prop}

\begin{proof}
	Differentiability for almost all $x\neq 0$ is guaranteed by the fact that $u(t,x)$ is nonincreasing with respect to $|x|$.
	By using \eqref{eq. singularity estimate via Lorentz}, \eqref{eq. nabla G} and
	\begin{equation}
		\left(P_{\alpha}(t) \delta_0\right)(x) = \int\limits_{0}^{\infty} h_{\alpha}(\theta) G(t^{\alpha}\theta ,x) d\theta,
	\end{equation}
	we directly compute
	\begin{equation}
		\begin{aligned}
			\left| \nabla P_{\alpha}(t)\delta_0 \right| &\le \int\limits_{0}^{\infty }h_{\alpha}(\theta) \left| \nabla G(t^{\alpha} \theta, x ) \right|d\theta\\
			&\le C \int\limits_{0}^{\infty} \left(t^{\alpha}\theta\right)^{-\frac{1}{2}} \left\| G\left(2t^{\alpha}\theta,\cdot\right) \right\|_{L^{r,\infty}} d\theta |x|^{-\frac{N}{r}}\\
			&\le t^{-\frac{\alpha N}{2} \left( 1-\frac{1}{r} \right)  - \frac{\alpha}{2}} \int\limits_{0}^{\infty} h_{\alpha}(\theta) \theta^{-\frac{N}{2}\left(1-\frac{1}{r}\right)-\frac{1}{2}} d\theta |x|^{-\frac{N}{r}}
		\end{aligned}
	\end{equation}
	provided
	\begin{equation}
		-\frac{N}{2} \left(1- \frac{1}{r}\right)-\frac{1}{2}>-1\ \Leftrightarrow\ r< \frac{N}{\left(N-1\right)_+}.
	\end{equation}
	We can derive the desired estimate of $D[u^p](t,x)$ by a similar argument to the proof of Proposition~\ref{prop. singularity of derivative subcritical} by replacing $q\leftrightarrow p$ and $q_c \leftrightarrow 1$. In conclusion,
	\begin{equation}
		\begin{aligned}
			&\left| \nabla D[u^p](t,x) \right|\\
			&\le C \int\limits_{0}^{t}\int\limits_{0}^{\infty}  h_{\alpha}(\theta) \theta (t-s)^{\alpha-1} \left( (t-s)^{\alpha}\theta \right)^{-\frac{1}{2}} \left\| e^{2(t-s)^{\alpha}\theta \Delta }u^{p}(s)\right\|_{L^{r,\infty}} d\theta ds |x|^{-\frac{N}{r}}\\
			&\le C  \int\limits_{0}^{\infty}h_{\alpha}(\theta) \theta^{\frac{1}{2}-\frac{N}{2}\left(1-\frac{1}{r}\right)} \int\limits_{0}^{t} (t-s)^{\frac{\alpha}{2}-1 - \frac{\alpha N}{2}\left( 1-\frac{1}{r} \right)} s^{-\alpha}ds\\
			&\le C t^{-\frac{\alpha N}{2}\left(1-\frac{1}{r}\right) -\frac{\alpha}{2}}
		\end{aligned}
	\end{equation}
	follows for $r<\frac{N}{(N-1)_+}$. Thus, we complete the proof.
\end{proof}

\begin{prop}\label{prop. -N-1-epsilon}
	Let $u$ be the solution obtained in Proposition~\ref{prop. mild solution for critical}. Then, it follows that
	\begin{equation}
		\left| \nabla u(1,x) \right| \le C |x|^{-N-4-\frac{4}{N}}
	\end{equation}
	for large $|x|$.
\end{prop}
\begin{proof}
	By \eqref{eq. decay Z}, obviously $\left| \nabla P_{\alpha}(1)\delta (x)  \right|\le C|x|^{-N-4-\frac{4}{N}}$ holds.
	
	On the other hand, by Proposition~\ref{prop. mild solution for critical}, one has
	\begin{equation}
		u^{p}(t,x)\le C t^{- \frac{\alpha N}{2}\left(1-\frac{1}{q}\right)p } |x|^{-\frac{pN}{q}}
	\end{equation}
	for $q$ such that
	\begin{equation}
		p<q<\frac{\alpha (N+2)}{\left( \alpha (N+2) -2\right)_+}.
	\end{equation}
	Note that such $q$ can be taken since \eqref{eq. p<p alpha} holds. Furthermore, by Proposition~\ref{prop. decay of D critical}, we already know that 
	\begin{equation}
		u(t,x)\le C R^{-1}|x|^{-N}
	\end{equation}
	for large $R>0$. Therefore, for $|x|^2>t^{\alpha}$ and $0<t<1$, we get
	\begin{equation}
		u^{p}(t,x)\le C R^{-p} |x|^{-Np} \le C t^{\alpha p} |x|^{-Np-2p} =C t^{\alpha p} |x|^{-N-4-\frac{4}{N}}
	\end{equation}
	Now we use Proposition~\ref{prop. decay estimate for Duhamel term} for $f(t,x)=u^{p}(t,x)$ with
	\begin{equation}
		f(t,x) \le \left\{
		\begin{aligned}
			&C t^{- \frac{\alpha N}{2}\left(1-\frac{1}{q}\right)p } |x|^{-\frac{pN}{q}}\ &&\text{for}\ |x|\le 1,\\
			&C t^{\alpha p} |x|^{-N-4-\frac{4}{N}}\ &&\text{for}\ |x|\ge 1
		\end{aligned}
		\right.
	\end{equation} 
	to finish the proof.
\end{proof}

As in the case of $p>p_F$, the nonlocal term $\mathcal{I}_{\phi}(x)$ has make sense, and we can prove the following:
\begin{prop}
	Let $p=p_F$, it follows that $\mathcal{I}_{\phi}(r)<\infty$ for any $r>0$. Furthermore, one has
	\begin{equation}
		\mathcal{I}_{\phi}(r)\simeq r^{-N}
	\end{equation}
	near $r=0$, and 
	\begin{equation}
		\mathcal{I}_{\phi}(r)\le C r^{-N-2}
	\end{equation}
	for $r\to \infty$. 
\end{prop}

\begin{proof}
	The essence of the proof is the same as Proposition~\ref{prop. estimate of I}.
	We remark that by \eqref{eq. large R critical} and Proposition~\ref{prop. -N-1-epsilon}, the asymptotic \eqref{eq. decay of phi subcritical} can be replaced with
	\begin{equation}\label{eq. decay phi and phi prime critical}
		\phi(r) = O\left( r^{-N-2} \right),\quad \phi'(r) = O \left( r^{-N-3 } \right)
	\end{equation}
	as $r\to \infty$. Note that $\frac{2}{p-1}=N$ if $p=p_F$. Thus, following a similar argument as in the proof of Proposition~\ref{prop. estimate of I} with 
	$\frac{2}{p-1}=N$ and $\epsilon =2$, we can obtain the desired estimate.
	
	We just need to check the convergence of 
	\begin{equation}
		\int\limits_{r}^{1} \left( 1-\left( \frac{r}{w} \right)^{\frac{2}{\alpha}} \right)^{-\alpha} w^{\frac{2}{p-1}-1} f(w)dw \to \frac{\alpha }{2} \int\limits_{0}^{1} \tau^{\frac{\alpha}{p-1}+\alpha-1}f(w)dw.
	\end{equation}
	Let $g(\tau)=\tau^{\frac{\alpha}{p-1} +\alpha -1 }f\left(\tau^{\alpha/2}\right)$. Then, by Propositions~\ref{prop. mild solution for critical} and \ref{prop. decay of derivative critical}, the singularity of $g(\tau)$ near $\tau=0$ is at most
	\begin{equation}
		\begin{aligned}
			|g(\tau)| &\le C \tau^{\frac{\alpha}{p-1}+\alpha-1} \left(\left(\tau^{\frac{\alpha}{2}} \right)^{-\frac{N}{q}} + \left(\tau^{\frac{\alpha}{2}}\right)^{1-\frac{N}{r}} \right)\\
			&\le C \tau^{\frac{\alpha}{p-1}-\frac{\alpha N}{2q} + \alpha -1}+C \tau^{\frac{\alpha}{p-1}-\frac{\alpha N}{2r} + \frac{3\alpha }{2} -1}.
		\end{aligned}
	\end{equation}
	We shall take $q,r$ so that
	\begin{equation}
		\frac{1}{p-1} - \frac{N}{2q} >0\quad\text{and}\quad\frac{\alpha }{p-1}-\frac{\alpha N}{2r}+\frac{\alpha}{2}>0.
	\end{equation}
	That is,
	\begin{equation}
		\begin{aligned}
			&\frac{1}{p-1} - \frac{N}{2q} >0\ \Leftrightarrow\ q>q_c=1,\\
			&\frac{1}{p-1}-\frac{N}{2r} +\frac{1}{2}>0\ \Leftrightarrow\ r> \frac{q_cN}{N+q_c}= \frac{N}{N+1}
		\end{aligned}
	\end{equation}
	By Proposition~\ref{prop. decay of derivative critical}, since we can take $r<\frac{N}{(N-1)_+}$, this is possible. Therefore, set
	\begin{equation}
		\gamma := \max \left( 0,\  -\frac{\alpha }{p-1}+\frac{\alpha N}{2q}-\alpha +1,\ -\frac{\alpha}{p-1} +\frac{\alpha N}{2r}-\frac{3\alpha }{2}+1 \right).
	\end{equation}
	Then, it follows that
	\begin{equation}
		\begin{aligned}
			&\left|\int\limits_{r^{2/\alpha}}^{1} \left(\tau -r^{\frac{2}{\alpha}} \right)^{-\alpha}g(\tau)-\int\limits_{r^{2/\alpha}}^{1} \tau^{-\alpha}g(\tau)d\tau\right|\\
			&\le \int\limits_{r^{2/\alpha}}^{1} \left[ \left( \tau-r^{\frac{2}{\alpha}} \right)^{-\alpha} - \tau^{-\alpha} \right] \left| g(\tau) \right|d\tau\\
			&\le \int\limits_{0}^{1-r^{2/\alpha}} \left[ \tau^{-\alpha} - \left(\tau+r^{\frac{2}{\alpha}}\right)^{-\alpha} \right] \left| g\left(\tau+r^{\frac{2}{\alpha}}\right) \right|d\tau\\
			&\le C \int\limits_{0}^{1} \left[ \tau^{-\alpha} - \left(\tau+r^{\frac{2}{\alpha}}\right)^{-\alpha}  \right] \left( \tau+r^{\frac{2}{\alpha}} \right)^{-\gamma}d\tau\\
			&\le C \int\limits_{0}^{1} \left[ \tau^{-\alpha} - \left(\tau+r^{\frac{2}{\alpha}}\right)^{-\alpha}  \right] \tau^{-\gamma}d\tau\to 0
		\end{aligned}
	\end{equation}
	by the monotone convergence theorem.
\end{proof}

Now we can arrive at \eqref{eq. equation of phi} also for the case $p=p_F$ by following a similar argument to the case $p>p_F$. Indeed, we just have to modify the argument related to Lemma~\ref{lem. equation for initial data}. 
Since $\left(P_{\alpha}(t)\delta_0\right) (x)= Z(t,x)$, which is the fundamental solution of ${}^{C} \partial_t^{\alpha}Z (t,x)= \Delta Z(t,x)$, certainly it holds that
\begin{equation}
	{}^{C} \partial_t^{\alpha} \left(P_{\alpha}(t)\delta_0\right)(x) = \frac{\partial }{\partial t} {}_0I^{1-\alpha}_t \left(P_{\alpha}(t)\delta_0\right)(x) 
\end{equation}
for $x\neq 0$. Here we use \eqref{eq. RL integral and Caputo} and $Z(t,x)\to 0$ as $t\to 0$ for each fixed $x\neq 0$ (see \eqref{eq. def of Z and Y}). On the other hand, by \eqref{eq. large R critical}, for $x\neq 0$, it follows that $u(t,x) \to 0$ as $t\to 0$. Therefore, replacing $\ell |x|^{-\frac{2}{p-1}}$ by $0$ in the proof of Proposition~\ref{prop. weak form of u}, we can obtain the following weak form of $u(t,x)$ for the case $p=p_F$: for each fixed $t>0$, it holds that
\begin{equation}
	\int\limits_{\mathbf{R}^N} \left\{\frac{\partial }{\partial t} {}_0I_t^{1-\alpha}  u(\cdot,x) \varphi(x) + u(t,x) \left(-\Delta \varphi(x)\right)\right\} \, dx= \int\limits_{\mathbf{R}^N} u^{p}(t,x) \varphi(x) \, dx
\end{equation}
for all $\varphi \in C_{\rm c}^{\infty} \left(\mathbf{R}^N \setminus\{0\}\right)$.  Eventually, we arrive at \eqref{eq. weak form of phi}, \eqref{eq. weak form with r}. Then, as a consequence, the continuity of $(0,\infty)\ni x\mapsto \mathcal{I}_{\phi}(x)$ (Proposition~\ref{prop. continuity of I}) and the $C^2$ regularity of $\phi$ (Corollary~\ref{cor. c2}) follow.

\begin{rem}
	{\rm 
		In the case $p=p_F$, $\mathcal{I}_{\phi}$ is not integrable at the origin. We cannot use the equation to deduce the optimal singularity at the origin of $\phi'$ and $\phi$. Therefore, we shall rely on the semigroup estimate for the proof in the next subsection.
	}
\end{rem}

\subsection{Singularity at the origin}

In this subsection, we deduce the estimates of singularity at the origin according to $N\ge 1$. Firstly, note that by \eqref{eq. Hisa Kojima}, one has
\begin{equation}\label{eq. l 1-alpha}
	\ell \simeq (1-\alpha)^{\frac{N}{2}}
\end{equation}
near $\alpha=1$.

\subsubsection{$N=1$}

We further show that $u(t)\in L^{\infty}(\mathbf{R}^N)$. Indeed, we have
\begin{equation}
	\begin{aligned}
		\left\| D[u^p](t) \right\|_{L^{\infty}}&\le C\int\limits_{0}^{t}(t-s)^{\alpha-1 -\frac{\alpha N}{2}\frac{p}{q}} s^{-\frac{\alpha N}{2} \left( 1-\frac{1}{q} \right)p}ds \\
		&\le C (1-\alpha)^{\frac{N}{2}}t^{-\frac{\alpha N}{2}}
	\end{aligned}
\end{equation}
where we take $q$ such that
\begin{equation}
	1-\frac{Np}{2q}>0\ \Leftrightarrow\ \frac{Np }{2}<q.
\end{equation}
This is possible since for $N\le 2$, we can take arbitrarily large $q$ by Proposition~\ref{prop. mild solution for critical}. On the other hand, by \eqref{eq. integral of halpha}, one has
\begin{equation}
	\left(P_{\alpha}(t) \delta_0\right)(x) = C t^{-\frac{\alpha }{2}} \int\limits_{0}^{\infty} h_{\alpha}(\theta) \theta^{-\frac{1}{2}} e^{-\frac{|x|^2}{4t^{\alpha}\theta}} d\theta\le C t^{-\frac{\alpha }{2}}
\end{equation}
and for $R\le 1$,
\begin{equation}
	\left(P_{\alpha}(t) \delta_0\right)(x) \ge C t^{-\frac{\alpha}{2}} \int\limits_{0}^{\infty} h_{\alpha}(\theta) \theta^{-\frac{1}{2}} e^{-\frac{1}{4\theta }} d\theta \ge C t^{-\frac{\alpha}{2}}.
\end{equation}
Thus, combined with \eqref{eq. l 1-alpha}, we arrive at
\begin{equation}
	u(t,x) \simeq (1-\alpha)^{\frac{N}{2}} t^{-\frac{\alpha }{2}}
\end{equation}
for $R\le 1$.

Moreover, it follows that
\begin{equation}
	\phi'(0) =\lim_{x\to 0} \frac{\partial }{\partial |x|} \ell \left(P_{\alpha}(t)\delta_0\right)(x)
\end{equation}
and
\begin{equation}
	\begin{aligned}
		\lim_{x\to 0} \frac{\partial }{\partial |x|} \left(P_{\alpha}(t)\delta_0\right)(x)&= - \frac{|x|}{4\sqrt{\pi}} \int\limits_{0}^{\infty}h_{\alpha}(\theta) \theta^{-\frac{3}{2}} e^{-\frac{|x|^2}{4\theta}}d\theta\\
		&= - \frac{1}{2\sqrt{\pi}} \int\limits_{0}^{\infty} h_{\alpha}\left(\frac{|x|^2}{4\theta}\right) w^{-\frac{1}{2}} e^{-w}dw \\
		&\to -\frac{1}{2\Gamma(1-\alpha)}.
	\end{aligned}
\end{equation}
as $x\to 0$. Here, we use $h_{\alpha}(0)=\frac{1}{\Gamma(1-\alpha)}$, \eqref{eq. def of Gamma function} and $\Gamma\left(\frac{1}{2}\right) = \sqrt{\pi}$. Therefore, 
\begin{equation}
	\phi'(0)= -\frac{\ell}{2\Gamma(1-\alpha)}\neq 0
\end{equation}
follows.

\begin{rem}
	{\rm
		Unlike the case of $p>p_F$, we cannot integrate both sides of \eqref{eq. equation of phi} since $\mathcal{I}_{\phi}(x)$ is not integrable at $x=0$. Therefore, we cannot obtain the corresponding estimate with \eqref{eq. phi prime from equation}. Thus, we did not deduce the explicit rate of the convergence of $\phi'(r)\to \phi'(0)$.
	}
\end{rem}

\subsubsection{$N=2$}

We already check that $ \| D[u^p](t)\| \le C (1-\alpha)^{N/2}t^{-\frac{\alpha N}{2}}$ when $N\le 2$. Furthermore, by Proposition~\ref{prop. singularity of the halpha integral} with $\beta=1$ and $q=\frac{|x|^2}{4t^{\alpha}}$, we get
\begin{equation}
	\left( P_{\alpha}(t)\delta_0 \right)(x) = C t^{-\alpha}\int\limits_{0}^{\infty} h_{\alpha}(\theta) \theta^{-1} e^{-\frac{|x|^2}{4t^{\alpha}\theta}}d\theta \simeq t^{-\alpha}  \left| \log \frac{|x|^2}{t^{\alpha}} \right| 
\end{equation}
for small $|x|^2/t^{\alpha}$. Therefore, combined with \eqref{eq. l 1-alpha}, we get
\begin{equation}
	u(t,x) \simeq (1-\alpha)^{\frac{N}{2}} t^{-\alpha} \left| \log 
	\frac{|x|^2}{t^{\alpha}} \right| 
\end{equation}
for $R\le 1$.

Next, we shall estimate the first derivative with respect to the space variable. By the same argument as in the proof of Proposition~\ref{prop. decay of derivative critical} (or Proposition~\ref{prop. decay of derivative subcritical}), with the aid of \eqref{eq. integral of halpha}, \eqref{eq. singularity estimate via Lorentz}, \eqref{eq. LpLq Lorentz} and \eqref{eq. nabla G}, one has
\begin{equation}
	\begin{aligned}
		&\left| \nabla D[u^p](t,x) \right| \\
		&\le C \int\limits_{0}^{t} \int\limits_{0}^{\infty} h_{\alpha}(\theta) \theta (t-s)^{\alpha-1}  \left( (t-s)^{\alpha}\theta \right)^{-\frac{1}{2}} \left\| G\left( 2(t-s)^{\alpha}\theta, \cdot \right)\ast u^p(s) \right\|_{L^{\frac{N}{N-1},\infty }} d\theta ds |x|^{1-N}\\
		&\le C    \int\limits_{0}^{\infty}h_{\alpha}(\theta) \theta^{1-\frac{N}{2}\left( \frac{p}{q}-\frac{N-1}{N} \right)-\frac{1}{2}}\, d\theta \int\limits_{0}^{t}(t-s)^{\alpha-1 -\frac{\alpha N}{2}\left( \frac{p}{q}-\frac{N-1}{N} \right)-\frac{\alpha}{2}}\|u(s)\|_{L^q}^{p}\,ds |x|^{1-N}\\
		&\le C \int\limits_{0}^{t} (t-s)^{\frac{\alpha}{2}-1-\frac{\alpha N}{2}\left( \frac{p}{q}-\frac{N-1}{N} \right)} s^{-\frac{\alpha N}{2}\left( 1-\frac{1}{q} \right)p}\,ds |x|^{1-N}\\
		&\le C t^{-\frac{\alpha N}{2}\left( 1-\frac{N-1}{N} \right)-\frac{\alpha}{2}}|x|^{1-N} \le Ct^{-\alpha} |x|^{1-N}
	\end{aligned}
\end{equation}
provided $q$ fulfills
\begin{equation}
	\frac{1}{2}-\frac{N}{2}\left( \frac{p}{q}-\frac{N-1}{N} \right)>0\quad\mbox{and}\quad \frac{\alpha N}{2}\left(1-\frac{1}{q}\right)p>-1\quad\mbox{and}\quad q\ge p.
\end{equation}
Since
\begin{equation}
	\frac{1}{2}-\frac{N}{2}\left( \frac{p}{q}-\frac{N-1}{N} \right)>0\ \Leftrightarrow\ q>p,
\end{equation}
and
\begin{equation}
	\frac{\alpha N}{2}\left(1-\frac{1}{q}\right)p>-1\ \Leftrightarrow\ \frac{\alpha (N+2)}{\left(\alpha (N+2)-2\right)_+},
\end{equation}
It suffices to take 
\begin{equation}
	p<q <\frac{\alpha (N+2)}{\left(\alpha (N+2)-2\right)_+}.
\end{equation}
This is possible since \eqref{eq. p<p alpha} holds. Moreover, one has
\begin{equation}
	\begin{aligned}
		\frac{\partial }{\partial |x|} \left( P_{\alpha}(t)\delta_0 \right)(x)&= -C t^{-2\alpha} |x| \int\limits_{0}^{\infty} h_{\alpha}\theta^{-2}\exp\left( -\frac{|x|^2}{4t^{\alpha}\theta} \right) d\theta. 
	\end{aligned}
\end{equation}
Therefore, by Proposition~\ref{prop. singularity of the halpha integral} with $\beta=2$ and $q= \frac{|x|^2}{4t^{\alpha}}$, we deduce
\begin{equation}
	\left| \frac{\partial }{\partial |x|} \left(P_{\alpha}(t)\delta_0\right)(x) \right| \simeq t^{-2\alpha} |x| \left( \frac{|x|^2}{t^{\alpha}} \right)^{-1}\simeq t^{-\alpha}|x|^{-1} \simeq t^{-\alpha} |x|^{1-N}.
\end{equation}
In particular, substituting $t=1$, we obtain $\phi(r)\simeq r^{1-N}$.

\subsubsection{$N\ge 3$}

We see that by \eqref{MPMQ lambdaN} and \eqref{eq. integral of halpha},
\begin{equation}
	\begin{aligned}
		\| D[u^p](t)\|_{L^{\frac{N}{N-2}}} &\le C\int\limits_{0}^{t}h_{\alpha}\theta^{1-\frac{N}{2}\left( \frac{p}{q}-\frac{N-2}{N} \right)}\, d\theta \int\limits_{0}^{t} \left( t-s \right)^{\alpha-1-\frac{\alpha N}{2}\left( \frac{p}{q}-\frac{N-2}{N} \right)} \|u(s)\|_{L^q}^{p}\, ds\\
		&\le C\int\limits_{0}^{t}h_{\alpha}\theta^{1-\frac{N}{2}\left( \frac{p}{q}-\frac{N-2}{N} \right)}\, d\theta  \int\limits_{0}^{t} \left( t-s \right)^{\alpha-1-\frac{\alpha N}{2}\left( \frac{p}{q}-\frac{N-2}{N} \right)} s^{-\frac{\alpha N}{2}\left(1-\frac{1}{q}\right)p}\, ds\\
		&\le Ct^{-\frac{\alpha N}{2}\left( 1-\frac{N-2}{N} \right)} = Ct^{-\alpha}.
	\end{aligned}
\end{equation}
provided
\begin{equation}
	1-\frac{N}{2}\left( \frac{p}{q}-\frac{N-2}{N} \right)>0\quad \mbox{and}\quad \frac{\alpha N}{2}\left( 1-\frac{1}{q} \right)p<1\quad \mbox{and}\quad q\ge p.
\end{equation}
Note that
\begin{equation}
	\begin{aligned}
		1-\frac{N}{2}\left( \frac{p}{q}-\frac{N-2}{N} \right)>0\ &\Leftrightarrow\ q>p\\
		\frac{\alpha N}{2}\left( 1-\frac{1}{q} \right)p<1\ &\Leftrightarrow\ q<\frac{\alpha (N+2)}{\left( \alpha (N+2)-2 \right)_{+}}.
	\end{aligned}
\end{equation}
By \eqref{eq. p<p alpha}, we guarantee the choice of $q$ satisfying the above conditions.

Now, for $\alpha$ near $1$, let 
\begin{equation}
	q= \frac{1}{2}\left( p_F + \frac{\alpha (N+2)}{\alpha (N+2)-2} \right).
\end{equation}
Then,
\begin{equation}
	\begin{aligned}
		\left\| D[u^p](t) \right\|_{L^{\frac{N}{N-2}}} &\le C (1-\alpha)^{\frac{Np}{2}} \int\limits_{0}^{t} (t-s)^{\alpha -1 -\frac{\alpha N}{2} \left(\frac{q}{p}-\frac{N-2}{N}\right)} s^{-\frac{\alpha N}{2}\left(1-\frac{1}{q}\right)p}ds\\
		&\le C t^{-\alpha}(1-\alpha)^{\frac{\alpha N}{2}} \frac{ \Gamma\left(\alpha - \frac{\alpha N}{2}\left( \frac{q}{p}-\frac{N-2}{N} \right)\right)  \Gamma\left( 1-\frac{\alpha N}{2}\left( 1-\frac{1}{q} \right) \right) }{\Gamma\left( \alpha - \frac{\alpha N}{2}\left( \frac{q}{p}-\frac{N-2}{N} \right) +1 -\frac{\alpha N}{2}\left(1-\frac{1}{q}\right)p   \right)}.
	\end{aligned}
\end{equation}
Here,
\begin{equation}
	\alpha -\frac{\alpha N}{2}\left(\frac{q}{p}-\frac{N-2}{N}\right) = 1-\alpha,\quad 1-\frac{\alpha N}{2}\left(1-\frac{1}{q}\right) = \frac{1-\alpha}{2}.
\end{equation}
Therefore, by \eqref{eq. property of Gamma function}, we get
\begin{equation}
	\begin{aligned}
		\left\| D[u^p](t) \right\|_{L^{\frac{N}{N-2}}} &\le C t^{-\alpha}(1-\alpha)^{\frac{Np}{2} } \frac{\Gamma(1-\alpha) \Gamma\left(\frac{1-\alpha}{2}\right)}{\Gamma\left(\frac{3}{2}(1-\alpha)\right)}\\
		&\le C t^{-\alpha}(1-\alpha)^{\frac{ N}{2}}.
	\end{aligned}
\end{equation} 
Hence, \eqref{eq. singularity estimate via Lorentz} implies that
\begin{equation}
	D[u^p](t,x)\le C (1-\alpha)^{\frac{N}{2}} t^{-\alpha} |x|^{2-N}.
\end{equation}
On the other hand, by Proposition~\ref{prop. singularity of the halpha integral} with $\beta=-\frac{N}{2}$ and $q= \frac{|x|^2}{4t^{\alpha}}$, we get
\begin{equation}
	\begin{aligned}
		\left(P_{\alpha}(t)\delta_0\right)(x) &=C t^{-\frac{N}{2}}\int\limits_{0}^{\infty} h_{\alpha}(\theta)\theta^{-\frac{N}{2}} e^{-\frac{|x|^2}{4t^{\alpha}\theta}}d\theta\\
		&\simeq  t^{-\frac{N}{2}}  \left(\frac{|x|^2}{t^{\alpha}}\right)^{1-\frac{N}{2}} \simeq t^{-\alpha}|x|^{2-N}.
	\end{aligned}
\end{equation}
Combined with \eqref{eq. l 1-alpha}, we arrive at
\begin{equation}
	u(t,x)\simeq (1-\alpha)^{\frac{N}{2}} t^{-\alpha} |x|^{2-N}.
\end{equation}
For the estimate of the first derivative with respect to time, we already deduce $\left| \nabla u(t,x) \right|\simeq t^{-\alpha}|x|^{1-N}$ by the same argument as $N=2$.

\begin{rem}
	{\rm
		The upper estimate of the singularity of $|\nabla^m Z(t,x)|$ for $m=0, 1$ are obtained in \cite{Kochubei90} or \cite[Proposition~1]{EidKochu04}. Furthermore, the estimate from below can be also obtained by \cite[Lemma~3.3, Lemma~3.7]{KemSilZach17}.
	}
\end{rem}

\section*{Acknowledgements}

I am very grateful to Professor Norisuke Ioku for the proposal to investigate the self-similar solution.

This work was supported by the Research Institute for Mathematical Sciences, an International Joint Usage/Research Center located in Kyoto University.

%\section*{Data availability}
%The manuscript has no associated data.

\section*{Declarations}

\subsection*{Conflict of interest}
The author declares that they have no conflict of interest.

\subsection*{Use of generative AI}
The author declares that no any generative AI have been used for this research.

\appendix

\section{On nonincreasing functions}

\begin{prop}\label{prop. rad everywhere}
	For an open interval $I\subset \mathbf{R}$ and its Lebesgue measurable subset $A\subset I$, suppose that the one dimensional Lebesgue measure of $I\setminus A$ is zero. Let a function $f: A \to \mathbf{R}$ be nonincreasing. Then, $f$ can be extended to a nonincreasing function defined on the interval $I$.
\end{prop}

\begin{proof}
	Define
	\begin{equation}
		g(x):=\left\{
		\begin{aligned}
			&f(x)\ &&\text{if}\ x\in A,\\
			&\sup \{ f(t);\ t\in A,\ x<t \}\ &&\text{if}\ x\in I\setminus A.
		\end{aligned}
		\right.
	\end{equation}
	Then, we shall show that $g$ is the desired extension of $f$. Firstly, $g$ takes a finite value for all $x\in I$. Indeed, for any $x\in I$, since $A$ is dense in $I$, there exists $a,b \in A$ such that $a<x<b$. Since $f$ is nonincreasing, it follows that
	\begin{equation}
		f(b)\le \sup_{t\in A,\ x<t} f(t) =g(x)
	\end{equation}
	and
	\begin{equation}
		g(x)=  \sup_{t\in A,\ x<t} f(t) \le f(a).
	\end{equation}
	Thus, $f(b)\le g(x)\le f(a)$ follows.
	
	Now we shall show that $g$ is nonincreasing. Indeed, take arbitrarily $x<y$ from $I$.
	
	\begin{enumerate}
		\item If $x,y \in A$, obviously $g(x)\ge g(y)$ follows by the assumption on $f$ and the definition of $g$.
		
		\item If $x\in A$ and $y\notin A$, for any $t\in A$ such that $y<t$, one has $x<t$. Then, $f(t)\le f(x)$. Therefore,
		\begin{equation}
			g(y)=\sup_{t\in A,\ x<t} f(t)\le f(x)=g(x)
		\end{equation}
		follows.
		
		\item If $x\notin A$ and $y\in A$, then $y\in \{ t\in A,\ x<t \}$. Thus, it follows that
		\begin{equation}
			g(y) = f(y) \le \sup_{t\in A,\ y<t} f(t) =g(x).
		\end{equation}
		
		\item If $x\notin A$ and $y\notin A$, then
		\begin{equation}
			\{ t\in A,\  y<t \} \subset \{ t\in A,\ x<t\}.
		\end{equation}
		Hence, $g(y)\le g(x)$ follows.
	\end{enumerate}
	Now we complete the proof.
\end{proof}

\section{Proof of Proposition~\ref{prop. semigroup represent for rad sym}}\label{appendix. semigroup}

In this section, we shall introduce the deduction of \eqref{eq. semigroup represent for rad sym} from the formula of the heat semigroup $e^{t\Delta}f$, rather than the modified Hankel transform approach to the operator $L_{\nu}$.

\begin{proof}
	Firstly, let $N=1$. Then, for a radially symmetric function $f$,
	\begin{equation}
		\begin{aligned}
			\left( e^{t\Delta}f \right)(x)&=  \left(4\pi t\right)^{-\frac{1}{2}} \int\limits_{-\infty}^{\infty} e^{-\frac{|x-y|^2}{4t}} f(|y|)dy\\
			&=\left(4\pi t\right)^{-\frac{1}{2}}e^{-\frac{|x|^2}{4t}} \int\limits_{-\infty}^{\infty} e^{-\frac{y^2-2xy }{4t}} f(|y|)dy\\
			&=\left(4\pi t\right)^{-\frac{1}{2}}e^{-\frac{|x|^2}{4t}}\left[ \int\limits_{-\infty}^{0} e^{-\frac{y^2-2xy }{4t}} f(-y)dy  + \int\limits_{0}^{\infty} e^{-\frac{y^2-2xy }{4t}} f(y)dy  \right]\\
			&=\left(4\pi t\right)^{-\frac{1}{2}}e^{-\frac{|x|^2}{4t}}\ \int\limits_{0}^{\infty} e^{-\frac{y^2 }{4t}} \left( e^{\frac{xy}{2t}} + e^{\frac{-xy}{2t}} \right) f(y)dy\\
			&= 2 \left(4\pi t\right)^{-\frac{1}{2}}e^{-\frac{|x|^2}{4t}}\ \int\limits_{0}^{\infty} e^{-\frac{y^2 }{4t}} \cosh \left(\frac{xy}{2t}\right) f(y)dy.
		\end{aligned}
	\end{equation}
	On the other hand, it is known that (see \cite{Watson95})
	\begin{equation}
		I_{-\frac{1}{2}} (z)=\sqrt{\frac{2}{\pi z}} \cosh z.
	\end{equation}
	Then, we see that
	\begin{equation}
		\begin{aligned}
			\left( e^{t\Delta}f \right)(x)&= \frac{1}{2} t^{-1} e^{-\frac{x^2}{4t}} |x|^{\frac{1}{2}}\int\limits_{0}^{\infty} e^{-\frac{y^2}{4t}} y^{\frac{1}{2}} I_{-\frac{1}{2}} \left( \frac{xy}{2t} \right)f(y)dy.
		\end{aligned}
	\end{equation}
	Suppose that $N\ge 2$. For a radially symmetric function $f$, it follows that
	\begin{equation}
		\int\limits_{\mathbf{R}^N} e^{-\frac{|x-y|^2}{4t}} f(|y|)dy = e^{-\frac{|x|^2}{4t}} \int\limits_{\mathbf{R}^N} e^{-\frac{|y|^2}{4t}+ \frac{x\cdot y}{2t}} f(|y|)dy.
	\end{equation}
	Take the spherical coordinate;
	\begin{equation}
		y_1=r \cos \theta,\ \ y_2=r\sin \theta \cos \varphi_1,\ \ \cdots y_N= r\sin\theta \cdots, \cos \varphi_{N-2},
	\end{equation}
	where $\theta,\ \varphi_1,\cdots,\varphi_{N-3} \in (0,\pi)$, and $\varphi_{N-2}\in (0,2\pi)$. Moreover, rotate the coodinate so that the direction of $y_1$-axis coincides with $x$. Then, we have the representation $x\cdot y = \cos \theta |x| |y|$, and thus,
	\begin{equation}
		\begin{aligned}
			\int\limits_{\mathbf{R}^N} e^{-\frac{|x-y|^2}{4t}} f(|y|)dy &= e^{-\frac{|x|^2}{4t}} \int\limits_{\mathbf{R}^N} e^{-\frac{|y|^2}{4t}+ \frac{x\cdot y}{2t}} f(|y|)dy\\
			&=  \left| \mathbb{S}_{N-2} \right| e^{-\frac{|x|^2}{4t}} \int\limits_{0}^{\infty} \int\limits_{0}^{\pi} e^{-\frac{r^2}{4t}}e^{\frac{|x|r}{2t}\cos \theta} f(r)r^{N-1} \sin^{N-2}\theta\, d\theta dr.
		\end{aligned}
	\end{equation}
	Use the integral representation (see e.g. \cite[p.79]{Watson95}) of the modified Bessel function for $\nu>-\frac{1}{2}$
	\begin{equation}
		I_{\nu}(z)= \frac{1}{\Gamma\left(\nu+\frac{1}{2}\right) \sqrt{\pi}}\left( \frac{z}{2} \right)^{\nu} \int\limits_{0}^{\pi} e^{z \cos \theta} \sin^{2\nu}\theta d\theta
	\end{equation}
	and
	\begin{equation}
		\left| \mathbb{S}_{N-2} \right|= \frac{2\pi^{\frac{N-1}{2}}}{\Gamma\left( \frac{N-1}{2} \right)},
	\end{equation}
	to obtain
	\begin{equation}
		\begin{aligned}
			(e^{t\Delta}f)(x)&= \left| \mathbb{S}_{N-2} \right|\Gamma\left(\nu+\frac{1}{2}\right) \sqrt{\pi}\left( 4\pi t \right)^{-\frac{N}{2}} e^{-\frac{|x|^2}{4t}}\int\limits_{0}^{\infty} e^{-\frac{r^2}{4t}} f(r) \left( \frac{|x|r}{4t} \right)^{-\nu} I_{\nu}\left( \frac{|x|r}{2t} \right)r^{N-1}dr\\
			&= \frac{1}{2}t^{-1}e^{-\frac{|x|^2}{4t}} |x|^{-\nu} \int\limits_{0}^{\infty} e^{-\frac{r^2}{4t}}r^{\frac{N}{2}}I_{\nu}\left( \frac{|x|r}{2t} \right)f(r)dr.
		\end{aligned}
	\end{equation}
	
\end{proof}

\section{Proof of Proposition~\ref{prop. rad sym and convolution}}\label{appendix convolution}

\begin{proof}
	The radially symmetry of $f\ast g$ is fundamental. For simplicity, we shall write $f(x)=f(|x|)$ and $g(x)=g(|x|)$. Moreover, $f', g'$ represent derivatives of $r\mapsto f(r)$ and $r\mapsto g(r)$ in the distributional sense, respectively. By the layer cake representation, we have
	\begin{equation}
		f(x)= \int\limits_{0}^{f(x)}dt=\int\limits_{|x|}^{\infty} - f'(R) dR=\int\limits_{0}^{\infty} \mathbf{1}_{B_R}(x) d\mu (R) 
	\end{equation}
	where $d\mu(R):=-f'(R)dR$ is a nonnegative measure since $f$ is nonincreasing. Similarly,
	\begin{equation}
		g(x)= \int\limits_{0}^{\infty} \mathbf{1}_{B_R}(x)d\nu(R)
	\end{equation}
	where $d\nu(R):= -g'(R)dR$ is the nonnegative measure. Therefore, we get
	\begin{equation}
		\begin{aligned}
			(f\ast g)(x)&= \int\limits_{\mathbf{R}^N} f(x-y)g(y)dy\\
			&= \int\limits_{\mathbf{R}^N}  \int\limits_{0}^{\infty} \int\limits_{0}^{\infty} \mathbf{1}_{B_R}(x-y) \mathbf{1}_{B_S}(y)d\nu(S)d\mu(R) dy\\
			&= \int\limits_{0}^{\infty} \int\limits_{0}^{\infty} \left( \int\limits_{\mathbf{R}^N} \mathbf{1}_{B_R}(x-y) \mathbf{1}_{B_S}(y)dy \right) d\nu(S)d\mu(R)\\
			&= \int\limits_{0}^{\infty} \int\limits_{0}^{\infty}  \left(\mathbf{1}_{B_R}\ast \mathbf{1}_{B_S} \right)(x)  d\nu(S)d\mu(R).
		\end{aligned}
	\end{equation}
	Note that $x\mapsto \left(\mathbf{1}_{B_R}\ast \mathbf{1}_{B_S} \right)(x) $ is nonincreasing with respect to $r$. Indeed,
	\begin{equation}
		\left(\mathbf{1}_{B_R}\ast \mathbf{1}_{B_S} \right)(x) = \int\limits_{y\in B_R(x)\cap B_S(0)}dy= \left| B_R(x)\cap B_S(0) \right|.
	\end{equation}
	Therefore, $f\ast g$ is nonincreasing.
\end{proof}

\bibliographystyle{plain}
\bibliography{ref}

\end{document}